\documentclass[11pt,letterpaper]{amsart}
\usepackage{amsmath,bbm, color}
\usepackage{hyperref}
\usepackage{bbm}
\usepackage{graphicx} 
\usepackage[backend=biber, sorting=nyt, url=false,maxnames = 100,
doi=false]{biblatex}
\usepackage{url}
\usepackage[english]{babel}
\usepackage{paralist}
\usepackage{amsthm,amsfonts,amssymb,amsmath}
\usepackage{comment}

\usepackage[latin1]{inputenc}

\newcommand{\tRe}{\textup{Re}}
\newcommand{\tIm}{\textup{Im}}

\newcommand{\mc}{\mathcal}
\usepackage{latexsym,mathrsfs,bm}
\newcommand{\sumstar}{\sideset{}{^*}\sum}

\newcommand{\sumsharp}{\sideset{}{^\#}\sum}

\newcommand{\es}[1]{\begin{equation}\begin{split}#1\end{split}\end{equation}}
\newcommand{\est}[1]{\begin{equation*}\begin{split}#1\end{split}\end{equation*}}

\newcommand{\q}{\mathfrak{q}}

\renewcommand{\mod}[1]{~\pr{\textnormal{mod}~#1}}

\newtheorem{thm}{Theorem}[section]
\newtheorem*{thm*}{Theorem}

\newtheorem{prop}[thm]{Proposition}
\newtheorem{lem}[thm]{Lemma}
\newtheorem{lemma}[thm]{Lemma}
\newtheorem{cor}[thm]{Corollary}
\newtheorem{defi}{Definition}

\theoremstyle{remark}
\newtheorem{rem}[thm]{Remark}
\newtheorem{remark}{Remark}
\newtheorem{rem*}{Remark}
\newcommand{\pr}[1]{\left( #1\right)}

\newcommand{\lt}{\left}
\newcommand{\rt}{\right}

\newcommand{\bsm}{\lt(\begin{smallmatrix}}
\newcommand{\esm}{\end{smallmatrix}\rt)}

\newcommand{\fa}{\mathfrak{a}}

\newcommand{\vecd}{{\bf d}}

\newcommand{\Imp}{\textrm{Im}}

\newcommand{\shortmod}{\ensuremath{\negthickspace \negthickspace
\negthickspace \pmod}}

\newcommand{\hW}{\widetilde{W}}

\def\sumstar{\operatornamewithlimits{\sum\nolimits^*}}
\def\sumb{\operatornamewithlimits{\sum\nolimits^\flat}}

\def\sumsh{\operatornamewithlimits{\sum\nolimits^\#}}
\def\sump{\operatornamewithlimits{\sum\nolimits^{pr}}}

\newcommand{\sumtwo}{\operatorname*{\sum\sum}}

\let\originalleft\left
\let\originalright\right
\renewcommand{\left}{\mathopen{}\mathclose\bgroup\originalleft}
\renewcommand{\right}{\aftergroup\egroup\originalright}

\numberwithin{equation}{section}

\newcommand{\W}{\mathcal W}
\newcommand{\Rep}{\textrm{Re}}

\begin{document}
\title[Surfaces associated to zeros of Dirichlet $L$-functions]{Surfaces associated to zeros of Dirichlet $L$-functions}
\author[D. Basak]{Debmalya Basak}
\address{Max Planck Institute for Mathematics, Vivatsgasse 7, Bonn, Germany
53111}
\email{basakd@mpim-bonn.mpg.de}

\author[V. Chandee]{Vorrapan Chandee}
\address{Mathematics Department \\ Kansas State University \\ Manhattan, KS 66503}
\email{chandee@ksu.edu}

\date{
\today}

\allowdisplaybreaks
\numberwithin{equation}{section}

\maketitle  
\begin{abstract}
Montgomery established results concerning pair correlation of zeros of the Riemann zeta function. Subsequent works of Rudnick--Sarnak on higher level correlations and Katz--Sarnak on symmetry types of families of $L$-functions revealed striking connections between the spacing statistics of zeros of $L$-functions and the distribution of eigenvalues from random matrix theory. Motivated by these connections, we study the fine scale distribution of low-lying zeros in the form of correlation surfaces associated with a large family of primitive Dirichlet $L$-functions. Under the Generalized Riemann Hypothesis, we prove asymptotic formulas that support the conjectured Gaussian law for the pair correlation surface. For the triple correlation surface, the formulas reveal a Laplace law when the relative scales are distinct and a chi-squared law when they coincide. Our results cover twice the range obtained by Basak, Castillo, and Zaharescu \cite{BCZ2026}. In the random matrix setting, we establish the corresponding results over the entire range using the correlation formulas of Conrey and Snaith. Unlike previous applications of these formulas, our analysis requires an explicit evaluation of all possible swaps in order to identify how their combined contribution produces all three predicted laws. Both the number-theoretic asymptotics and the random matrix calculation provide theoretical support for the numerical observations in \cite{BCZ2026}.  

\end{abstract}

\section{Introduction}\label{sec:intro}
Efforts to understand zeros of the Riemann zeta function $\zeta(s)$ have played a significant role in analytic number theory. One of the most seminal works in this direction is due to Montgomery's work \cite{M1973}, where he studied the pair correlation of non-trivial zeros of the Riemann zeta function $\zeta(s).$ To be specific, he considered the pair correlation function
\begin{align}\label{Montgomery's Sum 1}
F(\alpha):=F(\alpha, T)= \frac{1}{N(T)} \sum_{0<\gamma^{\prime} \leqslant T} \sum_{0<\gamma \leqslant T} T^{i \alpha(\gamma-\gamma^{\prime})} w(\gamma-\gamma^{\prime}).
\end{align}
Here $\alpha \in \mathbb{R}$, $T \geqslant2$, $\gamma, \gamma'$ are imaginary parts of the non-trivial zeros of $\zeta(s)$,  $w(u)=4/(4+u^2)$ and $N(T)$ denotes the number of non-trivial zeros of $\zeta(s)$
with imaginary parts in $(0,T]$, counted with multiplicity.
It is well known that
$ N(T) \sim \frac{T}{2\pi}\log T$
as $T \to \infty$ (e.g. \cite{D2000}). Assuming the Riemann Hypothesis (RH), Montgomery showed that
\begin{align}\label{Montgomery's Result}
F(\alpha,T)=(1+o(1)) T^{-2 \alpha} \log T+\alpha+o(1),
\end{align}
as $T$ tends to infinity, uniformly for $0 \leqslant \alpha < 1$. He also conjectured that $F(\alpha,  T) \sim 1$ when $\alpha \geq 1.$
Extending Montgomery's work, Rudnick and Sarnak \cite{RS1996} investigated higher order correlations among the non-trivial zeros of general automorphic $L$-functions. Their results, under suitable restrictions on the test functions, agree with the statistical behavior predicted by the Gaussian Unitary Ensemble (GUE). In a closely related direction, Katz and Sarnak \cite{KS1999a, KS1999} initiated the study of the distribution of low-lying zeros in families of $L$-functions. Their work revealed that the statistics of these zeros are also universal and governed by a few random matrix ensembles, namely the symplectic, orthogonal, and unitary types. For more on these topics, see \cite{Iwaniec-Luo-Sarnak, Iwaniec--Sarnak, Keating-Snaith}.
\par
In \cite{BCZ2026}, the first author, Castillo and Zaharescu considered the fine scale distribution of zeros of general automorphic $L$-functions. This refined perspective can be obtained by focusing on a single zero
and examining the configuration of neighboring zeros relative to it. For the case of $\zeta(s)$, they studied the distribution of the correlation statistic
\begin{align}\mathcal{S}(X,\rho') &=  \sum_{\substack{ \lvert \tIm \, \rho \rvert \leqslant T}} X^{\rho-\rho'}w_1(\rho-\rho'), \quad \quad X=T^{\alpha}, \label{S definition}
\end{align}
as $\rho'$ varies over the non-trivial zeros. Here $w_1(u) = \frac{4}{4 - u^2},$ and note that $w_1(ix) = w(x).$
$\mathcal{S}(X,\rho')$ captures information about the gaps $\{\rho - \rho'\}$ as $\rho$ varies over the neighboring zeros of $\rho'$. 
Numerical evidence in \cite{github,BCZ2026} surprisingly suggests that the associated distribution exhibit Gaussian behavior. Considering these limiting distributions simultaneously across 
different values of $\alpha$ gives rise to the notion of the 
\emph{Pair Correlation Surface}, for which they conjectured 
the following formula (see \cite[Conj. 3,4]{BCZ2026}:
\begin{align}\label{PCS Equation}
g(\alpha,\lambda)=\frac{1}{\sqrt{2\pi}}e^{-\lambda^2/2},
\qquad (\alpha,\lambda)\in\mathbb{R}^2.
\end{align}
In support of the above conjecture, they showed, under RH, 
that the $r$-th moment of the suitably normalized correlation 
statistic agrees asymptotically with that of a standard Gaussian 
in the range $0<\alpha<\frac{1}{r}$. Their framework, conjectures, and results extend to general automorphic $L$-functions, as well as triple 
correlations.
\par
The restriction on the range of $\alpha$ in \cite{BCZ2026} is consistent
with Montgomery's result, for which the asymptotic formula
\eqref{Montgomery's Result} holds in the range
$0 \leqslant \alpha < 1$. In \cite{CLLR2014}, the second author, together with Lee, Liu, and
Radziwi\l\l, studied a $q$-analogue of Montgomery's pair correlation
function \eqref{Montgomery's Sum 1} for a large family of primitive
Dirichlet $L$-functions. Under the Generalized Riemann Hypothesis
(GRH) for Dirichlet $L$-functions $L(s,\chi)$, they established
an asymptotic formula for
\est{F_{\Phi}(Q^{\alpha}; W) := \frac{1}{N_{\Phi}(Q)} \sum_q W\left( \frac{q}{Q} \right) \frac{1}{\phi(q)}\sumstar_{\chi \mod q} \sum_{\gamma_{\chi}, \gamma_{\chi'}}  \widetilde \Phi (i\gamma_{\chi}) \overline{\widetilde \Phi(i\gamma'_{\chi}) }Q^{i\alpha(\gamma_{\chi} - \gamma_{\chi}')}}
in the extended range $0\leqslant\alpha<2$. 
Here $\sumstar_{\chi\bmod q}$ denotes the sum over primitive 
Dirichlet characters modulo $q$, $\gamma_{\chi}$ and 
$\gamma'_{\chi}$ run over the ordinates of the non-trivial zeros 
of $L(s,\chi)$, $\widetilde{\Phi}$ is the Mellin transform of 
$\Phi\in C_c^{\infty}(0,\infty)$, and $W$ is a smooth function 
supported in $[1,2]$. Finally, we define
\[
N_{\Phi}(Q)
=
\sum_q W\left(\frac{q}{Q}\right)
\frac{1}{\phi(q)}\sumstar_{\chi \bmod q}
\sum_{\gamma_{\chi}}
\left|\widetilde{\Phi}(i\gamma_{\chi})\right|^2.
\]

Motivated by the Katz--Sarnak philosophy  and the results in \cite{BCZ2026,CLLR2014}, in this paper, we investigate pair and triple correlation surfaces associated to low-lying zeros for the family of primitive Dirichlet 
$L$-functions, which forms a unitary family. These surfaces are therefore expected
to exhibit statistical behavior analogous to that of their counterparts for $\zeta(s)$. Our first goal is to establish results over an
extended range of the scaling parameter $\alpha$, namely up to $\frac{2}{r}$ rather than
$\frac{1}{r}$, thereby providing further evidence for the
conjectures in \cite{BCZ2026} over a wider range. Another goal of this paper is to investigate the corresponding
correlation surfaces in the random matrix model. In this setting,
we aim to establish the analogous results for the entire range $\alpha>0$.
Such results would provide theoretical support for the numerical
evidence presented in \cite{BCZ2026} and give insight into how the expected main terms arise, as discussed in Section \ref{sec:connectNTRMT}.

\subsection{Pair Correlation Surface for the large family of Dirichlet $L$-functions}  \label{sec: PCS}
Let $f$ and $g$ be
smooth functions compactly supported in $(a,b)$, where $0<a<b$. Let $\mathcal{F}$ denote the family of all primitive Dirichlet characters. For $q \geq 3$ with $q \neq 2 \bmod 4$ and $\chi \bmod q$ primitive, in analogy with the statistic $S(X, \rho')$ defined in \eqref{S definition}, we consider
\es{\label{def:S} \mathcal{S}(X, \gamma'_{\chi}) := \sum_{\gamma_{\chi}} \widetilde f(i(\gamma_\chi - \gamma'_\chi)) X^{i(\gamma_{\chi} -\gamma'_{\chi}) }.}
For brevity, we suppress the dependence of $\mathcal{S}$ on 
the test function $f$ in our notation. Note that $\mathcal{S}(X,\gamma'_{\chi})$ captures information about 
the local configuration of zeros relative to $\gamma'_{\chi}$. For $\alpha\in\mathbb{R}\setminus\{0\}$, we take $X=q^{|\alpha|}$. We set
\begin{align}
\mathcal{Q}(X, \gamma'_{\chi}) : = \frac{
\tRe \, \mathcal{S}(X,\gamma'_\chi)
-C_{\alpha} \widetilde{f}(0)
}{\sqrt{\frac12 C_{\alpha}  \widetilde{f^2}(0) \log q}
}, \quad \textrm{and}  \quad N_q = \sumstar_{\chi \mod q} \sum_{\gamma'_\chi} \widetilde g(i\gamma'_{\chi}),
\end{align}
where $C_{\alpha} = \min \{1, \lvert \alpha \rvert \}$. The \emph{Pair Correlation Surface} for low-lying zeros associated to primitive Dirichlet $L$-functions is defined as the graph of the function
\begin{align}
g_{\mathcal{F}}(\alpha, \lambda):=\lim _{\delta \rightarrow 0} \frac{1}{2\delta} & \lim_{\substack{q\to\infty \\q\not\equiv 2\bmod 4}} \frac{1}{N_q} \sumstar_{\chi \mod q} \sum_{\gamma_{\chi}'} \tilde{g}\left(i \gamma_\chi^{\prime}\right) \mathbf{1}_{\left\{\left|\mathcal{Q}\left(q^{\lvert \alpha \rvert}; \gamma_\chi^{\prime}\right)-\lambda\right|<\delta\right\}}
\end{align}
wherever the limits exist, and then extended by continuity. Similar to \eqref{PCS Equation}, we conjecture that
\begin{align}\label{PCS Family Equation}
g_{\mathcal{F}}(\alpha, \lambda) = \frac{1}{\sqrt{2 \pi}} e^{- \frac{1}{2}\lambda^2}, \quad \quad (\alpha, \lambda) \in \mathbb{R}^2.
\end{align}
\par
To provide evidence for this conjecture, we investigate the moments of $\mathcal{S}(X, \gamma'_{\chi})$ by introducing an additional average over the moduli $q$. Let $Q>0$ be large. Define
\es{\label{def:Sav} \mathcal{S}_{av}(X,Q) := \frac{1}{N(Q)}\sum_{q}  W\left( \frac qQ\right) \frac{1}{\phi(q)} \sumstar_{\chi \mod q} \sum_{\gamma'_\chi} \widetilde g(i\gamma'_{\chi}) \tRe \, [\mathcal{S}(X, \gamma'_{\chi})], }
where we choose $g$ such that
$\widetilde{g}(ix)\geq 0$ for all $x\in\mathbb{R}$, and
\es{\label{def:NQ} N(Q) := \sum_{q}  W\left( \frac qQ\right) \frac{1}{\phi(q)} \sumstar_{\chi \mod q} \sum_{\gamma'_\chi} \widetilde g(i\gamma'_{\chi}).} 
We want to study the moments 
\es{\label{def:moments} \mathcal M_r(X, Q) = \frac{1}{N(Q)}\sum_{q}  W\left( \frac qQ\right) \frac{1}{\phi(q)} \sumstar_{\chi \mod q} \sum_{\gamma'_\chi} \widetilde g(i\gamma'_{\chi}) \left( \tRe \, \mathcal{S}(X, \gamma'_{\chi})  - C_\alpha\widetilde f(0) \right)^{r}. }
In what follows, $\varepsilon_0$ denotes an arbitrarily small but fixed positive constant. We will show the following.

\begin{thm} \label{prop:Sav} Assume GRH. Let $X = Q^{\alpha},$ where $0 < \alpha \leq  2 - \varepsilon_0.$ As $Q \rightarrow \infty$, we have
$$ \mathcal{S}_{av}(X, Q) = C_{\alpha} \widetilde f(0) + O\left( \frac{1}{\log Q}\right), $$
where the implied constant in the error term depends on $\alpha, f,g,W$ and $\varepsilon_0$.
\end{thm}

\begin{thm} \label{prop:moments} Assume GRH. Let $r \in \mathbb N$, $X = Q^{\alpha}$, and $\alpha \in \mathbb R$ satisfying
$$0 < \alpha \leq \frac{2 - \varepsilon_0}{r}.$$ 
As $Q \rightarrow \infty$, we have 
$$ \mathcal M_r(X, Q) = \mu_r \left(\frac{\alpha \log Q}{2} \widetilde{f^2}(0)\right)^{\tfrac{r}{2}} +  O\left( (\log Q)^{\tfrac{r-1}{2}}\right),$$
where $\mu_r = 1 \cdot 3 \cdot 5 \cdot \cdots (r-1),$ if $r$ is even and zero otherwise. The implied constant in the error term depends on $r,\alpha, f,g,W$ and $\varepsilon_0.$
\end{thm}

Through the explicit formula \eqref{lem:explicitformula}, connecting the sum over zeros of Dirichlet $L$-functions with the sum over prime powers, Theorem \ref{prop:Sav} and \ref{prop:moments} can be deduced from the following theorem. 

\begin{thm} \label{thm:momentsofprimes} Assume GRH. Let $\eta \in \mathbb N$, $X = Q^{\alpha}$, and $\alpha \in \mathbb R$ satisfying
$$0 < \alpha \leq \frac{2 - \varepsilon_0}{\eta}.$$
Let $f_i(x)$ be smooth functions and compactly supported in $(0, \infty).$ Moreover, define
\est{ \mathscr S_{\eta}(X) &:= \mathscr S_{\eta}(X, Q; f_{i}) \\
&:=  \sum_q W\left( \frac{q}{Q}\right) \frac{1}{\phi(q)} \sumstar_{\chi \mod q}   \sum_{\substack{n_1,..,n_{\eta} \\ m_1,..m_{\eta}}} \prod_{i = 1}^{\eta} \frac{\Lambda(n_i)\chi(n_i)}{\sqrt {n_i}} f_{i}\left( \frac{n_i}{X}\right) \prod_{j = 1}^{\eta} \frac{\Lambda(m_j)\overline{\chi(m_j)}}{\sqrt {m_j}} f_{\eta+j}\left( \frac{m_j}{X}\right). }
As $Q \rightarrow \infty$, then for $\eta = 1$, we have
\est{\mathscr S_{1}(X) = C_{\alpha}A_0Q(\log Q) \widetilde{f_1f_2}(0)+ O(Q).}
Moreover, for $\eta \geq 2, $ we have
$$  \mathscr S_{\eta}(X)= A_0Q (\log X)^{\eta} \sum_{ \substack{\sigma: [\eta] \rightarrow [\eta] \\ \sigma \  \textrm{is a bijection}}} \prod_{i = 1}^{\eta}\widetilde {f_{i}f_{\eta+\sigma(i)}}(0) + O\left(Q (\log Q)^{\eta - \frac 12}\right),$$
where $[\eta] = \{1, 2, \dots, \eta\}$, and 
\begin{equation} \label{def:AconstinNQ} A_0 = \widetilde W(1) \prod_p \left( 1 - \frac{1}{p^2} - \frac{1}{p^3}\right).\end{equation}
The implied constant in the error term depends on $\eta,\alpha, f_i,W$ and $\varepsilon_0.$
\end{thm}
The main tool in the proof of Theorem \ref{thm:momentsofprimes}
is the \textit{asymptotic large sieve} developed by Conrey,
Iwaniec, and Soundararajan \cite{CIS2011}.    As a corollary of
this theorem, we obtain a higher moment generalization of
Proposition 1.1 in \cite{CLLR2014}.
\begin{cor} Assume GRH. Let $\eta \in \mathbb N$, $X = Q^{\alpha}$, and $\alpha \in \mathbb R$ satisfying
$$0 < \alpha \leq \frac{2 - \varepsilon_0}{\eta}.$$
Let $f(x)$ be smooth and compactly supported in $(0, \infty)$. As $Q \rightarrow \infty$, we have for $\eta \geq 2,$ 
\est{\mathfrak{M}_{\eta}(X) &=    \sum_q W\left( \frac{q}{Q}\right) \frac{1}{\phi(q)} \sumstar_{\chi \mod q} \left| \sum_{n} \frac{\Lambda(n) \chi(n)}{\sqrt n} f\left( \frac{n}{X}\right) \right|^{2\eta} \\
&= A_0Q (\log X)^{\eta} \eta! (\widetilde {f^2}(0))^{\eta} + O\left(Q (\log Q)^{\eta - \frac 12}\right),
}
and 
\est{\mathfrak M_1(X)  = C_{\alpha}A_0Q(\log Q) \widetilde{f^2}(0)+ O(Q).}
The implied constant in the error terms depends on $\eta,\alpha, f,W$ and $\varepsilon_0.$
\end{cor}

\subsection{Triple Correlation Surface for the large family of Dirichlet $L$-functions} \label{sec: TCS}

In analogy with the pair correlation surface, in \cite{BCZ2026}, the authors also 
introduced the notion of a triple correlation surface. 
For $\zeta(s)$, the underlying correlation statistic is
\begin{align}\label{eqn:S triple}
\widehat{\mathcal{S}}_{\Psi}(X_1,X_2,\rho)
:=
\sum_{|\tIm\,\rho_1|\leqslant T}
\sum_{|\tIm\,\rho_2|\leqslant T}
\widetilde{\Psi}_{X_1}(\rho_1-\rho)
\widetilde{\Psi}_{X_2}(\rho-\rho_2),
\end{align}
where $\Psi\in C_c^\infty(0,\infty)$ is nonnegative. Note that $\widehat{\mathcal{S}}_{\Psi}$ simultaneously captures information about two 
sets of gaps relative to a fixed zero $\rho$. In contrast to the pair correlation setting, the predicted 
limiting distribution law for triple correlations depends on the choice 
of the scale parameters $\alpha_i$. Writing $X_j=T^{\alpha_j}$ for $j=1,2$, the distribution is standard Laplace for $\alpha_1\neq\alpha_2$ 
and chi-squared with two degrees of freedom for 
$\alpha_1=\alpha_2$. Under RH, they established asymptotic 
formulas for the $r$-th moments in agreement with these laws 
in the range $0<\alpha_1+\alpha_2<\frac{1}{r}$.
\par
Let $Q > 0$ be large and $X_1 = Q^{\alpha_1},X_2 = Q^{\alpha_2}$ where $\alpha_1, \alpha_2 > 0$. In analogy \eqref{eqn:S triple}, we consider 
 \begin{align}\label{def:S Triple}
    \mathcal{S}(X_1, X_2 , \gamma_{\chi}) := \sum_{\gamma_{\chi,1}} \sum_{\gamma_{\chi,2}} \widetilde f(i(\gamma_{\chi,1} - \gamma_\chi)) X_1^{i(\gamma_{\chi,1} -\gamma_{\chi}) } \widetilde f(i(\gamma_{\chi} - \gamma_{\chi,2})) X_2^{i(\gamma_{\chi} -\gamma_{\chi,2}) }.
 \end{align} 
We define
 \es{\label{def:MrXQ 3Cor} \mathcal M^{(3)}_r(X_1,X_2, Q) = \frac{1}{N(Q)}\sum_{q}  W\left( \frac qQ\right) \frac{1}{\phi(q)} \sumstar_{\chi \mod q} T(X_1,X_2), }
 where 
 \es{\label{def:TXgamma'3Cor}T(X_1,X_2) := \sum_{\gamma_\chi} \widetilde g(i\gamma_{\chi}) \bigg( \tRe \, \mathcal{S}(X_1,X_2, \gamma_{\chi})  \bigg)^{r}.}
In this context, our main result is the following.

\begin{thm} \label{thm:tripleRMTmoments NT} Assume GRH. Let $r \in \mathbb N$, $X_1 = Q^{\alpha_1}, X_2 = Q^{\alpha_2}$, and $\alpha_1, \alpha_2 \in \mathbb R$ with
$$\alpha_1 \neq \alpha_2, \quad \textrm{and} \quad 0 < \alpha_1+\alpha_2 \leq \frac{2 - \varepsilon_0}{r}$$
for some $\varepsilon_0>0$. As $Q \rightarrow \infty$, we have
$$ \mathcal M^{(3)}_r(X_1,X_2, Q) = \mathcal{L}_r \prod_{j=1}^{2}\left(\frac{\alpha_j \log Q}{2} \widetilde{f^2}(0)\right)^{\tfrac{r}{2}} +  O\left( (\log Q)^{r-\tfrac{1}{2}}\right),$$
where $\mathcal{L}_r$ are the standard Laplace moments, that is, $\mathcal{L}_r = r!$ for $r$ even and zero otherwise. Moreover, if $\alpha_1 = \alpha_2 = \alpha,$ then 
$$ \mathcal {M}_r^{(3)}(X_1,X_2, Q) = \mathcal{X}_r\left(\frac{\alpha \log Q}{2} \widetilde{f^2}(0)\right)^{r} +  O\left( (\log Q)^{r-\tfrac{1}{2}}\right),$$
where $\mathcal X_r = 2^rr!$ for all positive integers $r.$ The implied constants in both equations depend only on $r,\alpha_1,\alpha_2, f,g,W$ and $\varepsilon_0$.
\end{thm}

\begin{figure}[t]
    \centering
    \includegraphics[width=0.45\textwidth]{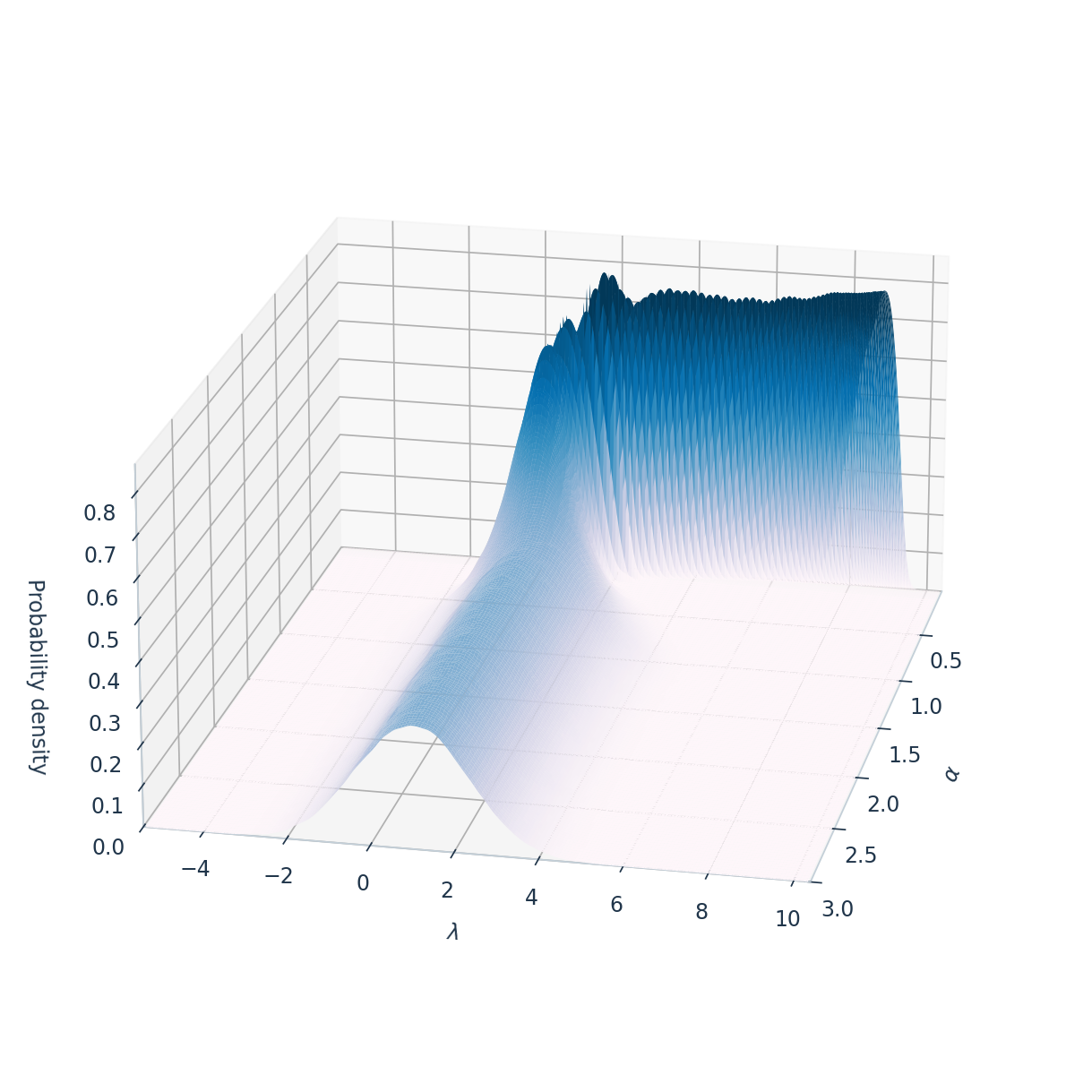}
    \includegraphics[width=0.45\textwidth]{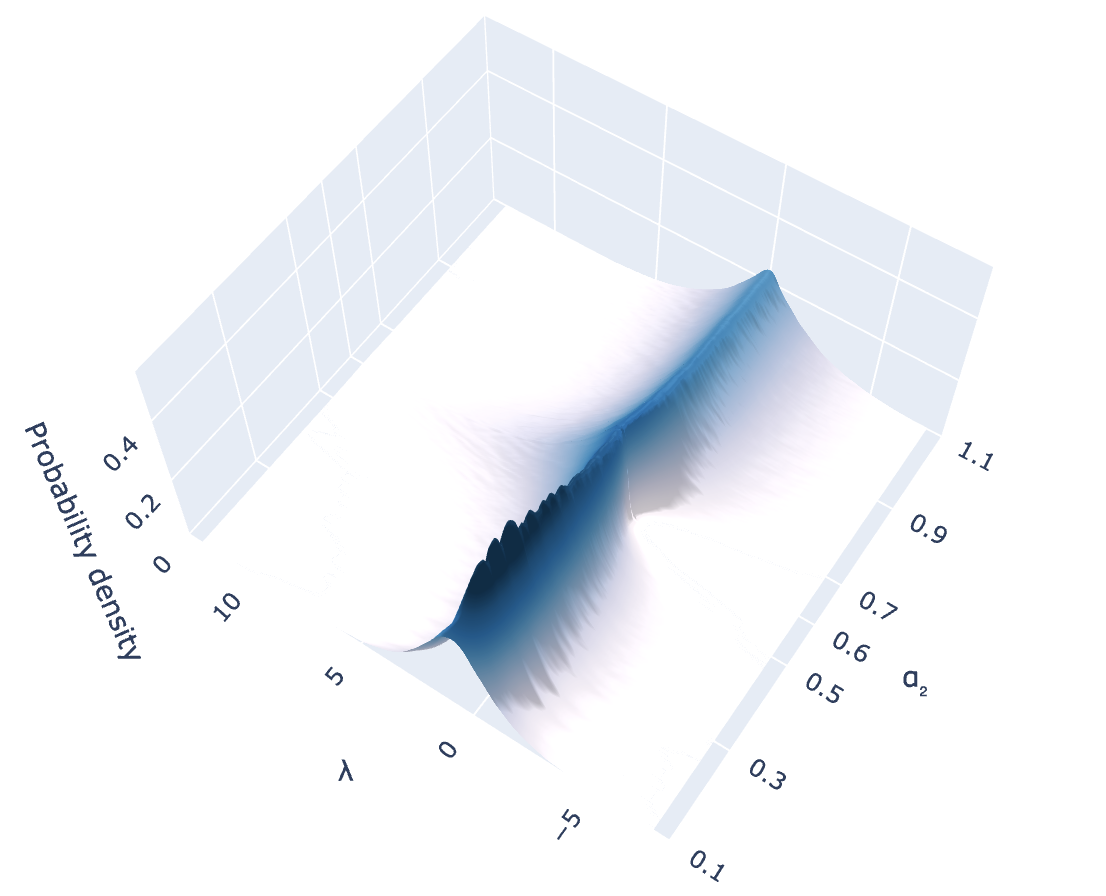}
    \hfill
    \caption{Surface plots of the probability density functions
    associated with pair and triple correlations. 
    See Remark \ref{Remark : Picture Explanation} for details.}
    \label{fig:PCS_GL2}
\end{figure}

\begin{remark} \label{Remark : Picture Explanation}
The left picture in Fig. \ref{fig:PCS_GL2} shows a surface plot of the probability density function associated to $\operatorname{Re}  \mathcal{S} (X, \gamma'_{\chi})$, where $X=T^{\alpha}$ and $\alpha$ varies between $(0,3]$ in a discrete equi-spaced manner. The right picture shows the analogous surface plot for $\operatorname{Re} \mathcal{S}(X_1,X_2,\gamma'_\chi)$, where $X_1=T^{\alpha_1}$, $X_2=T^{\alpha_2}$, $\alpha_1=0.6$, and $\alpha_2$ is sampled at equally spaced points in $(0.1,1.1]$. In both pictures, the data range over primitive characters $\chi \bmod q$ with $q=10007$, zero ordinates $\gamma'_\chi$ satisfying $|\gamma'_\chi|\leq 30$ and $\widetilde{f}$ replaced by Montgomery's weight function from \eqref{Montgomery's Sum 1}.
\end{remark}
\subsection{Random Matrix Model}

Following the Katz--Sarnak philosophy \cite{KS1999a, KS1999}, the family of primitive Dirichlet $L$-functions is expected to exhibit unitary symmetry, motivating the use of unitary matrices as its random matrix model. Let $U(N)$ be the group of $N \times N$ unitary matrices, equipped with the Haar probability measure $dX_N$. For an $N \times N$ unitary matrix $X_N$, let $e^{i\theta_j}$ be an eigenvalue of $X_N$, where $0 \leq \theta_1 \leq \theta_2 \leq \cdots\leq \theta_N < 2\pi.$ Following the work of Conrey and Snaith \cite{CS2014}, we extend these eigenvalues periodically to obtain the so-called wrap-around angles
$$ \cdots \leq \theta_{-M} \leq \theta_{- M+ 1} \leq \cdots \leq \theta_{0} \leq \theta_1 \leq \theta_2 \leq \cdots \leq \theta_M \leq \cdots $$
where $\theta_{j + \ell N} = \theta_{j} + 2\pi \ell$ for every $\ell\in\mathbb Z$. This construction allows us to view the eigenvalues as an infinite sequence, providing a natural analogue of the ordinates of zeros of primitive Dirichlet $L$-functions. Throughout this subsection, sums over eigenvalues are taken over their periodically extended indices.
\par
Motivated by the correlation surfaces in Sections \ref{sec: PCS}--\ref{sec: TCS}, and in analogy with the function $\mathcal{S}(X,\rho')$ from \eqref{S definition}, we introduce the corresponding random matrix statistic
\es{\label{def:Srm} \mathcal{S}_{rm}( \alpha, N ; \theta_k) := \sum_{j} \widetilde{f}(i(\theta_j - \theta_k)) e^{i\alpha N(\theta_j -\theta_k) }. }
We define its average by
\es{\label{def:Srmav} \mathcal {RM}_{av}(\alpha,N) := \frac{1}{N g(1)} \int_{U(N)}\sum_{k}\widetilde{g}(i\theta_k) \tRe \, \mathcal{S}_{rm}(\alpha, N; \theta_k) \> dX_N. }
Our objective here is to study the statistical behavior of these eigenvalue correlations and compare the results with their number-theoretic counterparts. In particular, we show that the distribution for $\tRe\, [\mathcal{S}_{rm}(\alpha,N;\theta_k)]$ exhibit the predicted Gaussian structure for any fixed $\alpha>0$. To proceed, we first define
\es{ \label{def:DfalphaN}
D_f(\alpha) := D_{f}(\alpha,N) := \sum_{k \in \mathbb{Z}} \widetilde{f}\left(2 \pi i k\right) e^{2 \pi i k \alpha N} = \sum_{m \in \mathbb{Z}} f(e^{m-\alpha N})
}
where the last equality follows by Poisson summation. This quantity depends periodically on $\alpha N$ and naturally appears in the main terms of our random matrix calculations. For $r \in \mathbb{N}$, we consider the moments 
\es{\label{def:RMmoments} \mathcal {RM}_r(\alpha, N) = \frac{1}{Ng(1)} \int_{U(N)} \sum_{k } \widetilde{g}(i\theta_k) \bigg ( \tRe \,  \mathcal{S}_{rm}(\alpha, N; \theta_k)  - C_\alpha D_f(\alpha,N) \bigg )^{r} \> dX_N. }
Our work yields the following results.

\begin{thm} \label{prop:RMTav} Let $\alpha > 0$. As $N \rightarrow \infty$, we have
$$ \mathcal{RM}_{av}(\alpha, N) = C_{\alpha}  D_f(\alpha, N) + O\left( \frac{1}{N}\right)  $$
where the implied constant depends only on $\alpha, f$ and $g$.
\end{thm}
\begin{rem} \label{rem:RMavmainterm}
 On the number-theoretic side, the main term is conjectured to be $C_{\alpha}\widetilde f(0).$ Although the expression arising from the wrap-around angles takes a different form, it agrees with $C_{\alpha}\widetilde{f}(0)$ on average. Indeed, when \(\alpha\) is irrational, the sequence of fractional parts $\{ \alpha N\}_{N \geq 1}$ is uniformly distributed in $[0, 1)$, and thus, writing  $\{\alpha N\} = t,$ we have 
\est{\int_0^1 \sum_{m \in \mathbb Z} f(e^{m - t}) \> dt &= \sum_{m \in \mathbb Z} \int_{m-1}^m f(e^{t}) \> dt = \int_{-\infty}^{\infty} f(e^t) \> dt = \int_{0}^{\infty} \frac{f(x)}{x} \> dx = \widetilde{f}(0).}
\end{rem}
We next establish the corresponding asymptotic formulas for the higher moments.
\begin{thm} \label{prop:RMTmoments} Let $r \in \mathbb N$ and $\alpha > 0 $. As $N \rightarrow \infty$,  we have 
$$ \mathcal{RM}_r(\alpha, N) = \mu_r \left(\frac{C_\alpha N}{2} D_{f^2}(\alpha, N)\right)^{\tfrac{r}{2}} +  O( N^{\frac{r-1}{2}}),$$
where $\mu_r = 1 \cdot 3 \cdot 5 \cdots (r-1),$ if $r$ is even and zero otherwise. The implied constant in the error term depends only on $r,\alpha, f$ and $g$.
\end{thm}

\begin{rem} \label{rem:RMr}
On the number theoretic-side, the main term is conjectured to have $\widetilde{f^2}(0)$ instead of $D_{f^2}(\alpha)$. As in Remark \ref{rem:RMavmainterm}, this agrees on average. By a similar calculation,
$$ \int_0^{1} \sum_{m \in \mathbb Z} f(e^{m - t})^2 \> dt = \int_0^{\infty} \frac{f^2(x)}{x} \> dx = \widetilde{f^2}(0).$$
\end{rem}
We now turn to the random matrix analogue for triple correlations. Define
\begin{align}
\label{def:SrmTriple} \mathcal{S}_{rm}^{(3)}( \alpha_1,\alpha_2, N ; \theta_k) := \sum_{j_1,j_2} \widetilde{f}(i(\theta_{j_1} - \theta_k)) \widetilde{f}(i(\theta_{k} - \theta_{j_2})) e^{i\alpha_1 N(\theta_{j_1} -\theta_k) } e^{i\alpha_2 N(\theta_{k} -\theta_{j_2}) }.  
\end{align}
Similar to \eqref{def:MrXQ 3Cor}, we want to study the moments 
\begin{align}
\label{def:RMmomentstriple} &\mathcal {RM}_r^{(3)}(\alpha_1,\alpha_2, N)   := \frac{1}{Ng(1)} \int_{U(N)} \sum_{k } \widetilde{g}(i\theta_k) \bigg( \tRe \, [\mathcal{S}_{rm}^{(3)}( \alpha_1,\alpha_2, N ; \theta_k)] \bigg)^{r} \> dX_N.   
\end{align}
The following result establishes the corresponding moment asymptotics for both distinct and coincident scales.

\begin{thm} \label{thm:tripleRMTmoments} Let $r \in \mathbb N$ and  $0<\alpha_1\leq\alpha_2$. Let $\mathcal L_r$ and $\mathcal X_r$ be defined as in Theorem \ref{thm:tripleRMTmoments NT}.
As $N \rightarrow \infty$, if $\alpha_1 \neq \alpha_2$, then 
$$ \mathcal {RM}_r^{(3)}(\alpha_1,\alpha_2, N) = \mathcal{L}_r \prod_{j=1}^{2}\left(\frac{C_{\alpha_j} N}{2} D_{f^2}(\alpha_j,N) \right)^{\tfrac{r}{2}} +  O( N^{r-\frac{1}{2}}),$$
and if $\alpha_1 = \alpha_2 = \alpha,$ then 
$$ \mathcal {RM}_r^{(3)}(\alpha_1,\alpha_2, N) = \mathcal{X}_r\left(\frac{C_{\alpha} N}{2} D_{f^2}(\alpha,N) \right)^{r} +  O( N^{r-\frac{1}{2}}).$$
The implied constants in the error terms depend only on $r,\alpha_1,\alpha_2, f$ and $g$.
\end{thm}

The main tool for computing the moments of the pair and triple correlation surfaces in the random matrix setting is the formula of Conrey and Snaith \cite{CS2008,CS2014} for the $n$-correlation of eigenvalues, which will be stated explicitly in Theorem \ref{thmfromConreySnaith}. This formula allows us to identify the main terms contributing in different ranges of $\alpha$, which is particularly useful when comparing results with their number-theoretic counterparts. For example, in \cite{CS2014}, Conrey and Snaith applied this formula to study the $n$-correlation of eigenvalues in the random matrix theory model and showed how their result agrees with the corresponding number-theoretic result of Rudnick and Sarnak \cite{RS1996}. The formula provides a straightforward comparison, in contrast to the more complicated combinatorial arguments involving random walks used in the earlier work. 

Unlike previous applications of the Conrey--Snaith formula (e.g., \cite{A2026,CL2020, CS2014,DS2024}), our analysis requires accounting for all possible swaps in the formula. These swaps correspond to pairs of sets $S$ and $T$ satisfying $|S|=|T|=i$, as described in Theorem \ref{thmfromConreySnaith}. In the works cited above, explicit computations were restricted to cases with $i\leq 2$, whereas our setting requires considering all possible values of $i$. See Section \ref{Sec: RMT Proof Sketch} for more details.

\subsection{Structure of the Paper} In Section \ref{sec: sketch}, we outline the main ideas underlying our proofs. Section \ref{sec: preliminaries} introduces general notations and preliminary lemmas. In Section \ref{sec: ALS Step 1}, we reduce Theorem \ref{prop:moments} to the key proposition involving off-diagonal prime sums, namely Proposition \ref{prop:Oetasharpsum}. The latter is established in Section \ref{sec:proofofOnsharpsum} using the asymptotic large sieve. The proofs of Theorems \ref{prop:Sav}, \ref{thm:momentsofprimes}, and \ref{thm:tripleRMTmoments NT} are presented in Sections \ref{sec: PCS Average}, \ref{sec: PCS Moments}, and \ref{sec: TCS Moments}, respectively.
\par
We then turn to the random matrix setting, starting with the correlation formulas of Conrey and Snaith in Section \ref{sec: RMT Conrey-Snaith}. Theorem \ref{prop:RMTav} is proved in Section \ref{sec:avgRMTpaircorr}, while in Section \ref{sec:RMTmoments}, the proof of Theorem \ref{prop:RMTmoments} is reduced to two key lemmas, Lemmas \ref{lem:IabKLwhenL1toaKa+1tob} and \ref{lem: M=0}. These are established in Sections \ref{sec: Proof of lem:IabKLwhenL1toaKa+1tob} and \ref{sec: M=0}, respectively. Finally, we prove Theorem \ref{thm:tripleRMTmoments} in Section \ref{sec: TCS Moments Proof}.

\section{A Sketch of the Proofs} \label{sec: sketch}

In this section, we outline the main ideas of the proofs, suppressing various technical details, including the treatment of smooth weights, the inclusion-exclusion arising from primitive character orthogonality, and the handling of coprimality conditions and common divisors. For simplicity, we restrict our discussion to pair correlation surfaces. We begin with the number-theoretic arguments, followed by an overview of the corresponding random matrix analysis. Finally, we discuss how the random matrix results provide a heuristic framework for extending the results on the number-theoretic side.

\subsection{The Number-Theoretic Analysis} Roughly speaking, after applying the explicit formula, we need to understand sums of the form
\begin{align*}
\sum_{q} \frac{W(q/Q)}{\phi(q)} \sumstar_{\chi \mod q}  \sum_{\gamma'_\chi} \widetilde g(i\gamma'_{\chi}) \left(\sum_{n} \frac{\Lambda(n) \chi(n)}{n^{\frac12 + i\gamma'_{\chi}}} f\left(\frac{n}{X} \right) \right)^{k} \left(\sum_{m} \frac{\Lambda(m) \overline{\chi(m)}}{m^{\frac12 - i\gamma'_{\chi}}} f\left(\frac{m}{X} \right) \right)^{\ell},
\end{align*}
where $X=Q^{\alpha}$, and $k+\ell=r$. Upon expanding the powers, the diagonal terms are fairly easy to understand. For the off-diagonal terms, we apply the explicit formula once more, followed by Mellin inversion in $g$. For $k \neq \ell$, we bound the corresponding terms using the multiplicative large sieve inequality.
\par
For $k=\ell = n$, applying the orthogonality of primitive Dirichlet characters and concentrating on the critical range, we are led to asymptotically evaluate expressions of the form
\begin{align}\label{Eq: Balanced Sums}
    \frac{1}{2\pi i} \int_{(0)} \widetilde g(s)  \sum_{q} W \left ( \frac qQ \right) \sum_{\substack{p_i,q_j\\ p_1 \cdots p_n \neq q_1 \cdots q_n \\ p_1 \cdots p_n \equiv q_1 \cdots q_n \bmod q}} \prod_{i = 1}^n \frac{\log p_i }{p_i^{\frac12 + s}} f\left( \frac{p_i}{X}\right) \prod_{j = 1}^{n} \frac{\log q_j }{q_j^{\frac12 - s}} f\left( \frac{q_j}{X}\right) \> ds.
\end{align}
We begin by separating the contributions arising from common prime factors $p_i=q_j$, and thereby reduce the remaining analysis to configurations involving $t$ pairs of distinct primes ($0 \leq t \leq n$), which we refer to as $t$ swaps. The proof of Theorem \ref{prop:moments} does not require the 
asymptotic large sieve, since in the case $k = \ell = n$, the 
restriction $\alpha < \frac{2}{r} = \frac{1}{n} $ allows us to control the relevant 
off-diagonal terms using the trivial bounds, with the main terms arising 
solely from the diagonal contribution. However, with a view toward 
establishing a connection with random matrix results and identifying 
off-diagonal main terms, we seek to establish an asymptotic formula 
for as wide a range of $\alpha$ as possible. This analysis reveals, 
in particular, the transition at $\alpha = 1$. We obtain an 
asymptotic formula for the average in the range $\alpha < 2$ 
(Theorem \ref{prop:Sav}). Moreover, in the variance case $r = 2$, 
we conjecturally identify the main term in the range $\alpha > 1$ (Remark \ref{rem:variance}). 
For higher moments $r \geq 3$, we show that these off-diagonal main 
terms are of order $Q\log Q$ and hence do not contribute to the 
leading-order asymptotics of $\mathcal M_r(X,Q)$ in the extended 
range. This is the content of Proposition \ref{prop:Oetasharpsum}, 
whose proof we outline below.

Following \cite{CLLR2014}, in the critical range, we use the complementary divisor trick, writing
\[
p_1 \cdots p_{t} - q_1 \cdots q_{t} = hq, \quad (p_i,q_j)=1
\]
and replace the congruence condition modulo $q$ with a congruence condition modulo $h$. Note that $h \ll X^t/q \ll Q^{\frac{\alpha r}{2}-1}$ is smaller than $Q$ in the range $\alpha<\frac{4}{r} = \frac{2}{n}$, so we have a reduction in the size of the conductor. After switching to the complementary divisor, we write the congruence condition modulo $h$ using characters modulo $h$. The main term arises from the principal characters, whereas the contributions from non-principal characters are bounded under GRH. 
\par
Our argument requires a more refined treatment of the prime sums 
arising from the principal characters. Unlike in 
\cite[Lemma 5 and Section 3.3]{CLLR2014}, where the leading 
asymptotics for the prime sums suffice, the higher moments 
considered here require considerably more precise estimates. 
Indeed, retaining only the leading asymptotic term in each of 
the $n$ prime sums would yield an error of order roughly 
$X^{n-\frac{1}{2}}$ in their product, which is too large for 
our purposes. To overcome this difficulty, we extract additional lower order terms in the prime sums, see Lemma \ref{lem:primeSL}. This allows us to establish the cancellation between the principal character contributions from the two parts of the asymptotic large sieve with sufficiently small error terms. This is done in Section \ref{sec:proofofOnsharpsum}.
\subsection{The Random Matrix Analysis} \label{Sec: RMT Proof Sketch}
On the random matrix side, the corresponding statistics for eigenvalues of unitary matrices leads us to evaluate expressions of the form
\begin{align*}
&\int_{U(N)} \sum_{k }\sum_{ j_1,\dots,j_{r} } \widetilde{g}(i\theta_k) \prod_{\ell = 1}^{a} \widetilde{f}(i(\theta_{j_\ell} - \theta_{k})) \prod_{\ell = a+1}^{r} \widetilde{f}(-i(\theta_{j_\ell} - \theta_{k}))  \notag \\
& \hskip 1in\times e^{i\alpha N \left( \sum_{\ell = 1}^a \theta_{j_\ell} - \sum_{\ell = a + 1}^{r} \theta_{j_\ell} - (a - b)\theta_k\right)}  \> dX_N,
\end{align*}
where $a + b = r.$ Applying the correlation formula of Conrey and Snaith (see Theorem \ref{thmfromConreySnaith}), we express these averages as sums of multiple contour integrals of the form
\begin{align}
\frac{1}{(2\pi i)^{r + 1}} &\int_{(\delta)^{|K|}} \int_{(-\delta)^{|L|}}\int_{(0)^{|M|}}N^{|M|}  J^*(z_K;-z_L) \prod_{\ell = 1}^{a} \widetilde{f}(-(z_{\ell} - z_{r + 1})) \prod_{\ell = a+1}^{r} \widetilde{f}(z_{\ell} - z_{r + 1})  \notag \\
&\quad \times \widetilde{g}(-z_{r + 1}) e^{-\alpha N \left( \sum_{\ell = 1}^a z_{\ell} - \sum_{\ell = a + 1}^{r} z_\ell - (a - b)z_{r + 1}\right)} \> \bf dz
\end{align}
where $K \sqcup L \sqcup M=
\{1,\dots,r + 1\}$ and $J^*(z_K;-z_L)$ is as in \eqref{eqn:Jsum}. Here, for sets $A$ and $B$, we write $A \sqcup B$ to denote their disjoint union. We restrict our discussion to the main terms which arise only from the configuration $K = \{a+1, \dots, r\}, L=\{1,\dots, a\}$ and $M=\{r+1\}$. We decompose $J^*(z_K;-z_L)$ depending on the partitions 
\begin{align*}
K = S\sqcup S_1 \sqcup S_2, \quad L = T \sqcup T_1 \sqcup T_2,  \quad  \textrm{where} \quad \lvert S\rvert = \lvert T \rvert, \, \lvert S_2 \rvert = \lvert T_2 \rvert,
\end{align*} 
and the bijections $\sigma : S_2 \to T_2$. The sets $S_2$ and $T_2$, paired through $\sigma$, correspond to the common prime factors separated in \eqref{Eq: Balanced Sums}, while the sets $S\sqcup S_1$ and $T\sqcup T_1$ correspond to the blocks of distinct primes remaining on the two sides. We show that the variables indexed by $S_2$, $T_2$, $S$, and $T$ give rise to double poles in the contour integral, producing the leading contributions, whereas those indexed by $S_1$ and $T_1$ yield only simple poles and hence contribute to lower order terms. Therefore the main terms arise precisely when $S_1=T_1=\emptyset$, which forces $a=b=n$.
\par
We highlight that the structure of the leading contributions depends crucially on whether $0 <\alpha\leq 1$ or $\alpha>1$. Writing $|S|=|T|=t$ and referring to the corresponding terms as $t$ swaps, we show that for $0 < \alpha\leq 1$, only the zero swap terms contribute to the main term, whereas for $\alpha>1$, contributions from all possible swaps $0\leq t\leq n$ become relevant, see Section \ref{subsec: Proof of lem:IabKLwhenL1toaKa+1tob}. Together they produce the factor $C_\alpha=\min\{ \lvert \alpha \rvert  ,1\}$ and recover the predicted Gaussian behavior throughout the full range $\alpha>0$.
 
\subsection{Connecting Number Theory and Random Matrix Theory} \label{sec:connectNTRMT}The random matrix analysis provides a heuristic framework for extending the number-theoretic analysis. Firstly, the contributions corresponding to the case $k\neq\ell$ are negligible in the random matrix model. Proving the analogous estimates beyond the large sieve range appears considerably more difficult. Indeed, bounding each individual sum under GRH yields a bound of $O(Q(\log Q)^{r+1})$ for any fixed $\alpha>0$, falling just short of the required bound. Obtaining the necessary additional cancellation remains a difficult problem.
\par
For $k =\ell$, after separating the matching prime factors, we are left with the congruence $p_1 \cdots p_t \equiv q_1 \cdots q_t \bmod q$ where all the primes are distinct. Consider balanced partitions of $[t] = \{1,\dots, t\}$ given by
\[
\pi = \{(A_1,B_1), \dots, (A_{\nu},B_{\nu})\}, \quad \textrm{where} \quad \sqcup_i A_i = \sqcup_j B_j = [t], \textrm{ and } \lvert A_i \rvert = \lvert B_i \rvert.
\]
Given $(A,B)$, define the congruence condition 
\[
e_{A,B} : = \mathbf{1}_{\prod_{i \in A} p_i \equiv \prod_{j \in B} q_j \bmod q}, \quad \textrm{and} \quad e^{*}_{A,B} : = e_{A,B} \prod_{\substack{\emptyset \neq U \subset A \\ \emptyset \neq V \subset B \\ \lvert U \rvert = \lvert V \rvert}}(1-e_{U,V}).
\]
The factor $e^{*}_{A,B}$ essentially restricts to configurations where the congruence between the two products does not arise from a smaller balanced subproduct. By an inclusion-exclusion argument, the original congruence can then be decomposed in terms of balanced partitions $\pi$ and the conditions $e^{*}_{A_i,B_i}$. An interesting feature of this decomposition is that congruences involving balanced partitions can already become nontrivial when $\alpha>1/\min_{(A,B)\in \pi}\lvert A \rvert.$ Thus, on the number-theoretic side, contributions from different balanced partitions may appear in various ranges of $\alpha$. The random matrix calculations, however, predict a more restrictive structure for the leading off-diagonal terms. They arise only when $\alpha>1$, from configurations in which every $A_i$ and $B_i$ is a singleton. Based on this observation, we conjecture that the main terms on the 
number-theoretic side arise from configurations satisfying 
$p_i \equiv q_{\sigma(i)} \bmod{q}$ for all $1 \leq i \leq t$, 
where $\sigma$ is a permutation of $[t]$.

\section{Notations and Preliminary Lemmas} \label{sec: preliminaries}
\subsection{General Notations.}
We employ some standard notation that will be used throughout the paper.

\begin{itemize}
    \item The expressions $f(X)=O(g(X))$, $f(X) \ll g(X)$, and $g(X) \gg f(X)$ are equivalent to the statement that $|f(X)| \leq C|g(X)|$ for all sufficiently large $X$, where $C>0$ is an absolute constant. A subscript of the form $\ll_{\alpha}$ means the implied constant may depend on the parameter $\alpha$. Dependence on several parameters is indicated in an analogous manner, as in $\ll_{\alpha, \lambda}$.
    \item We follow the standard convention in analytic number theory that $\varepsilon$ denotes an arbitrarily small positive real number whose value may vary from line to line.
    \item  We reserve $p$, $p_i$, and $q_j$ for prime numbers, whereas $q$ denotes a positive integer. 
    \item For sets $A$ and $B$, we write $A \sqcup B$ for their disjoint union. We use the notation $[n]:=\{1,2,\ldots,n\}$.
    \item The notation $\sumstar_{\chi \mod q}$ denotes that the sum is over primitive characters $\chi \bmod q$.
    \item For $x \in \mathbb{R}$, we set $x_{+} = \max\{x,0\}$. For $\alpha \in \mathbb{R},$ we write $C_{\alpha} = \min \{\lvert \alpha \rvert,1\}.$
    \item $\Lambda(n)$ denotes the Von Mangoldt function and $\phi(q)$ is the Euler totient function.
    \item For a smooth function $f$ with compact support in $(0,\infty)$, we let $\widetilde{f}$ to be its Mellin transform and set
\est{ 
D_f(\alpha) := D_{f}(\alpha,N) := \sum_{k \in \mathbb{Z}} \widetilde{f}\left(2 \pi i k\right) e^{2 \pi i k \alpha N} = \sum_{m \in \mathbb{Z}} f(e^{m-\alpha N})
}
where $N \in \mathbb{N}$ is some large parameter, and the last equality follows by Poisson summation.
\item For a smooth function $f$ with compact support in $(0,\infty)$ and $s \in \mathbb{C}$, we set $f_s(x) = x^sf(x)$.
\item Throughout the paper, we assume that both $Q$ and $N$ tend to infinity.
\end{itemize}

\subsection{Preliminary Lemmas}
We start with the explicit formula, connecting zeros of Dirichlet $L$-functions to their coefficients at prime powers. 
\begin{lem} \label{lem:explicitformula} Let $\chi$ be a primitive character mod $q$, where $q > 1$ and $\psi$ be a smooth function with compact support in $(a, b)$, where $0 < a < b.$  Then 
\est{\sum_{\substack{L(\rho, \chi)=0 \\ 0<\tRe(\rho) <1 }} \widetilde \psi(\rho) = - \sum_{n \geq 1} \Lambda(n)\left[\chi(n) \psi(n) +  \frac{\overline{\chi(n)}}{n}\psi\left( \frac{1}{n}\right)  \right] + \psi(1) \log\frac{q}{\pi}  + G_{\chi, \psi}  }
where we set
\es{\label{Eq: GDef}
   G_{\chi, \psi}  := \frac{1}{4\pi i} \int_{(c)} \frac{\Gamma'}{\Gamma}\left( \frac{s + \mathfrak a_{\chi}}{2}\right)[\widetilde \psi(s) + \widetilde \psi(1-s)]\> ds. 
}
\end{lem}
\begin{remark} \label{rem:intGammafactor} Let $\sum_{\pm}$ be the sum over the signs $+ , -$. Then
$G_{\chi, \psi}$ can be written as 
\est{ \sum_{\pm}\frac{ \chi(\pm 1)}{8\pi i} \int_{(c)} \left[\frac{\Gamma'}{\Gamma}\left( \frac{s }{2}\right) \pm  \frac{\Gamma'}{\Gamma}\left( \frac{s + 1 }{2}\right)\right][\widetilde \psi(s) + \widetilde \psi(1-s)]\> ds.}
\end{remark}

\begin{proof} Let 
$$\xi(s, \chi) := \left(\frac{q}{\pi}\right)^{\frac{s + \mathfrak a_{\chi}}{2}} \Gamma\left( \frac{s + \mathfrak a_{\chi}}{2}\right) L(s, \chi).$$
This is an entire function with zeros only at non-trivial zeros of $L(s, \chi)$. Therefore, by moving contours, we obtain that for $c > 1$,
\est{\frac{1}{2\pi i}\int_{(c)}  -\frac{\xi'}{\xi}(s, \chi) \, \widetilde \psi(s) \> ds  &= -\sum_{\substack{L(\rho, \chi)=0 \\ 0<\tRe(\rho) <1 }} \widetilde \psi(\rho) + \frac{1}{2\pi i} \int_{(1-c)} -\frac{\xi'}{\xi}(s, \chi) \, \widetilde \psi(s) \> ds. }
By the functional equation, we have
$$ \frac{1}{2\pi i} \int_{(1-c)} -\frac{\xi'}{\xi}(s, \chi) \, \widetilde \psi(s) \> ds = \frac{1}{2\pi i} \int_{(1-c)} \frac{\xi'}{\xi}(1-s, \overline{\chi} ) \, \widetilde \psi(s) \> ds. $$
Taking the logarithmic derivative of $\xi(s, \chi)$ and writing 
$$ -\frac{L'}{L}(s, \chi) = \sum_{n \geq 1} \frac{\Lambda(n) \chi(n)}{n^s}, \quad \tRe(s)>1,$$
we have, after some change of variables,
\est{
\sum_{\substack{L(\rho, \chi)=0 \\ 0<\tRe(\rho) <1 }} \widetilde \psi(\rho) &=  \frac{1}{2\pi i} \int_{(1)} \widetilde \psi(s) \log \frac{q}{\pi}\> ds+G_{\chi, \psi}  \\
& \quad - \sum_{n \geq 1} \Lambda(n)\chi(n) \frac{1}{2\pi i} \int_{(c)}\frac{\widetilde \psi (s)}{n^s} ds - \sum_{n \geq 1} \Lambda(n) \overline{\chi(n)} \frac{1}{2\pi i} \int_{(1-c)} \frac{\widetilde \psi (s)}{n^{1 - s}} \> ds,
}
where $G_{\chi, \psi}$ is as defined in \eqref{Eq: GDef}. Upon using the Mellin relation
$$ \frac{1}{2\pi i} \int_{(c)} \widetilde \psi(s) \, y^{-s} \> ds = \psi(y), $$
we obtain the desired result.
\end{proof}

Next, our main term calculation requires the following asymptotic formula. 
\begin{lem} \label{lem:sumovernwithlambda^2n} Assume RH. Let $ f$ be a smooth function with compact support in $[a, b]$, where $0 < a < b.$ Let $X = Q^{\alpha}$, where $\alpha>0$ is fixed, and $q \sim Q.$ As $Q \rightarrow \infty$, 
 we have
 \begin{align*}
\sum_{\substack{p }} \frac{\log^2 p }{p} f\left( \frac{p}{X}\right) &= \widetilde f(0) \log X  + O(1) \\
\textrm{and} \quad \sum_{\substack{p \\ (p, q) = 1}} \frac{\log^2 p }{p} f\left( \frac{p}{X}\right) &= \widetilde f(0) \log X  + O(1).
 \end{align*}
The implied constants in the error terms depend only on $f$.
\end{lem}

\begin{proof} We have 
$$\sum_{\substack{p}} \frac{\log^2 p }{p} f\left( \frac{p}{X}\right) =  \sum_{n} \frac{\Lambda(n) \log n }{n} f\left( \frac{n}{X}\right) + O(1),$$
and
\begin{align}\label{Eq: Coprime Sum}
\sum_{\substack{ (p, q) = 1}} \frac{\log^2 p }{p} f\left( \frac{p}{X}\right) =  \sum_{n} \frac{\Lambda(n) \log n }{n} f\left( \frac{n}{X}\right) - \sum_{p | q} \frac{\log^2 p}{p} f\left( \frac{p}{X}\right) + O(1).
\end{align}
The second term on the right hand side of \eqref{Eq: Coprime Sum} is $O(1)$. By Mellin inversion, for $c>0$,
\est{\sum_{n} \frac{\Lambda(n)\log n }{n} f\left( \frac{n}{X}\right) = \frac{1}{2\pi i} \int_{(c)} \widetilde f(s) \left( \frac{\zeta'}{\zeta}\right)'(1 + s) X^{s} \> ds.}
We shift the contour to $\tRe(s) = -\varepsilon$ and pick up the residue at $s=0$. Therefore, we get
\est{\sum_{n} \frac{\Lambda(n) \log n}{n} f\left( \frac{n}{X}\right) = \widetilde f(0) \log X + O(1),}
and this concludes the proof of the lemma.
\end{proof}

Next is Lemma 2.7 in \cite{BCZ2026}, used to calculate the $r^{th}$ moments. 
\begin{lem} \label{lem:powerofRez} Let $k \in \mathbb{N}$ and $z \in \mathbb{C}$. We have
\est{ \tRe(z)^{2k} = \frac{1}{2^{2k}} {2k \choose k} \tRe(z^k \overline{z^k}) + \frac{1}{2^{2k - 1}} \sum_{i = 0}^{k-1} {2k \choose i} \tRe(z^{2k - i}\overline{z^i}), }
and
\est{\tRe(z)^{2k+1} =  \frac{1}{4^k}\sum_{i = 0}^{k} {2k + 1 \choose i} \tRe(z^{2k + 1 - i}\bar z^i).}
\end{lem}
The proofs of the next five lemmas follow the same or similar arguments as those in \cite{CLLR2014}, so we omit most of the details.
\begin{lem} \label{lem:NQ} Assume GRH. As $Q \rightarrow \infty$, we have
\est{ N(Q) \sim \frac{A_0}{2\pi} Q\log Q \int_{-\infty}^{\infty} \widetilde g(ix) \> dx = A_0 Q\log Q \,  g(1)}
where $N(Q)$ and $A_0$ are defined by \eqref{def:NQ} and \eqref{def:AconstinNQ} respectively. Let $W$ be a smooth function with compact support in $[1, 2].$ Then we have
\est{\sum_{q} W\left( \frac{q}{Q}\right) \frac{1}{\phi(q)} \sumstar_{\chi \mod q} 1  = A_0 Q + O(Q^{\varepsilon}),}
where the implied constant in the error term depends only on $W$ and $\varepsilon$.
\end{lem}

\begin{lemma} \label{lem:sumnonprincChar} Assume GRH. Let $f$ be a smooth function with compact support in $(a, b)$, where $0 < a < b.$ Let $X = Q^{\alpha}$, where $\alpha>0$ is fixed. If $\Psi$ is a principal character mod $q$, where $q \ll  Q$, then for any $\varepsilon > 0$,
$$ \sum_{p   } \frac{ \Psi(p) f\left( p/X \right)\log p}{\sqrt{p}} = \widetilde{f}\left(  \tfrac12 \right)  \sqrt{X} + O( Q^{ \varepsilon}) .$$
 If $\Psi$ is not a principal character mod $q$, then  for any $\varepsilon > 0$,
$$\sum_{n   } \frac{ \Psi(n) \Lambda(n)f\left( n/X \right)}{\sqrt{n}} \ll Q^{\varepsilon},$$
and \begin{align*}
\sum_{\substack{(n, c) = 1}} \frac{\Lambda(n) \Psi(n)}{n^{\frac12+it}} f\left(\frac{n}{X} \right) \ll Q^{\varepsilon} \log (\lvert t \rvert+3),
\end{align*}
where $c \ll Q^A$ for any $A>0$. The implied constant in the error terms depend only on $f, \varepsilon$ and $A$.
\end{lemma}

\begin{lemma}\label{lemma:prime sum}
Assume RH. Let $ f$ be a smooth function with compact support in $(a, b)$, where $0 < a < b.$ Let $X = Q^{\alpha}$, where $\alpha>0$ is fixed. Let $v \in \mathbb{C}$ with $\tRe(v) \geq -\varepsilon$. Then
\begin{align*}
\sum_p  \frac{ \log p }{ p^{\frac12 + v }} f\left( \frac{p}{X}\right) = \widetilde f (\tfrac12 - v) X^{\frac12 -v} + O\left( X^{-\tRe(v)} \log^2 (Q (\tIm|v|+3))  \right).
\end{align*}
The implied constant in the error term depends only on $f$.
\end{lemma}
\begin{proof}
By the Mellin transform of $f$, we have
 \est{    \sum_p  \frac{ \log p }{ p^{ \frac12 + v }} f \left( \frac{p}{X}\right) &= \sum_n \frac{ \Lambda(n) }{ n^{\frac12 + v }} f \left( \frac{n}{X}\right) + O\left( X^{-\tRe(v)}\right) \\&=  \frac{1}{2\pi i} \int_{(2)} -\frac{\zeta'}{\zeta }\left(\frac 12 + v + w\right) X^{w} \widetilde f(w)\> dw + O\left( X^{-\tRe(v)}\right).}
 When Re$(s) \geq \frac{1}{2} + \frac{1}{\log Q}$, it is known that under RH (e.g. see \cite{D2000}) that
 $$ \frac{\zeta'}{\zeta} ( s) = O\bigg( \log^2 \big(Q ( |\tIm (s)|+3 )\big)\bigg).$$
 We move the line of integration to $\tRe(w) = \frac{20}{\log Q} - \tRe(v)$ and pick up the pole at $w = \frac12 - v$. By the rapid decay of $\widetilde{f}$, we obtain the desired bound. 
\end{proof}

As a corollary of Lemma \ref{lemma:prime sum}, we have the following lemma.

\begin{lemma}\label{lem:primeSL}
Let $ |\tRe (z) | \leq \varepsilon$ and $\tRe(s) < \frac{3}{2}$. For $m \in \mathbb{N}$, define
\es{\label{def:BsRs}
 B_s(m) &:= \prod_{p |m } \left( 1 - \frac{1}{p^{s + 1}}\right), \\
 \textrm{and} \quad R_s(m) &:= \prod_{p | m} \left(1 + \frac{1}{(p-1)p^{s+1}}\right)^{-1}.
}
Let $ f$ be a smooth function with compact support in $(a, b)$, where $0 < a < b.$ Let $X = Q^{\alpha}$, where $\alpha>0$ is fixed. Then we have
\begin{align*}
\sum_{ p } \frac{\log p \,  f(p / X)}{p^{\frac12+z}} B_{-s}(p)  R_{-s}(p) &=   \widetilde{f} ( \tfrac12 - z ) X^{ \frac12-z} - \widetilde{f} ( -\tfrac12 - z + s  ) X^{ -\frac12-z + s}\\
&\quad + O( [X^{-\tRe(z)} + X^{-\tRe(z + 1 - s)}] \log^2( Q (|z| + |s|+3) )).
\end{align*}
The implied constant in the error term depends only on $f$.
\end{lemma}

\begin{lemma} \label{lem:sumVarphid}
Let $a,m \in \mathbb{N}$ with $(a,m) = 1$. Then for $\tRe(s)>0$, we have
$$\sum_{\substack{ d \\(d,m) = 1}} \frac{1}{\phi(ad) d^s} = \frac{1}{\phi(a)} \zeta(1 + s) K(s) B_s(m) R_s(a)R_s(m),$$
where $B_s$ and $R_s$ are defined in \eqref{def:BsRs} and
\begin{align*}
 K(s) := \prod_{p} \left(1 + \frac{1}{(p-1)p^{s+1}}\right).
\end{align*}
\end{lemma}

\subsection{Bounding sums over primes by the Large Sieve Inequality}

We require the following lemma to bound certain sums over primes.

\begin{lem} \label{lem:boundsumnwithLS} Let $k,\ell \in \mathbb{N}$ be fixed. Let $f_1,\ldots,f_k$ and $g_1,\ldots,g_\ell$ be smooth functions with compact support in $(0, \infty).$ Define
\es{ \label{def:ak(n)} \mathfrak a_k(n; f_1,\dots, f_k) := \sum_{n = n_1 \cdots n_k} \Lambda(n_1) \cdots \Lambda(n_k) f_1\left( \frac{n_1}{X_1}\right) \cdots  f_k\left(\frac{n_k}{X_k} \right),}
where $X_1 \cdots X_k \ll Q^{2},$ and similarly for $\mathfrak a_{\ell}(n; g_1,\dots, g_{\ell})$. Let $W$ be a smooth function with compact support in $[1, 2].$ Then uniformly for $t_1,t_2\in\mathbb{R}$, we have
\est{ S &:= \sum_{q}  W\left( \frac qQ\right) \frac{1}{\phi(q)} \sumstar_{\chi \mod q} \,    \left|\sum_{\substack{n, m }} \frac{\mathfrak a_k(n; f_1, \dots, f_k) \chi(n) \mathfrak a_\ell(m; g_1, \dots, g_\ell) \overline{\chi(m)}}{n^{\frac12 + it_1} m^{\frac12 + it_2} } \right| \\
&\ll Q(\log Q )^{\frac{k + \ell }{2}} ,}
where the implied constant depends only on $k, \ell$ and the smooth functions $f_i, g_j$ and $W$.
\end{lem}

\begin{proof}
By the Cauchy--Schwartz inequality, we have
\es{ \label{CSforS} S \leq S_1^{\frac12} S_2^{\frac12}}
where
\est{ S_1 = \sum_{q}  W\left( \frac qQ\right) \frac{1}{\phi(q)} \sumstar_{\chi \mod q}   \left|\sum_{\substack{n}} \frac{\mathfrak a_k(n; f_1, \dots , f_k) \chi(n) }{n^{\frac12 + it_1}} \right|^2 }
and
\est{ S_2 =  \sum_{q}  W\left( \frac qQ\right) \frac{1}{\phi(q)} \sumstar_{\chi \mod q} \left|\sum_m\frac{\mathfrak a_\ell(m; g_1,\dots , g_\ell) \overline{\chi(m)}}{m^{\frac12 + it_2} } \right|^2.}
Consider the sum over $n$. We write
\est{\left|\sum_{\substack{n}} \frac{\mathfrak a_k(n; f_1, \dots , f_k) \chi(n) }{n^{\frac12 + it_1}} \right|^2 &= \prod_{i = 1}^k \left| \sum_{p_i} \frac{\log p_i \, \chi(p_i)}{ p_i^{\frac12 + it_1}} f_i\left( \frac{p_i}{X_i}\right)+  \sum_{j \geq 2} \sum_{p_i}  \frac{\log p_i \,  \chi(p_i)^j}{p_i^{j/2 + ijt_1}} f_i\left( \frac{p_i^j}{X_i}\right) \right|^2. }
Note that 
\begin{equation} \label{sumprimepoweratleast2} \sum_{j \geq 2} \sum_{p_i}  \frac{\log p_i \, \chi(p_i)^j}{p_i^{j/2 + ijt_1}} f_i\left( \frac{p_i^j}{X_i}\right) \ll 1.
\end{equation}
Therefore, we have
\begin{align} 
&\left|\sum_{\substack{n}} \frac{\mathfrak a_k(n; f_1, \dots , f_k) \chi(n) }{n^{\frac12 + it_1}} \right|^2 \ll_{k}    \prod_{i = 1}^k \left( \left| \sum_{p_i} \frac{\log p_i \, \chi(p_i)}{ p_i^{\frac12 + it_1}} f_i\left( \frac{p_i}{X_i}\right) \right|^2 + 1 \right) \notag \\
&\ll_{k}   \left|\sump_{\substack{n}} \frac{\mathfrak a_k(n; f_1, \dots , f_k) \chi(n) }{n^{\frac12 + it_1}} \right|^2 + \sum_{\substack{1 \leq i_1,\dots ,i_j \leq k \\ j <k }}\left| \sum_{\substack{n = p_{i_1}\cdots p_{i_j}}} \frac{\mathfrak a_j(n; f_{i_1}, \dots, f_{i_j}) \chi(n) }{n^{\frac12 + it_1}}\right|^2 \label{eqn:sumna_ksquare}
\end{align}
where $\sump$ means the sum over $n$ is restricted to the case where $n$ can be written as the product of $k$ primes. By the Large Sieve Inequality (e.g. Chapter 7 of \cite{IK2004}), we get
\est{ &\sum_q W\left( \frac{q}{Q}\right) \frac{1}{\phi(q)} \sumstar_{\chi \mod q} \left|\sump_{\substack{n}} \frac{\mathfrak a_k(n; f_1, \dots , f_k) \chi(n) }{n^{\frac12 + it_1}} \right|^2 \\
&\ll_k Q \sump_{n} \frac{|\mathfrak a_k(n; f_1, \dots , f_k) |^2}{n}  \\
&\ll_k Q \sum_{n = p_1 \cdots p_k} \frac{\log^2 p_1 \cdots \log^2 p_k}{p_1 \cdots p_k} f_1\left( \frac{p_1}{X_1} \right) \cdots f_k \left( \frac{p_k}{X_k}\right) \\
&\ll_k Q \prod_{i = 1}^k\left( \sum_{p_i} \frac{\log^2 p_i}{p_i}  f_i\left( \frac{p_i}{X_i}\right) \right) \ll_k  Q(\log Q)^k }
by Lemma \ref{lem:sumovernwithlambda^2n}.
Similarly, the contribution to $S_1$ from the second term on the right hand side of \eqref{eqn:sumna_ksquare} is $O(Q(\log Q)^j)$, and
$$ S_2 \ll_{\ell} Q(\log Q)^{\ell}.$$ 
From the bounds of $S_1$ and $S_2$ and \eqref{CSforS}, we derive the lemma.
\end{proof}

\subsection{Combinatorial Sieves}

We shall use combinatorial sieves, which is a version of the inclusion-exclusion principle. 
\begin{defi}\label{def:set partition}
A set partition $\underline G = \{ G_1 , \ldots , G_\nu \} $ of a finite set $K$ is a decomposition of $K$ into disjoint nonempty subsets $G_1 , \ldots , G_\nu$.   Let $\Pi_K$ be the collection of these set partitions. We also 
 let $ \Pi_n := \Pi_{ [n]} $ for a positive integer $n$, where we recall that
$ [n] = \{ 1, 2, \ldots, n \} . $
\end{defi}

We will apply the combinatorial sieve to express sums over distinct ordered elements as unrestricted sums.  This sieving also appeared in \cite{RS1996} and \cite{CLL2025}.

\begin{lem} \label{lem:cs} 
Let $ f_1 , \dots, f_n $ be functions defined on the set of primes.     Then we have
\begin{align*}
\sum_{p_1 , \dots , p_n } f_1 ( p_1 ) \cdots f_n ( p_n)  &= \sum_{ \underline{G}\in \Pi_n }   \  \sumsharp_{ p_1 , \dots , p_\nu   } f_{G_1} ( p_1 ) \cdots f_{G_\nu} ( p_\nu), \\
\sumsharp_{ p_1 , \dots , p_n   } f_1 ( p_1 ) \cdots f_n ( p_n )  & = \sum_{\underline{G} \in \Pi_{n}} \mu^* ( \underline G)   \sum_{ p_1 , \dots , p_\nu  } f_{G_1} ( p_1 ) \cdots f_{G_\nu} ( p_\nu)  , 
\end{align*}
where $\sumsh$ denotes sums over distinct primes, $ f_{G_j} := \prod_{ i \in G_j } f_i  $ for $ j \leq \nu$ and for $\underline G  \in \Pi_n $, $$ \mu^*  ( \underline G) := \prod_{G_j  \in \underline G}   (-1)^{|G_j|-1} ( |G_j |-1)! $$.
\end{lem}
\begin{proof}
The proof can be found in Lemma 2.14 of \cite{CLL2025}.
\end{proof}

\section{Initial setup for the proof of Theorem \ref{thm:momentsofprimes}} \label{sec: ALS Step 1}

By \eqref{sumprimepoweratleast2} and Lemma \ref{lem:boundsumnwithLS}, Theorem \ref{thm:momentsofprimes} follows readily from an asymptotic formula for a sum similar to $\mathscr S_{\eta}(X)$, with each $n_i$ replaced by a prime $p_i$, as follows.  

\begin{prop} \label{prop:momentreducedtoprimesum} Assume GRH.  Let $\eta \in \mathbb N$, $X = Q^{\alpha}$, and $\alpha \in \mathbb R$ be fixed satisfying
$$0 < \alpha \leq \frac{2 - \varepsilon_0}{\eta}$$
for some $\varepsilon_0>0$. Let $p_i$ be prime numbers, and $[\eta] = \{1, 2, \dots, \eta\}$. Let $f_i$ be smooth functions with compact support in $(0, \infty).$ Let $W$ be a smooth function with compact support in $[1, 2].$ Define 
 \est{ \mathscr P_{\eta}(X) &:= \mathscr P_{\eta}(X, Q; f_{i}) \\
&:=  \sum_q W\left( \frac{q}{Q}\right) \frac{1}{\phi(q)} \sumstar_{\chi \mod q}   \sum_{\substack{p_1,\dots,p_{2\eta} }} \prod_{i = 1}^{\eta} \frac{\log p_i \,  \chi(p_i)}{\sqrt {p_i}} f_{i}\left( \frac{p_i}{X}\right) \prod_{j = \eta + 1}^{2\eta} \frac{\log p_{ j} \,  \overline{\chi(p_{j})}}{\sqrt {p_{j}}} f_{j}\left( \frac{p_j}{X}\right). }   
Then we have 
\est{\mathscr P_{1}(X) = C_{\alpha}A_0Q(\log Q) \widetilde{f_1f_2}(0)+ O(Q),}
where $C_{\alpha} = \min \{1, \lvert \alpha \rvert \}$ and $A_0$ are defined in \eqref{def:AconstinNQ}, respectively. Moreover, for $\varepsilon > 0$ and $\eta \geq 2,$ we have
\est{\mathscr P_{\eta}(X) = A_0Q (\log X)^{\eta} \sum_{\substack{\sigma: [\eta] \rightarrow [\eta] \\ \sigma \ \textrm{is a bijection}} } \prod_{i = 1}^{\eta}\widetilde {f_{i}f_{\eta+\sigma(i)}}(0)  + O(Q(\log Q)^{\eta - 1 }).}
The implied constants in the error terms in both equations depend only on $\eta, \alpha,\varepsilon$ and the smooth functions $f_i$ and $W$.
\end{prop} 
We shall prove Theorem \ref{thm:momentsofprimes} assuming Proposition \ref{prop:momentreducedtoprimesum}.\\

\noindent \textbf{Proof of Theorem \ref{thm:momentsofprimes} assuming Proposition \ref{prop:momentreducedtoprimesum}.} 
The difference between the expressions $\mathscr S_{\eta}(X)$ and $\mathscr P_{\eta}(X)$ is precisely the sum
\[
\sum_q W\left( \frac{q}{Q}\right) \frac{1}{\phi(q)} \sumstar_{\chi \mod q}\,\,\,\, \sideset{}{^\textrm{Power}}\sum_{\substack{n_1,\dots,n_{\eta} \\ m_1,\dots, m_{\eta} }} \prod_{i = 1}^{\eta} \frac{\Lambda(n_i) \chi(n_i)}{\sqrt {n_i}} f_{i}\left( \frac{n_i}{X}\right) \prod_{j = \eta + 1}^{2\eta} \frac{\Lambda (m_{ j}) \overline{\chi(m_{j})}}{\sqrt {m_{j}}} f_{j}\left( \frac{m_j}{X}\right),
\]
where the notation $\sideset{}{^\textrm{Power}}\sum$ indicates that at least one of the variables $n_i,m_j$ are strictly restricted to prime powers $p^k$ with $k \geq 2$. Now using Lemma \ref{lem:boundsumnwithLS}, the contribution from these terms can be absorbed into the error terms in the statement of Theorem \ref{thm:momentsofprimes}. \qed \\

\par
Hence in what follows, we will focus on proving Proposition \ref{prop:momentreducedtoprimesum}.
We write
\es{\label{PetasplitsintoDetaandOeta}\mathscr P_{\eta}(X) = \mathscr D_{\eta}(X) + \mathscr O_{\eta}(X)}
where $\mathscr D_{\eta}(X)$ denotes the contribution from the diagonal terms $p_1 \cdots p_{\eta} = q_{1} \cdots q_{\eta}$, and $\mathscr O_{\eta}(X)$ is the contribution from the off-diagonal terms $p_1 \cdots p_{\eta} \neq  q_{1} \cdots q_{\eta}$. 

\subsection{Diagonal terms}
Note that $p_1 \cdots p_\eta = q_1 \cdots q_{\eta}$ if and only if there is a bijection $\sigma: [\eta] \rightarrow [\eta]$ such that $p_i = q_{\sigma(i)}$ for all $i = 1,\dots, \eta.$
Therefore, we get
\est{\mathscr D_{\eta}(X) = \sum_q W\left( \frac{q}{Q}\right) \frac{1}{\phi(q)} \sumstar_{\chi \mod q}  \sum_{\substack{\sigma: [\eta] \rightarrow [\eta] \\ \sigma \ \textrm{is a bijection}}}  \prod_{i = 1}^{\eta} \bigg[\sum_{\substack{p_i \\ (p_i, q) = 1}} \frac{\log^2 p_i}{p_i} f_if_{\eta+\sigma(i)}\left(\frac{p_i}{X}\right)\bigg].}
Then by Lemma \ref{lem:sumovernwithlambda^2n} and \ref{lem:NQ}, we obtain that
\es{\label{Deta(x)result}\mathscr D_{\eta}(X) = A_0Q(\log X)^{\eta}\sum_{ \substack{\sigma: [\eta] \rightarrow [\eta] \\ \sigma \  \textrm{is a bijection}}} \prod_{i = 1}^{\eta}\widetilde {f_{i}f_{\eta+ \sigma(i)}}(0) + O(Q(\log Q)^{\eta - 1 }).  }
\subsection{Setup for Off-diagonal terms}
Explicitly, we write 
\es{\label{setupOeta}\mathscr O_{\eta}(X) = \sum_q W\left( \frac{q}{Q}\right) \frac{1}{\phi(q)} \sumstar_{\chi \mod q}  \mathfrak O_{\eta}(q, \chi) }
where we set
\est{ \mathfrak O_{\eta}(q, \chi) := \sum_{\substack{p_1,\dots ,p_{2\eta}  \\ p_1\cdots p_{\eta} \neq p_{\eta + 1}\cdots p_{2\eta}}} \prod_{i = 1}^{\eta} \frac{\log p_i \, \chi(p_i)}{\sqrt {p_i}} f_{i}\left( \frac{p_i}{X}\right) \prod_{j = \eta + 1}^{2\eta} \frac{\log p_j \,  \overline{\chi(p_j)}}{\sqrt {p_j}} f_{j}\left( \frac{p_j}{X}\right).}
By Lemma \ref{lem:cs}, we write
\es{\label{decomposeOetasetup} \mathfrak O_{\eta}(q, \chi) = \sum_{\underline{G} \in \Pi_{\eta}} \sum_{\underline{H} \in \Pi_{\eta}}R(\underline{G}, \underline H) }
where 
\est{&R(\underline{G}, \underline{H}) := R(\underline{G}, \underline{H}; q, \chi) \\
&:= \sumb_{\substack{p_1, \dots, p_{\nu} \\q_1, \dots, q_{\gamma} \\ p_1^{|G_1|}\cdots p_{\nu}^{|G_{\nu}|} \neq q_1^{|H_1|} \cdots q_{\gamma}^{|H_{\gamma}|}}} \prod_{j = 1}^{\nu} \left(\frac{\log p_j \, \chi(p_j)}{\sqrt {p_j}}\right)^{|G_j|}  \prod_{i \in G_j}f_i \left( \frac{p_j}{X}\right) \prod_{j = 1}^{\gamma} \left(\frac{\log q_j \, \overline{\chi(q_j)}}{\sqrt {q_j}}\right)^{|H_j|}  \prod_{i \in H_j} f_{i} \left( \frac{q_j}{X}\right). }
Here $1 \leq \nu, \gamma \leq \eta$; and $\sumb$ indicates that the sums are over primes $p_i \neq p_j$, $q_i \neq q_j$. Then $\mathscr O_{\eta}(X)$ becomes a linear combination of $O_{\eta}(1)$ terms of the form
\es{\label{def:TGH} \mathcal T_{\underline{G}, \underline{H}}(X) := \sum_{q} W\left( \frac qQ\right)\frac{1}{\phi(q)} \sumstar_{\chi \mod q} R(\underline{G}, \underline{H}).
}
We now consider two cases.
\subsubsection{ The Cases $|G_j| \geq 2$ or $|H_j| \geq 2$ for some $j$} 
We write
\est{\mathcal T_{\underline{G}, \underline{H}}(X) = \mathcal T_{\underline{G}, \underline{H}, all}(X) -   \mathcal T_{\underline{G}, \underline{H}, D }(X),}
where we define $\mathcal T_{\underline{G}, \underline{H}, all}(X) $ and $\mathcal T_{\underline{G}, \underline{H}, D}(X) $ by the same expression as $\mathcal T_{\underline{G}, \underline{H}}(X) $, but with the condition 
$p_1^{|G_1|}\cdots p_{\nu}^{|G_{\nu}|} \neq q_1^{|H_1|} \cdots q_{\gamma}^{|H_{\gamma}|}$ 
removed entirely in the former and replaced by 
$p_1^{|G_1|}\cdots p_{\nu}^{|G_{\nu}|}=q_1^{|H_1|} \cdots q_{\gamma}^{|H_{\gamma}|}$ in the latter. Similar to how we obtained \eqref{Deta(x)result}, we have
\est{\mathcal T_{\underline{G}, \underline{H}, D}(X) \ll Q(\log Q)^{\eta - 2} .}
By the Cauchy--Schwartz inequality, $\mathcal T_{\underline{G}, \underline{H}, all}(X)$ is bounded by 
\est{  &\ll  \left( \sum_{q} W\left( \frac qQ\right)\frac{1}{\phi(q)} \sumstar_{\chi \mod q}  \left| \sumsh_{\substack{p_1, \dots, p_{\nu}  }} \prod_{j = 1}^{\nu} \left(\frac{\log p_j \, \chi(p_j) }{\sqrt {p_j}}\right)^{|G_j|}  \prod_{i \in G_j} f_{i} \left( \frac{p_j}{X}\right)\right|^2 \right)^{\frac12}  \\
&\quad \times \left( \sum_{q} W\left( \frac qQ\right)\frac{1}{\phi(q)} \sumstar_{\chi \mod q}  \left| \sumsh_{\substack{ q_1, \dots, q_{\gamma} }} \prod_{j = 1}^{\gamma} \left(\frac{\log q_j \, \overline{\chi(q_j)}  }{\sqrt {q_j}}\right)^{|H_j|}  \prod_{i \in H_j}f_{i } \left( \frac{q_j}{X}\right)  \right|^2 \right)^{\frac12}.}
Here the notation $\sumsh$ restricts the sum to distinct primes $p_i \neq p_j$ and similarly for the $q_j$'s. By the Large Sieve Inequality and the ranges $X^{\eta} \leq Q^{2 - \varepsilon_0}$,  and $|G_j| \geq 2$ or $|H_j| \geq 2$, we obtain that
\est{ \mathcal T_{\underline{G}, \underline{H}, all}(X) \ll Q\left( \log Q\right)^{\frac{\eta-2}{2}} (\log Q)^{\frac{\eta}{2}} \ll Q(\log Q)^{\eta - 1}.}
In summary, we obtain
\begin{equation} \label{summary:GHwhensizeatleast2}
 \mathcal T_{\underline{G}, \underline{H}}(X)  \ll Q(\log Q)^{\eta - 1}.
 \end{equation}

\subsubsection{The Case $|G_j| = |H_j| = 1$ for all $j$} 
To simplify notation, we write $\mathcal T_{\underline{G}, \underline{H}}(X) = \mathcal T_{\eta}(X) $, and $R(\underline{G}, \underline{H}) = R_{\eta}(q, \chi)$. 
We will show that the problem can be reduced to studying the sum under the additional condition $(p_i, q_j) = 1$ for all $i, j.$ Indeed, we have 
\es{\label{def:Reta(q,chi)} R_{\eta}(q, \chi) 
&=   
\sum_{\substack{A_1 \sqcup B_1 = [\eta] \\ A_2 \sqcup B_2 = [\eta] \\ |A_1| = |A_2|}} \sum_{\substack{\sigma: A_1 \rightarrow A_2 \\ \sigma \ \textrm{is a bijection}}} \sum_{\substack{(P, q) = 1}} \mu^2(P) \\
& \quad \times \bigg[\prod_{\substack{i \in A_1 \\ \prod_{i \in A_1} p_i = P}} \frac{\log^2 p_i}{p_i} f_if_{\eta + \sigma(i)}\left(\frac{p_i}{X}\right)\bigg]  \mathfrak {Y} (B_1, B_2)    } 
where 
\est{ \mathfrak Y(B_{1}, B_{2})
&:= \sumsh_{\substack{p_i, q_j \\ i \in B_{1}, j \in B_{2} \\ (p_iq_j, P) = 1 \\ \prod_{p_i \in B_{1}} p_i \neq \prod_{q_j \in B_{2}} q_j}} \prod_{i \in B_{1}} \frac{\log p_i \, \chi(p_i)}{\sqrt {p_i}} f_{i}\left( \frac{p_i}{X}\right)\prod_{j \in B_{2}} \frac{\log q_j \,  \overline{\chi(q_j)}}{\sqrt {q_j}} f_{j}\left( \frac{q_j}{X}\right) ,}
where $\sumsh$ restricts the sum to pairwise distinct primes $p_i, q_j$. We can drop the condition $\prod_{p_i \in B_{1}} p_i \neq \prod_{q_j \in B_{2}} q_j$ because $p_i$ and $q_j$ are pairwise distinct.  Note that $|B_{1}| = |B_{2}| \geq 1$ since $p_1 \cdots p_{\eta} \neq q_1 \cdots q_{\eta}$ in $\mathscr O_{\eta}(X)$. We focus on the following proposition, from which the evaluation of $R_{\eta}(q, \chi)$ can be deduced.
\begin{prop} \label{prop:Oetasharpsum} Assume GRH. Let $n \in \mathbb N$, $X = Q^{\alpha}$, and $\alpha \in \mathbb R$ be fixed satisfying
$$0 < \alpha \leq \frac{2 - \varepsilon_0}{n}$$
for some $\varepsilon_0>0$. Let $P = 1$ or $P = q_1 \cdots q_m$ be a square-free integer where $q_i \sim X,$ and $m \leq \eta$ for some $\eta \in \mathbb{N}$. Let $f_i$ be smooth functions with compact support in $(0, \infty)$, and let $W$ be a smooth function with compact support in $[1, 2].$ Define 
\est{\mathfrak O_{n}^{\sharp}(q, \chi) := \sumsh_{\substack{p_1,\dots ,p_{2n}  \\ (p_i, P) = 1  }} \prod_{i = 1}^{n} \frac{\log p_i \, \chi(p_i)}{\sqrt {p_i}} f_{i}\left( \frac{p_i}{X}\right) \prod_{j = n+1}^{2n} \frac{\log p_j \, \overline{\chi(p_j)}}{\sqrt {p_j}} f_{j}\left( \frac{p_j}{X}\right),}
and 
$$ \mathscr O_{n}^{\sharp}(X) := \sum_{(q, P) = 1} W\left( \frac{q}{Q}\right) \frac{1}{\phi(q)} \sumstar_{\chi \mod q} \mathfrak O_{n}^{\sharp}(q, \chi), $$
where $\sumsh$ restricts the sum to pairwise distinct primes $p_i$.
Then we have
\est{\mathscr O^{\sharp}_{n}(X) &=     A_0Q(\log Q) B_0(P) \prod_{p|P} \left( 1 - \frac{1}{p^2} - \frac{1}{p^3}\right) \,\frac{1}{2\pi}\int_{-\infty}^{\infty}  \prod_{i = 1}^n\widetilde f_i(it) \prod_{i = n+1}^{2n}\widetilde f_i(-it) \> dt \\
&\quad \times \sumtwo_{\substack{A \subseteq [n], \ B \subseteq \{n+1,\dots, 2n\} \\ \alpha(|A| + |B| - n) > 1 \\ |A| + |B| \geq n + 1 }}  (-1)^{|A| + |B|}[1 - \alpha(|A| + |B| - n)]  + O(Q).}
The implied constant in the error term depends only on $n,\eta, \alpha$ and the smooth functions $f_i$ and $W$.
\end{prop}
We will prove Proposition \ref{prop:Oetasharpsum} in Section \ref{sec:proofofOnsharpsum}. In the remainder of this section, we prove Proposition \ref{prop:momentreducedtoprimesum} assuming Proposition \ref{prop:Oetasharpsum}.

\subsection{Proof of Proposition \ref{prop:momentreducedtoprimesum} assuming Proposition \ref{prop:Oetasharpsum}.}
For $\eta = 1,$ by \eqref{PetasplitsintoDetaandOeta}, \eqref{Deta(x)result}, \eqref{summary:GHwhensizeatleast2} and Proposition \ref{prop:Oetasharpsum}, we have
\es{\label{P1(x)proof}\mathscr P_{1}(X) &= \alpha A_0Q(\log Q) \widetilde {f_{1}f_{2}}(0) -(\alpha - 1)_{+}A_0Q(\log Q) \frac{1}{2\pi}\int_{-\infty}^{\infty}  \widetilde f_1(it) \widetilde f_2(-it) \> dt \\
&\quad + O(Q).}
Note that $P=1$ in this case. By the definition of Mellin transform and its inversion, 
\es{\label{proofoftildef1f2identity}\widetilde{f_1f_2}(0) &= \int_{0}^{\infty} \frac{f_1(x) f_2(x)}{x} \> dx = \int_0^{\infty} \frac{1}{2\pi i} \int_{(0)} \widetilde f_1(z) x^{-z} \> dz \frac{f_2(x)}{x} \> dx \\
&= \frac{1}{2\pi} \int_{-\infty}^{\infty} \widetilde f_1(it) \int_0^{\infty} f_2(x) x^{-it - 1} \> dx \> dt = \frac{1}{2\pi}\int_{-\infty}^{\infty}  \widetilde f_1(it) \widetilde f_2(-it) \> dt}
as desired. Combining \eqref{P1(x)proof} and \eqref{proofoftildef1f2identity}, we obtain the proposition for $\eta = 1. $

For $\eta \geq 2,$ from \eqref{Deta(x)result}, the diagonal term contribution is of size 
$$\mathscr D_{\eta}(X) \asymp Q(\log Q)^{\eta}.$$
For the off-diagonal term, 
from \eqref{setupOeta} and \eqref{summary:GHwhensizeatleast2}, we have
\es{\label{summaryexpforOeta}\mathscr O_{\eta}(X) &= \sum_{\substack{A_1 \sqcup B_1 = [\eta] \\ A_2 \sqcup B_2 = [\eta] \\ |A_1| = |A_2|}} \sum_{\substack{\sigma: A_1 \rightarrow A_2 \\ \sigma \ \textrm{is a bijection}}} \sum_{\substack{P}} \mu^2(P)
\bigg[\prod_{\substack{i \in A_1 \\ \prod_{i \in A_1} p_i = P}} \frac{\log^2 p_i}{p_i} f_if_{\eta + \sigma(i)}\left(\frac{p_i}{X}\right)\bigg]   \\
&\quad \times \sum_{(q, P) = 1} W\left( \frac{q}{Q}\right) \frac{1}{\phi(q)} \sumstar_{\chi \mod q}\mathfrak {Y} (B_1, B_2) + O(Q(\log Q)^{\eta - 1}).    }  
If $2 \leq |B_i| \leq \eta$, by Proposition \ref{prop:Oetasharpsum} and Lemma \ref{lem:sumovernwithlambda^2n}, the contribution to $\mathscr O_{\eta}(X) $ from these terms is $O(Q(\log Q)^{\eta - |B_i|} \log Q) = O(Q(\log Q)^{\eta - 1}).$ Now let us consider the case when $|B_1| = |B_2| = 1.$ Since $\eta \geq 2$, we have $X = Q^{\alpha}$, where $\alpha < \frac{2}{\eta} \leq \frac{2}{2} = 1.$ By Proposition \ref{prop:Oetasharpsum} with $n = 1,$ it follows that $\mathscr O_{n}^{\sharp}(X) \ll Q,$ and therefore the contribution from this case is $O(Q(\log Q)^{\eta - 1}).$ Hence the main contribution of $\mathscr P_{\eta}(X)$ comes only from the diagonal term $\mathscr D_{\eta}(X)$. This concludes the proof of Proposition \ref{prop:momentreducedtoprimesum} for $\eta \geq 2.$ \qed

\begin{rem} \label{rem:variance}When $\eta = 2$, if $ \frac{2}{\eta} < \alpha < \frac{4}{\eta}$, we could deduce that 
	$$ \mathscr P_{\eta}(X) = A_0Q(\log Q)^2 \sum_{\substack{\sigma: [\eta] \rightarrow [\eta] \\ \sigma \ \textrm{is a bijection}} } \prod_{i = 1}^{\eta}\widetilde {f_{i}f_{\eta+\sigma(i)}}(0). $$ 
We then conjecture that, in the range $\alpha > 1$, the only 
off-diagonal main contribution to $\mathcal M_2(X,Q)$ (the variance 
case) in Theorem \ref{prop:moments} arises from the main term 
in Proposition \ref{prop:Oetasharpsum}.
	
\end{rem}

\section{Proof of Proposition \ref{prop:Oetasharpsum} -- The Asymptotic Large Sieve}
\label{sec:proofofOnsharpsum}
\subsection{Initial Setup} Define
\begin{align} \label{def:Deltamn}
\Delta(n_1,n_2) := \sum_{(q, P) = 1} \frac{W(q/Q)}{\phi(q)} \sumstar_{\chi \mod q} \chi(n_1) \overline{\chi}(n_2).
\end{align}
By the orthogonality of Dirichlet characters, we write 
\[
\Delta(n_1,n_2) = U(n_1,n_2 ; C) + L(n_1,n_2; C)\]
where 
\es{ \label{def:ULnm}
 U(n_1,n_2; C) & = \sum_{\substack{d \\ d| n_1-n_2}} \phi(d) \sum_{\substack{c > C \\ (cd, n_1n_2P) = 1}} \frac{W(cd/Q) \mu(c)}{\phi(cd)}, \\
 L(n_1, n_2; C) &= \sum_{\substack{d \\ d|n_1-n_2}} \phi(d) \sum_{\substack{c \leq C \\ (cd, n_1n_2P) = 1}} \frac{W(cd/Q) \mu(c)}{\phi(cd)}.
}
We later choose $C=Q^{\varepsilon}$ for some $\varepsilon>0$ sufficiently small depending on $\varepsilon_0$. We write
\begin{equation} \label{OetasplittoVUandVL}
 \mathscr O^{\#}_{n}(X)  =   \mathcal V_{U} + \mathcal V_L  
\end{equation}
where
\es{ \label{def:VUVL}
 \mathcal{V}_{U}  &:= \sumsh_{\substack{p_1, \dots , p_{2n}  \\ (p_i, P) = 1   }}  \prod_{i = 1}^n \frac{\log p_i }{\sqrt {p_i}} f_{i}\left( \frac{p_i}{X}\right)\prod_{j = n+1}^{2n} \frac{\log p_j}{\sqrt {p_j}} f_{j}\left( \frac{p_j}{X}\right)    U(p_1 \cdots p_n, p_{n+1} \cdots p_{2n}; C)\\
\mathcal{V}_{L}  &:= \sumsh_{\substack{p_1, \dots , p_{2n}  \\ (p_i, P) = 1 }}  \prod_{i = 1}^n \frac{\log p_i }{\sqrt {p_i}} f_{i}\left( \frac{p_i}{X}\right)\prod_{j = n+1}^{2n} \frac{\log p_j}{\sqrt {p_j}} f_{j}\left( \frac{p_j}{X}\right)    L(p_1\cdots p_n, p_{n+1} \cdots p_{2n}; C).
}

\subsection{Calculation of $\mathcal V_{U}$}
For any $n_1, n_2 \geq 1$, replacing $ d|n_1-n_2 $ in $U(n_1,n_2; C)$ by a character sum, we have
\begin{equation*}
U(n_1,n_2; C)  =  \sum_{\substack{c > C }} \mu(c) \sum_{\substack{d \\ (cd, n_1n_2P) = 1}} \frac{W(cd/Q)}{\phi(cd)} \sum_{\Psi \shortmod{d}} \Psi(n_1) \overline{\Psi}(n_2) .
\end{equation*}
We write $ U(n_1,n_2; C) = U_0 (n_1,n_2 ; C) + U_E (n_1,n_2; C)$ where $U_0(n,m;C)$ denotes the contribution from the trivial character $ \Psi_0$ in $U(n_1,n_2; C)$ and  $U_E(n_1,n_2; C)$ corresponds to the rest. Accordingly, we write 
\begin{equation}
    \label{VUsplitintoU0andUE}
    \mathcal V_{U} = \mathcal V_{U_0} + \mathcal V_{U_E}.
\end{equation}
\vskip 0.1in
\noindent {\bf Calculation of $\mathcal V_{U_0}.$} We prove the following lemma.
\begin{lem} \label{lem:VU0} Assume GRH. Let the notations be as above. Then we have
\est{\mathcal V_{U_0} =  \mathcal M_U + O\left( \frac{CQ^{\varepsilon}X^n}{Q} \right)}
where
\es{\label{def:MU}\mathcal M_U &:= -\widetilde W(0) K(0) B_0R_0(P)\sum_{\substack{c \leq C \\ (c, P) = 1 }} \frac{\mu(c)R_0(c)}{\phi(c)} 
\sumsh_{\substack{p_i\\ (p_i, cP) = 1  }}  \prod_{i = 1}^{2n} \frac{\log p_i }{\sqrt {p_i}} f_{i}\left( \frac{p_i}{X}\right) B_0R_0(p_i). }
The implied constant in the error term depends only on $n,\eta, \varepsilon_0, \varepsilon$ and the smooth functions $f_i$ and $W$. \footnote{We recall that $P = 1$ or $P = q_1 \cdots q_m$ is square-free, where $m \leq \eta.$ }
\end{lem}

\begin{proof}
Since $\sum_{c | q} \mu(c) = 0$, we have
\begin{align} \label{def:V_{U_0}}
\mathcal V_{U_0} =  \sum_{\substack{c > C }} \mu(c) \sum_{\substack{d \\ (cd, P) = 1 }} \frac{W(cd/Q)}{\phi(cd)}   E_{\Psi_0} = - \sum_{\substack{c \leq C }} \mu(c) \sum_{\substack{d \\ (cd, P) = 1 }} \frac{W(cd/Q)}{\phi(cd)}   E_{\Psi_0}
\end{align}
where we set
\begin{align*}
E_{\Psi_0} :=  \sumsh_{\substack{p_i \\ (p_i, cdP) = 1  }}  \prod_{i = 1}^{2n} \frac{\log p_i }{\sqrt {p_i}} f_{i}\left( \frac{p_i}{X}\right)  .
\end{align*}
By Mellin inversion and Lemma \ref{lem:sumVarphid}, we obtain
\est{
\mathcal V_{U_0} & = -\frac{1}{2\pi i} \sum_{\substack{c \leq C \\ (c, P) = 1}} \mu(c) \sumsh_{\substack{p_i \\ (p_i, cP) = 1  }}  \prod_{i = 1}^{2n} \frac{\log p_i }{\sqrt {p_i}} f_{i}\left( \frac{p_i}{X}\right) \int_{(2)} \widetilde W(s) \frac{Q^s}{c^s} \sum_{\substack{d \\ (d,p_i P)=1}} \frac{1}{\phi(cd) d^s} \\
&= -\frac{1}{2\pi i} \sum_{\substack{c \leq C \\ (c, P) = 1}} \frac{\mu(c)}{\phi(c)} 
\sumsh_{\substack{p_i\\ (p_i, cP) = 1  }}  \prod_{i = 1}^{2n} \frac{\log p_i }{\sqrt {p_i}} f_{i}\left( \frac{p_i}{X}\right) \\
& \quad \times \int_{(2)} \widetilde W(s) \zeta(1 + s) \frac{Q^s}{c^s} K(s) B_s(p_1 \cdots p_{2n}P) R_s(c) R_s(p_1 \cdots p_{2n}P) \> ds.
}
Moving the line of integration over $s$ to $\tRe(s) = -1 + \varepsilon$, we pick up the pole at $s = 0$ and obtain that 
\es{\label{eqn:VU0ind}\mathcal V_{U_0} = \mathcal M_U + O\left( \frac{CQ^{\varepsilon} X^n}{Q} \right),}
where $\mathcal M_{U}$ is defined as in \eqref{def:MU}. 
\end{proof}

\noindent {\bf Calculation of $\mathcal V_{U_E}$.}
We show the following lemma.
\begin{lem} \label{lem:VUE}
Assume GRH. Let the notations be as above. Then we have 
\est{ \mathcal{V}_{U_E} \ll \frac{Q^{1+\varepsilon}  }{C} .} 
The implied constant in the error term depends only on $n,\eta, \varepsilon_0, \varepsilon$ and the smooth functions $f_i$ and $W$.
\end{lem}
\begin{proof}
Explicitly, we have
\begin{align}\label{Eq: Remainder Part}
\mathcal V_{U_E} =  \sum_{\substack{c > C \\ (c, P) = 1}} \mu(c) \sum_{\substack{d \\ (d, P) = 1}} \frac{W(cd/Q)}{\phi(cd)} \sum_{\substack{\Psi \shortmod{d} \\ \Psi \neq \Psi_0}}  E_{\Psi}
\end{align}
where
\begin{align*}
E_{\Psi} :=  \sumsh_{\substack{p_i, q_j \\ (p_i, cdP) = 1  }}  \prod_{i = 1}^n \frac{\log p_i \, \Psi(p_i)}{\sqrt {p_i}} f_{i}\left( \frac{p_i}{X}\right)\prod_{j = n+1}^{2n} \frac{\log p_j \, \overline{\Psi(p_j)} }{\sqrt{p_j}} f_j\left( \frac{p_j}{X}\right)  .
\end{align*}
We apply the combinatorial sieve (Lemma \ref{lem:cs}) to $\mathcal V_{U_E}$ and derive that
\est{\mathcal V_{U_E}  = \sum_{\substack{c > C \\ (c, P) = 1}} \mu(c) \sum_{\substack{(d, P) = 1 }} \frac{W(cd/Q)}{\phi(cd)} \sum_{\substack{\Psi \shortmod{d} \\ \Psi \neq \Psi_0}}  \sum_{\underline{G} \in \Pi_{2n}} \mu^*(G) S(\underline{G}; 0, 0; \Psi)}
where we set
\begin{equation}
\label{def:underlineGandGj}
\underline{G} =\{G_1, \dots, G_{\nu}\}, \ \ \ \ \ G_{j}' = G_j \cap \{1, \dots, n\}, \ \ \ \ G_{j}'' = G_j \cap \{n + 1, \dots, 2n\},
\end{equation}
\es{\label{def:SunderlineG} S(\underline{G}; \alpha , \beta; \Psi) :=  \prod_{j = 1}^{\nu} \mathcal  S_P(G_j; \alpha, \beta; \Psi) , }
and
\es{\label{def:SPGj}\mathcal  S_P(G_j; \alpha, \beta; \Psi) := \sum_{(p, cdP) = 1} \left( \frac{\log p \, \Psi(p)}{p^{\frac 12 + \alpha}} \right)^{|G'_{j}|}\left( \frac{\log p \, \overline{\Psi(p)}}{p^{\frac 12 + \beta}} \right)^{|G_{j}''|}  \prod_{\substack{\ell \in G_{j}  }}    f_{\ell}\left( \frac{p}{X}\right) .}
If $|G_j| \geq 2,$ by the Prime Number Theorem, we have
$$
 \mathcal  S_P(G_j; 0, 0; \Psi)  \ll \sum_{p \sim X} \frac{\log^2p}{p} \ll \log X \ll Q^{\varepsilon}.$$
When $|G_j| = 1$, by Lemma \ref{lem:sumnonprincChar}, we obtain
$$ \mathcal S_P(G_j; 0, 0; \Psi) \ll Q^{\varepsilon}.$$
Hence we get
\es{\label{boundVUEind} \mathcal V_{U_E} \ll Q^{\varepsilon}\sum_{c > C} \frac{1}{c}\sum_{d \sim Q/c} 1 \ll \frac{Q^{1 + \varepsilon}}{C},}
and this concludes the proof. 
\end{proof}

\subsection{Calculation of $\mathcal V_L$} \label{sec:proofofVL(u)}
Recall that
$$ L(p_1\cdots p_n,q_1 \cdots q_n; C) = \sum_{c \leq C} \mu(c) \sum_{\substack{d | p_1 \cdots p_n - p_{n+1} \cdots p_{2n} \\ (cd, p_iP) = 1 }} \frac{W(cd/Q)}{\phi(cd)} \phi(d),$$
where all the primes $p_i$ and $q_j$ are pairwise distinct.  The condition  $d|p_1\cdots p_n-p_{n+1} \cdots p_{2n}$ implies $ ( d,p_i) = 1$ since the primes are distinct, so we can drop the condition $(d,p_i)=1$ from $ 
L(p_1 \cdots p_n,p_{n+1} \cdots p_{2n})$. For the condition $(d, P) = 1$, we express it as $\sum_{b | (d, P)} \mu(b).$
Therefore, we have
$$ L(p_1 \cdots p_n,q_1 \cdots q_n; C) = \sum_{\substack{c \leq C \\ (c, p_iP) = 1}} \mu(c) \sum_{b | P} \mu(b) \sum_{\substack{d \\ db | p_1 \cdots p_n - p_{n+1} \cdots p_{2n} \\  }} \frac{W(cdb/Q)}{\phi(cdb)} \phi(db).$$
We now use the identity (e.g see Section 3.4 of \cite{CLLR2014}) 
$$ \frac{\phi(db)}{\phi(cdb)} = \frac{1}{\phi(c)} \sum_{a | c, a | db}\frac{\mu(a)}{a}.$$
Since $(c, P) = 1$ and $b|P,$ we have $(b, c) = 1$, and the condition $a| c, a|db$ is equivalent to $a | c, a|d.$ Hence
we get
\begin{align*}
L(p_1 \cdots p_n,p_{n+1} \cdots p_{2n}; C) = &\underset{\substack{ c \leq C, a|c \\ (c, p_iP) = 1 } }{\sum \sum} \frac{\mu(a) \mu(c)}{a\phi(c)}  \sum_{b|P}\mu(b) \sum_{\substack{d \\ dab|p_1 \cdots p_n - p_{n+1} \cdots p_{2n}}} W\left( \frac{cdab}{Q}\right).
\end{align*}
We write $dabe = |p_1 \cdots p_n - p_{n+1} \cdots p_{2n}|$ and change the sum over $d$ to the sum over $e.$ Introducing Dirichlet characters to replace the condition $abe | p_1 \cdots p_n - p_{n+1}\cdots p_{2n}$, we obtain that
\begin{align*}
&L(p_1 \cdots p_n,p_{n+1} \cdots p_{2n}; C) \\ 
&= \underset{\substack{ c \leq C, a|c \\ (c, p_iP) = 1 } }{\sum \sum} \frac{\mu(a) \mu(c)}{a\phi(c)}  \sum_{b|P}\mu(b) \sum_e W \left( \frac{c|p_1 \cdots p_n-p_{n+1} \cdots p_{2n}| }{Qe} \right)  \frac{1}{ \phi(abe) } \\
& \quad \times \sum_{\Psi \shortmod{abe} } \Psi (p_1 \cdots p_n) \overline{\Psi}(p_{n+1} \cdots p_{2n}). 
\end{align*}
By the support of $W$, we have $e \leq k_0 \frac{CX^n}{Q}$, where $k_0$ is a fixed constant depending only on the support of the functions $f_i$ and $W$.
By Mellin transform of $W$, and the identity
\est{
|n_1 - n_2|^{-s} = \frac{1}{2\pi i} \int_{(\delta)} \frac{\Gamma(1-s)\Gamma(z)}{\Gamma(1 -s + z)} \big ( n_1^{z - s} n_2^{-z} + n_2^{z - s} n_1^{-z} \big )
\, d z
}
which is valid for $ n_1 \neq n_2 $, $ \delta > 0$ and $ \Rep(s) < 0$, we can write
\est{L(p_1 \cdots p_n,p_{n+1} \cdots p_{2n}; C) = L_1(p_1 \cdots p_n,p_{n+1} \cdots p_{2n}; C) + L_2(p_1 \cdots p_n,p_{n+1} \cdots p_{2n}; C)}
where
\begin{align*}
L_1(n_1,n_2; C) & :=\frac{1}{(2\pi i)^2} \int_{(-\varepsilon_1)} \int_{(\delta)}\widetilde{W}(s) Q^s \frac{\Gamma(1-s)\Gamma(z)}{\Gamma(1-s+z)}\underset{\substack{ c \leq C, a|c \\ (c, n_1n_2P) = 1 } }{\sum \sum} \frac{\mu(a) \mu(c)}{a\phi(c)c^s}  \\
&\quad \times \sum_{b| P} \mu(b)\sum_{e \ll \frac{CX^n}{Q}} \frac{e^s}{ \phi(abe) }\sum_{\Psi \shortmod{abe} } \Psi (n_1) \overline{\Psi}(n_2)n_1^{z-s}n_2^{-z} \> dz \> ds, 
\end{align*}
and $L_2(n_1, n_2; C)$ is defined analogously, replacing $n_1^{z-s}n_2^{-z}$ by $n_1^{-z}n_2^{z-s}$. Now we split $L(n_1,n_2; C)$ into two parts $ L_0 (n_1, n_2; C)$ and $L_E (n_1, n_2; C) $, where $L_0(n_1, n_2; C)$ is the contribution coming from the principal character
$\Psi_0$ and $L_E(n_1, n_2; C)$ is the contribution coming from the remaining
non-principal characters. Accordingly, we denote $ \mathcal{V}_{L_0}$ and $ \mathcal{V}_{L_E}$ to be the contribution to $\mathcal V_L$ from $L_0$ and $L_E$ respectively, and write
\begin{equation} \label{VLsplittoL0andLE}
    \mathcal V_{L} = \mathcal V_{L_0} + \mathcal V_{L_E}.
\end{equation}
\vskip 0.1in
\noindent \textbf{Calculation of $ \mathcal{V}_{L_E}$.}    
We show the following lemma.
\begin{lem} \label{lem:VLE}
Assume GRH. Let the notations be as above. Then we have 
\est{ \mathcal{V}_{L_E} \ll \frac{CX^nQ^{\varepsilon}}{Q}.}
The implied constant in the error term depends only on $n,\eta, \varepsilon_0, \varepsilon$ and the smooth functions $f_i$ and $W$.
\end{lem}

\begin{proof}
Explicitly, we write 
\begin{align}\label{Eq: Initial Steps L_E}
\mathcal{V}_{L_E} &=  \frac{1}{(2\pi i)^2}\int_{(-\varepsilon_1)}\int_{(\delta)} \hW(s) Q^s\frac{\Gamma(1-s)\Gamma(z)}{\Gamma(1-s+z)}   \sum_{\substack{c \leq C \\ (c, P) = 1}} \frac{\mu(c)}{c^s\phi(c)} \sum_{ a | c } \frac{\mu(a)}{a} \sum_{b| P} \mu(b)\notag \\
& \quad \times     \sum_{\substack{ e \ll \frac{X^nC}{Q}}} \frac{e^s}{\phi(abe)} \sum_{\Psi \neq \Psi_0 \mod {abe}} \bigg[\mathfrak V_{L}(s- z,  z; \Psi) + \mathfrak V_L(z, s-z; \Psi) \bigg]\> dz \> ds,
\end{align}
where 
\es{\label{def:mathfrakV}\mathfrak V_{L}(\alpha, \beta; \Psi) &:= \sumsh_{\substack{p_1,\dots , p_{2n}  \\ (ceP, p_i)= 1 }} \prod_{i = 1}^n \frac{\log p_i \, \Psi(p_i)}{ p_i^{\frac 12 + \alpha}} f_{i}\left( \frac{p_i}{X}\right)\prod_{j = n+1}^{2n} \frac{\log p_j \, \overline{\Psi(p_j)}}{p_j^{\frac 12  + \beta}} f_{j}\left( \frac{p_j}{X}\right)  . }
We apply the combinatorial sieve (Lemma \ref{lem:cs}) and obtain that
\est{
\mathcal{V}_{L_E} &=  \frac{1}{(2\pi i)^2}\int_{(-\varepsilon_1)}\int_{(\delta)} \hW(s) Q^s\frac{\Gamma(1-s)\Gamma(z)}{\Gamma(1-s+z)}   \sum_{\substack{c \leq C \\ (c, P) = 1}} \frac{\mu(c)}{c^s\phi(c)} \sum_{ a | c } \frac{\mu(a)}{a}\sum_{b| P} \mu(b) \\
&  \quad \times     \sum_{\substack{ e \ll \frac{X^nC}{Q}}} \frac{e^s}{\phi(abe)} \sum_{\Psi \neq \Psi_0 \mod {abe}} \sum_{\underline{G} \in \Pi_{2n}} \mu^*(G) \bigg [S(\underline{G}; s - z, z; \Psi) + S(\underline{G}; z, s- z; \Psi)\bigg ] \> dz \> ds
}
where as in \eqref{def:SunderlineG}, we set 
\est{ S(\underline{G}; \alpha , \beta; \Psi) :=  \prod_{j = 1}^{\nu} \mathcal  S_P(G_j; \alpha, \beta; \Psi),}
and $\mathcal S_P(G_j; \alpha, \beta; \Psi)$ is defined as in  \eqref{def:SPGj}.  For $|G_j| \geq 2,$ by the Prime Number Theorem,
$$ \mathcal S_P(G_j; s-z, z; \Psi) \ll X^{|G_{j}'|(\varepsilon_1 + \delta) - |G_{j}''|\delta} \sum_{p \ll X} \frac{\log^2 p}{p} \ll  X^{|G_{j}'|(\varepsilon_1 + \delta) - |G_{j}''|\delta}Q^{\varepsilon}, $$
and similarly
$$ \mathcal S_P(G_j; z, s-z; \Psi)  \ll  X^{-\delta|G_{j}'| + |G_{j}''|(\varepsilon_1 + \delta)}Q^{\varepsilon}. $$
We obtain the same bound for $|G_j| = 1$ using Lemma \ref{lem:sumnonprincChar} instead, with an additional factor of $\log (\lvert s \rvert+\lvert z \rvert+3)$. Thus we obtain
\est{S(\underline{G}, s - z, z; \Psi) &\ll X^{\sum_{j = 1}^{\nu} [|G_j'|(\varepsilon_1 + \delta) - |G_j''|\delta] } Q^{\varepsilon} \log (\lvert s \rvert+\lvert z \rvert+3) \\
&\ll X^{2n(\varepsilon_1 + \delta)}Q^{\varepsilon} \log (\lvert s \rvert+\lvert z \rvert+3),}
and similarly,
\est{ S(\underline{G}, z, s-z; \Psi) \ll  X^{2n(\varepsilon_1 + \delta)}Q^{\varepsilon} \log (\lvert s \rvert+\lvert z \rvert+3).}
Therefore, we get
\es{ \label{boundVLEind} 
 \mathcal V_{L_E} &\ll  \int_{(-\varepsilon_1)}\int_{(\delta)} Q^{-\varepsilon_1}\left| \hW(s) \frac{\Gamma(1-s)\Gamma(z)}{\Gamma(1-s+z)} \right|  \sum_{\substack{c \leq C }} \frac{c^{\varepsilon_1}}{\phi(c)} \sum_{ a | c } \frac{1}{a}   \sum_{b| P} \mu^2(b)\\
 &\quad \times   \sum_{\substack{ e \ll \frac{X^nC}{Q}}} e^{-\varepsilon_1} X^{2n(\varepsilon_1 + \delta)}Q^{\varepsilon}  \log (\lvert s \rvert+\lvert z \rvert+3) \>|dz| \> |ds|  \\
 &\ll 2^{\eta}\frac{CX^nQ^{\varepsilon}  }{Q} \ll \frac{CX^nQ^{\varepsilon}}{Q} ,
}
upon choosing $\varepsilon_1$ and $\delta$ sufficiently small in terms of $\varepsilon$. Here we have used the fact that the $z$ integral converges because the Gamma factor decays like $(1+\lvert \operatorname{Im}z \rvert)^{-1-\varepsilon_1}$. This completes the proof.
\end{proof}

\noindent \textbf{Calculation of $ \mathcal{V}_{L_0}$.} Explicitly, we write 
\es{\label{Eq: Initial Steps L_0}
\mathcal{V}_{L_0} &=  \frac{1}{(2\pi i)^2}\int_{(-\varepsilon_1)}\int_{(\delta)} \hW(s) Q^s\frac{\Gamma(1-s)\Gamma(z)}{\Gamma(1-s+z)}   \sum_{\substack{c \leq C \\ (c, P) = 1}} \frac{\mu(c)}{c^s\phi(c)} \sum_{ a | c } \frac{\mu(a)}{a} \sum_{b|P} \mu(b)\\
& \quad \times     \sum_{\substack{ e}} \frac{e^s}{\phi(abe)} \bigg[\mathfrak V_{L}(s- z,  z; \Psi_0) + \mathfrak V_{L}(z, s-z; \Psi_0)\bigg] \> dz \> ds,
}
where $\Psi_0$ is a trivial character modulo $abe$, and $\mathfrak V_L(s-z, z; \Psi_0)$ is defined in \eqref{def:mathfrakV}. Note that we have extended the sum over $e$ to infinity at a cost of no error. Taking the sum over $e$ inside and applying Lemma \ref{lem:sumVarphid}, we have
\es{\label{Eq: Initial Steps L_0 ver2}
\mathcal{V}_{L_0} &=  \frac{1}{(2\pi i)^2} \int_{(-\varepsilon_1)}\int_{(\delta)} \hW(s) Q^s\frac{\Gamma(1-s)\Gamma(z)}{\Gamma(1-s+z)}   \sum_{\substack{c \leq C  \\ (c, P) = 1}} \frac{\mu(c) }{c^s\phi(c)} \sum_{ a | c } \frac{\mu(a)R_{-s}(a)}{a\phi(a)}\\
&  \quad \times \zeta(1 - s) K(-s)   \sum_{b|P} \frac{\mu(b)R_{-s}(b)}{\phi(b)}   \bigg[\mathfrak H_{L}(s,s- z,  z) + \mathfrak H_{L}(s,z, s- z)  \bigg] \> dz \> ds ,
}
where we set
\begin{align*}
\mathfrak H_{L}(s, \alpha, \beta) := \sumsh_{\substack{p_1,\dots , p_{2n}  \\ (cP, p_i)= 1 }} \prod_{i = 1}^n \frac{\log p_i }{ p_i^{\frac 12 + \alpha}} f_{i}\left( \frac{p_i}{X}\right)B_{-s}R_{-s}(p_i)\prod_{j = n + 1 }^{2n} \frac{\log p_{j} }{p_j^{\frac 12 + \beta}} f_j\left( \frac{p_j}{X}\right)B_{-s}R_{-s}(p_j)  . 
\end{align*}
For clarity, we mention that $\mathfrak H_{L}(s, \alpha, \beta)$ is almost the same as $\mathfrak V_{L}(z, s-z; \Psi_0)$ up to the additional factors $B_{-s}R_{-s}$ that arise after summing over $e$.
\par
Our goal now is to evaluate $\mathfrak H_{L}(s, \alpha, \beta)$. From the combinatorial sieve (Lemma \ref{lem:cs}), 
\est{\mathfrak H_L( s, \alpha, \beta) = \sum_{\underline{G} \in \Pi_{2n}} \mu^*(\underline{G}) \mathcal J(\underline{G}; s, \alpha, \beta)}
where $\underline G, G_\ell', G_\ell''$ are defined in \eqref{def:underlineGandGj},  
\est{\mathcal J(\underline{G};  s, \alpha, \beta) = \prod_{ \ell = 1}^{\nu} \mathcal K(G_{\ell}; s, \alpha, \beta),}
and
\es{\label{def:K(G_ell)}\mathcal K(G_{\ell}; s, \alpha, \beta) =   \sum_{(p, cP) = 1} \left(\frac{\log p }{ p^{\frac 12 + \alpha}}  B_{-s}R_{-s}(p) \right)^{|G_{\ell}'|} \left( \frac{\log p }{p^{\frac 12+ \beta}} B_{-s}R_{-s}(p) \right)^{|G_{\ell}''|}\prod_{i \in G_{\ell}} f_{i}\left( \frac{p}{X}\right)   .}
For $G_{\ell} = \{i\}$, we write 
\begin{align}\label{Eq: BreakingK}
\mathcal K(G_\ell; s, \alpha, \beta) = \sum_{j = 1}^3 \mathcal K_j(G_\ell; s, \alpha, \beta)
\end{align}
 where
\es{\label{def:K_j(Gell)iln}
\mathcal K_1(G_{\ell};s, \alpha, \beta) &= \widetilde f_i(\tfrac 12 - \rho )X^{\frac12 - \rho} \\
\mathcal K_2(G_{\ell}; s, \alpha, \beta) &= -\widetilde f_i(\tfrac 12 - \rho  - 1 + s)X^{\frac12 - \rho -1 + s} \\
\mathcal K_3(G_{\ell}; s,  \alpha, \beta)  &= \mathcal K(G_{\ell}; s, \alpha, \beta) -  \sum_{j = 1}^2 \mathcal K_j(G_{\ell}; s, \alpha, \beta ),}
 and
 \begin{equation} \label{def:rhotoalpandbetinKj}
 \rho = \left\{ \begin{array}{ll}  \alpha & \textrm{if} \ \ 1 \leq i \leq n \\  \beta & \textrm{if} \ \  n+ 1 \leq i \leq 2n. \end{array} \right.
\end{equation}
Let $\gamma = \min\{ \tRe(\alpha), \tRe(\beta)\}.$ For $\Rep(s) \leq \frac{3}{2} - \varepsilon$ and $\lvert  \Rep(\alpha)\rvert , \lvert \Rep(\beta)\rvert \leq \varepsilon$, applying Lemma \ref{lem:primeSL}, we have the bound
\es{  \label{boundK3Gell} &\mathcal K_3( G_{\ell}; s, \alpha, \beta)  \\ &=    O\bigg( [X^{-\gamma} + X^{-\tRe(\gamma + 1 - s)}] \log^2 (Q ( |\alpha| + |\beta| + |s| +3)\big) + \sum_{\substack{p \sim X \\ p | cP}} \frac{\log p}{p^{\frac 12 + \gamma}}\bigg) .}
Define
\begin{align*}
 \Pi'_{2n}= \{ \underline{G} = \{ G_1 , \dots, G_\nu \} \in \Pi_{2n} :   \ |G_j| = 1   \textrm{ for some }  j \leq \nu   \},
 \end{align*}
 and for $\underline{G} = \{ G_1 , \dots, G_\nu \} \in \Pi_{2n}$, we set
 \begin{align*}
I_{\underline{G}, 1 } = \{ j \leq \nu : | G_j | = 1 \}, \quad \textrm{and} \quad  I_{ \underline{G}, 2 } = \{ j \leq \nu : |G_j | \geq 2 \}. 
\end{align*}
Then we have
 \begin{align*}
 \mathcal J(\underline{G}; s, \alpha, \beta)  & =    \prod_{j \in I_{\underline{G}, 1 } }\bigg(  \sum_{d_j = 1,2,3}  \mc K_{d_j } (G_j; s, \alpha, \beta) \bigg) \prod_{j  \in I_{\underline{G}, 2 } }  \mc K (G_j; s, \alpha, \beta) \\
  & = \bigg(  \sum_{   d_j = 1,2,3  \textrm{ for }  j \in I_{\underline{G}, 1 }   }  \ \prod_{j \in I_{\underline{G}, 1 }}  \mc K_{d_j } (G_j; s, \alpha, \beta) \bigg) \prod_{j  \in I_{\underline{G}, 2 } }   \mc K (G_j; s, \alpha, \beta). 
 \end{align*}
 Let $\tRe(s)=-\varepsilon_1$ sufficiently small in terms of $\varepsilon$ and $\lvert  \Rep(\alpha)\rvert , \lvert \Rep(\beta)\rvert \leq \varepsilon$. If $\underline{G}  \in \Pi_{2n} \setminus \Pi'_{2n}  $ then $ |G_j | \geq 2 $ for every $j$. Then we have
$$ \mc J (\underline{G}; s, \alpha, \beta) = O( Q^{\varepsilon} ),$$
for all $\underline{G}  \in \Pi_{2n} \setminus \Pi'_{2n}  $ by applying the Prime Number Theorem. Therefore, the contribution from such terms to \eqref{Eq: Initial Steps L_0 ver2} is $O(Q^{\varepsilon})$, upon choosing $\varepsilon_1$ and $\delta$ sufficiently small depending on $\varepsilon$. For $ \underline{G} \in \Pi_{2n}'$, there exists some $G_{\ell}$ with $\lvert G_{\ell} \rvert =1$ since
$$ \mathcal K_j(G_{\ell}; s, \alpha, \beta) \ll Q^{\varepsilon} \log^2 (Q (|\alpha| + |\beta| + |s| +3))$$
for $j = 2, 3.$ Therefore, for $ \underline{G} \in \Pi_{2n}'$, we have
\begin{align} \label{CKprime def}
\mc J (\underline{G}; s, \alpha, \beta)  = \mc J' (\underline{G}; s, \alpha, \beta) + O( Q^{\varepsilon}\log^{4n} (Q ( |\alpha| + |\beta| + |s|+3 ))),
\end{align}
where
\begin{equation*}
 \mc J'(\underline{G}; s, \alpha, \beta) : = \bigg(  \sum_{  \substack{  d_j = 1,2,3 \ \textrm{for }  j \in I_{\underline{G}, 1 } \\    d_j = 1  \ \textrm{for some }  j \in I_{\underline{G}, 1 }          }   }  \ \prod_{j \in I_{\underline{G}, 1 }} \mc K_{d_j } (G_j; s, \alpha, \beta) \bigg) \prod_{j  \in I_{\underline{G}, 2 } }  \mc K(G_j ; s, \alpha, \beta)   . 
 \end{equation*}
The contribution from the error term in \eqref{CKprime def} to \eqref{Eq: Initial Steps L_0 ver2} is again $O(Q^{\varepsilon})$. In conclusion, we arrive at
\begin{align} \label{eqn:decomposeVL0step1}
 \mc V_{L_0} & = \sum_{ \underline{G} \in \Pi'_{2n} } \mu^* ( \underline{G}) \, \mc V_{L_0}' (\underline{G}) + O(Q^\varepsilon),
 \end{align}
 where
 \begin{align}
\mc V'_{L_0}(\underline{G})   
 &: =    \frac{1}{(2\pi i)^2} \int_{(-\varepsilon_1)}\int_{(\delta)} \hW(s) Q^s\frac{\Gamma(1-s)\Gamma(z)}{\Gamma(1-s+z)}   \sum_{\substack{c \leq C  \\ (c, P) = 1}} \frac{\mu(c) }{c^s\phi(c)} \sum_{ a | c } \frac{\mu(a)R_{-s}(a)}{a\phi(a)} \notag \\
&  \quad \times     \zeta(1 - s) K(-s)  \sum_{b|P} \frac{\mu(b)R_{-s}(b)}{\phi(b)}  \bigg [\mc J'(\underline{G}; s,  s- z,  z) + \mc J'(\underline{G}; s, z, s- z)  \bigg] \> dz \> ds . \label{def:V'L0} 
 \end{align} 
\vskip 0.2in

\noindent{\bf Combine $\mathcal V_{U_0}$ and $\mathcal V_{L_0}$.} We prove the following lemma.
\begin{lem} \label{lem:MUplusVL0}
Assume GRH. Let the notations be as above. Then we have
\est{\mc M_U + \mathcal V_{L_0} = \mc V_{L_0, int}+ O(Q^\varepsilon), }
where $\mc {M}_U$ is as defined in \eqref{def:MU},
\est{\mathcal V_{L_0, int} = \sum_{ \underline{G} \in \Pi'_{2n} } \mu^* ( \underline{G}) \, \mc V_{L_0, int}' (\underline{G}),}
and 
\es{\label{def:V'L0int} \mc V'_{L_0, int}(\underline{G})   
 &: =    \frac{1}{(2\pi i)^2} \int_{(1 - \tfrac{1}{\log Q})}\int_{(1/2)} \hW(s) Q^s\frac{\Gamma(1-s)\Gamma(z)}{\Gamma(1-s+z)}   \sum_{\substack{c \leq C \\(c, P) = 1 }} \frac{\mu(c) }{c^s\phi(c)} \sum_{ a | c } \frac{\mu(a)R_{-s}(a)}{a\phi(a)}\\
&  \quad \times     \zeta(1 - s) K(-s) \sum_{b|P} \frac{\mu(b)R_{-s}(b)}{\phi(b)}  \bigg[\mc J'(\underline{G}; s,  s- z,  z) + \mc J'(\underline{G}; s, z, s- z)  \bigg] \> dz \> ds .}
The implied constant in the error term depends only on $n,\eta, \varepsilon_0, \varepsilon$ and the smooth functions $f_i$ and $W$.
\end{lem}
\begin{proof}
Applying Lemma \ref{lem:cs} to $\mathcal M_U$ and following the same argument that we used for $\mathcal V_{L_0}$, we obtain that
 \begin{align*} 
 \mc {M}_U & =\sum_{ \underline{G} \in \Pi'_{2n} } \mu^* ( \underline{G}) \, \mc M_{U}' (\underline{G}) + O(Q^\varepsilon),
 \end{align*}
 where
  \est{ 
  \mc {M}'_{U} (\underline{G})    := &      - \widetilde W(0)  K(0) B_0R_0(P)\sum_{\substack{c \leq C \\ (c, P) = 1}} \frac{\mu(c)R_0(c)}{\phi(c)} \mc J'(\underline{G}; 0, 0, 0 ).}
Therefore, it suffices to show that
\begin{align}\label{Eq: Reduced Objective}
 \mc {M}'_{U} (\underline{G} )+ \mc V_{L_0}'(\underline{G} ) = \mc V_{L_0, int}'(\underline{G}).
\end{align}
In $\mathcal V'_{L_0}(\underline{G})$ defined in \eqref{def:V'L0}, we  shift the integral over $z$ to $\Rep(z) = \frac12 $ and then the integral over $s$ to $s = 1 - \frac{1}{\log Q}$. Note that for each $\underline{G}  \in \Pi'_{2n}  $, the integral over $s$ and $z$ are absolutely convergent due to the factor $\widetilde{W}(s)$, and the presence of the factors $\widetilde{f}(\tfrac 12 - s + z ) $ or $\widetilde{f}(\tfrac 12 - z)$ because $d_j=1$ for some $j \in I_{\underline{G}, 1 }$. Since $ \zeta(1-s) $ has a simple pole at $s=0$ with the residue $ -1$, we obtain
\begin{align}\label{Eq: Contour Shifting}
\mathcal V'_{L_0}(\underline{G}) = \mc M_{L_0}'(\underline{G}) + \mathcal V_{L_0, int}'(\underline{G}),
\end{align}
  where $\mathcal V_{L_0, int}'(\underline{G})$ is defined in \eqref{def:V'L0int},  
 and  \est{\mc M_{L_0}'(\underline{G}) &=   \hW(0) K(0)\sum_{\substack{c \leq C  }} \frac{\mu(c) }{\phi(c)} \sum_{ a | c } \frac{\mu(a)R_0(a)}{a\phi(a)} \sum_{b|P} \frac{\mu(b)R_{0}(b)}{\phi(b)}   \\
&  \quad \times    \frac{1}{2\pi i} \int_{(1/2)}  \frac{\Gamma(z)}{\Gamma(1 + z)}   \bigg[\mc J'(\underline{G}; 0,  - z,  z) + \mc J'(\underline{G}; 0, z, - z)  \bigg] \> dz  .}
We replace $\frac{\Gamma(z)}{\Gamma(1 + z)}$ by $\frac{1}{z}$. Moreover, we have the relations 
\est{\sum_{ a | c } \frac{\mu(a)R_0(a)}{a\phi(a)} = \prod_{p | c} \left( 1 - \frac{R_0(p)}{p(p-1)}\right) = R_0(c),}
and 
\est{ \sum_{b|P} \frac{\mu(b)R_{0}(b)}{\phi(b)}  = B_0R_0(P).}
The Cauchy Residue Theorem yields
  \est{   \frac{1}{2 \pi i } \int_{(1/2)}        \mc J'(\underline{G}; 0 ,  -z, z )     \frac{  dz}{z} &=  \frac{1}{2 \pi i } \int_{(- 1/2)}        \mathcal J'(\underline{G}; 0 ,  -z, z )      \frac{  dz}{z} + \mathcal J'(\underline{G}; 0 ,  0, 0 ) \\
  &= -\frac{1}{2 \pi i } \int_{( 1/2)}        \mathcal J'(\underline{G}; 0 ,  z, -z )      \frac{  dz}{z} + \mathcal J'(\underline{G}; 0 ,  0, 0 ). }
Therefore we obtain that 
$$ \mathcal M_{L_0}'(\underline{G}) = -\mathcal M_U'(\underline{G}), $$
and \eqref{Eq: Reduced Objective} follows by \eqref{Eq: Contour Shifting}. This completes the proof.
\end{proof}
\vskip 0.2in
\noindent {\bf Calculation of $\mathcal V_{L_0, int}$.} 
We show the following lemma. 
\begin{lem} \label{lem:VLint} Assume GRH. Let the notations be as above. Then we have
\est{\mathcal V_{L_0, int} &=      \frac{A_0 Q \log Q}{2\pi } \int_{-\infty}^{\infty}  \prod_{i = 1}^n\widetilde f_i(it) \prod_{i = n+1}^{2n}\widetilde f_i(-it) \> dt \\
&\quad \times \sumtwo_{\substack{A \subset [n], \ B \subset \{n+1,\dots, 2n\} \\ \alpha(|A| + |B| - n) > 1 \\ |A| + |B| \geq n + 1 }}  (-1)^{|A| + |B|}\bigg [1 - \alpha(|A| + |B| - n)\bigg]  + O(Q),}
where $A_0$ is defined as in \eqref{def:AconstinNQ}. The implied constant in the error term depends only on $n,\eta, \varepsilon_0$ and the smooth functions $f_i$ and $W$.
\end{lem}

\begin{proof}
For the contribution from $\mathcal J'(\underline{G}; s, z, s - z)$, we make a change of variable from $z$ to $s- z$, and write
\begin{equation*}\begin{split}
 \mc V_{L_0, int}'(\underline{G})   
 &: =    \frac{1}{(2\pi i)^2} \int_{(1 - \tfrac{1}{\log Q})}\int_{(1/2)} \hW(s) Q^s \Gamma_0(s, z)\sum_{\substack{c \leq C \\ (c, P) = 1 }} \frac{\mu(c) }{c^s\phi(c)} \sum_{ a | c } \frac{\mu(a)R_{-s}(a)}{a\phi(a)}\\
&  \quad \times     \zeta(1 - s) K(-s) \sum_{b|P} \frac{\mu(b)R_{-s}(b)}{\phi(b)}  \mc J'(\underline{G}; s,  s- z,  z)    \> dz \> ds,
  \end{split}
  \end{equation*} 
where we set
\es{\label{def:Gamma0sz} \Gamma_0 (s,z) :=   \frac{ \Gamma (1-s) \Gamma (z)}{ \Gamma (1-s+z)} +   \frac{ \Gamma (1-s) \Gamma (s- z)}{ \Gamma (1-z)}. }
Since $\Rep (s) = 1- \tfrac{1}{\log Q}$ and $\Rep (z) = \frac12 $, we have $ ( \Rep(s-z)  , \Rep(z) )  =  (\frac12 - \tfrac{1}{\log Q} , \frac12) $.  Therefore, for $|G_j| \geq 2,$ 
 \begin{equation}\label{Kj bound 1}
\mc{K} ( G_j ; s, s-z, z)  \ll \sum_{p  } \frac{ ( \log p)^2}{p^2   } f\left( \frac{p}{X}\right)   \ll \frac{\log X}{X}.
\end{equation}
Moreover, let $G_j = \{i\}$ for some $1 \leq i \leq n$. Then we have the bounds
\begin{equation}\label{Kj bound 2}\begin{split}
\mc{K} ( G_j ; s, s-z, z) &  \ll \sum_{p \sim X}  \frac{ \log p }{p} \ll 1  , \\
\mc{K}_1 ( G_j ; s, s-z, z) & = \widetilde f(\tfrac 12 - s + z )X^{\frac12 - s + z}   \ll \frac{ 1 }{  1+   | \Imp(s-z ) |^A   }, \\
\mc{K}_{ 2 } ( G_j ; s, s-z, z) & \ll \frac{ 1 }{  1+   | \Imp(z ) |^A   } , \\
\textrm{and} \quad \mc{K}_{3 } ( G_j ; s, s-z, z) &= (\mathcal K - \mathcal K_1 -\mathcal K_2)(G_j; s, s-z, z) \ll 1
\end{split} \end{equation}
for any $A> 0$. Analogous bounds hold in the case when $n+1 \leq i \leq 2n$. In addition, from \eqref{boundK3Gell}, we have the following improved bound for $\mc{K}_{3 }$:
$$ \mc{K}_{3 } ( G_j ; s, s-z, z)   \ll X^{-\frac12}\log^2 (Q (|s-z| + |s| +3)) + \sum_{\substack{p \sim X \\ p|cP} }\frac{\log p}{p}$$
For clarity, we mention here that a direct application of Lemma \ref{lem:primeSL} is not applicable here since $ ( \Rep(s-z)  , \Rep(z) )  =  (\frac12 - \tfrac{1}{\log Q} , \frac12) $. But one can easily rescale the smooth function $f$ in Lemma \ref{lem:primeSL}, which produces the desired $X^{-\frac12}$ factor. This only affects the Mellin transform of $f$, and can be absorbed into the implied constant in the error term which is allowed to depend on $f$.
\par
Since $c \leq C$, and later we will choose $C = Q^{\varepsilon} = o(X),$ we have  
$$\sum_{\substack{p \sim X \\ p|cP} }\frac{\log p}{p} = \sum_{\substack{p \sim X \\ p|P} }\frac{\log p}{p}.$$
If $P = 1$, this sum is zero. If $P = q_1\cdots q_m$ is a square-free number, where $q_i \sim X,$ then
$$ \sum_{\substack{p \sim X \\ p|cP} }\frac{\log p}{p} \ll m \frac{\log X}{X}.$$
Thus we get
\es{\label{boundK3ver2} \mc{K}_{3 } ( G_j ; s, s-z, z)   \ll X^{-\frac12}\log^2 (Q (2 + |s-z| + |s| )),}
the implied constant now allowed to depend on $\eta$.
 Moreover, we have \begin{equation}\label{gamma factors log Q bound}
 | \Gamma_0 (s,z)| = \bigg|  \frac{ \Gamma(1-s) \Gamma(z) }{ \Gamma(1-s+z)} +  \frac{ \Gamma(1-s) \Gamma(s-z) }{ \Gamma(1-z)}  \bigg|  \ll \frac{1}{|s - 1|}, 
 \end{equation}
which holds for  $\Rep (s) = 1- \tfrac{1}{\log Q}$ and $\Rep (z) = \frac12 $. We can also write 
  \begin{equation} \label{eqn:K(-s)}
      K(-s) = \zeta(2 - s) H(s) \ll \frac{1}{|s - 1|}
  \end{equation} 
  where $H(s)$ is absolutely convergent when $\tRe(s) < \frac 32$. Finally, we note that the sum over $c$ in $\mathcal V_{L_0, int}'(\underline{G})$ is convergent.  Therefore, if $\underline{G} \in \Pi'_{2n}$ contains a set $G_j$ with $ |G_j | \geq  2 $, then by the bounds \eqref{Kj bound 1}--\eqref{eqn:K(-s)} above, we have
  \begin{align}
 \mc V_{L_0, int}'  (\underline{G} ) \ll  &  \frac{Q\log Q}{X} \int_{\big(1-\frac 1 {\log Q}\big)} \frac{| \widetilde{\W}(s) |   }{|s - 1|^2}   \int_{(1/2)} \bigg(   \frac{1}{1+     ( \Imp(z-s ))^4 }      +   \frac{ 1}{1+   ( \Imp(z ))^4}  \bigg)  \> |dz |  \> |ds |    \notag \\
  \ll  &  \frac{Q\log Q}{X}   \int_{\big(1-\frac 1 {\log Q}\big)}      \> \frac{| \widetilde{\W}(s) |  }{|s - 1|^2}  \, |ds |  \notag \\
    \ll  &  \frac{Q(\log Q)^2}{X}    \bigg( 1 + \int_{1-1/\log Q -i}^{1-1/\log Q+i}   \frac{ |ds|}{|1-s|^2}  \bigg)   \ll   \frac{Q(\log Q)^3}{X}. \label{boundG_jgeq2}
  \end{align}
We note here again that the $I_{\underline{G}, 1}$ component of $\mathcal J'$ has at least one $d_j =1$ which ensures the convergence of the $z$ integral. Therefore, by the bound \eqref{boundG_jgeq2}, it is enough to consider the case $\underline{G} =  \{ \{ 1 \} , \dots, \{ 2n \} \}   $. We have
\es{ \label{summary:afterremove|G_j|atleast2}    \mathcal V_{L_0, int} =    \sum_{ \substack{ \vecd \in \{1, 2, 3\}^{2n} \\ d_j = 1 \mathrm{~for~some~} j } } \mc {M }_{  \vecd}  + O\left( \frac{Q(\log Q)^3}{X}\right),   }
where 
\es{\label{def:Mvecd}\mc{M}_{\vecd} &:= \frac{1}{(2\pi i)^2} \int_{(1 - \tfrac{1}{\log Q})}\int_{(1/2)} \hW(s) Q^s \Gamma_0(s, z)\sum_{\substack{c \leq C \\ (c, P) = 1  }} \frac{\mu(c) }{c^s\phi(c)} \sum_{ a | c } \frac{\mu(a)R_{-s}(a)}{a\phi(a)}\\
&  \quad \times     \zeta(1 - s) K(-s) \sum_{b|P} \frac{\mu(b)R_{-s}(b)}{\phi(b)} \prod_{j = 1 }^{2n} \mc K_{d_j } (\{j\}; s, s - z, z)     \> dz \> ds .}

If $\vecd \in \{ 1, 2, 3\}^{2n}$ satisfies $d_{j_1}=1$ and $d_{j_2}= 3 $ for some $j_1 $ and $j_2 $, then by  \eqref{Kj bound 2}--\eqref{eqn:K(-s)} and the similar argument to bounding \eqref{boundG_jgeq2}, we obtain that 
  \begin{align*}
  \mathcal M_{\vecd} 
  &\ll \frac{Q\log^5Q}{X^{\frac12}}.    
  \end{align*}
  Hence we derive 
  \es{ \label{summary:afterremoved_j=3}    \mathcal V_{L_0, int} =    \sum_{ \substack{ \vecd \in \{1, 2\}^{2n} \\ d_j = 1 \mathrm{~for~some~} j } } \mc {M }_{  \vecd}  + O\left( \frac{Q\log^5Q}{X^{\frac12}}\right).}
We will further analyze the sum on the right hand side. Let us write
  \est{ \sum_{ \substack{ \vecd \in \{1, 2\}^{2n} \\ d_j = 1 \mathrm{~for~some~} j } } \mc {M }_{  \vecd} = \sum_{ \substack{ \vecd \in \{1, 2\}^{2n}  } } \mc {M }_{  \vecd} -   \mc {M }_{ (2, 2,\dots ,2)}.}
After moving the $z$ integral to $\tRe(z) = \varepsilon/2$, we have 
\est{\mc {M }_{ (2, 2,\dots,2)} &= \frac{1}{(2\pi i)^2} \int_{(1 - \tfrac{1}{\log Q})}\int_{(\varepsilon/2)} \hW(s) Q^s X^{-n + ns } \Gamma_0(s, z)\zeta(1 - s) K(-s) \sum_{\substack{c \leq C \\ (c, P) = 1 }} \frac{\mu(c) }{c^s\phi(c)} \\
&  \quad \times   \sum_{ a | c } \frac{\mu(a)R_{-s}(a)}{a\phi(a)}      \sum_{b|P} \frac{\mu(b)R_{-s}(b)}{\phi(b)}  \prod_{i  = 1}^n\widetilde f_i(-\tfrac 12 + z ) \prod_{i = n+1}^{2n} \widetilde f_i(-\tfrac 12 - z  + s)    \> dz \> ds .}
We now move the $s$ integral to $\tRe(s) = \varepsilon$ and obtain that
\est{\mathcal M_{(2,2,..2)} \ll \frac{Q^{\varepsilon}}{X^n}}
which is small. Therefore,  
\begin{align}\label{Eq: VL_0 Final}
\mathcal V_{L_0, int} = \sum_{ \substack{ \vecd \in \{1, 2\}^{2n}  } } \mc {M }_{  \vecd} + O\left(\frac{Q^{1 + \varepsilon}}{X^{\frac12}}\right),
\end{align}
where 
 \est{  \sum_{ \substack{ \vecd \in \{1, 2\}^{2n}  } } \mc {M }_{  \vecd}
&= \frac{1}{(2\pi i)^2} \int_{(1 - \tfrac{1}{\log Q})}\int_{(\varepsilon/2)} \hW(s) Q^s \Gamma_0(s, z)\zeta(1 - s) K(-s)\sum_{\substack{c \leq C \\ (c, P) = 1 }} \frac{\mu(c) }{c^s\phi(c)}   \\
&  \quad \times \sum_{ a | c } \frac{\mu(a)R_{-s}(a)}{a\phi(a)}  \sum_{b|P} \frac{\mu(b)R_{-s}(b)}{\phi(b)}   \prod_{i = 1}^n   \bigg [X^{\frac12 - s}\widetilde f_i(\tfrac 12 - s + z ) - X^{ - \frac12} \widetilde f_i(-\tfrac 12 + z )\bigg ] \\
& \quad \times \prod_{i = n+1}^{2n} \bigg [X^{\frac12}\widetilde f_i(\tfrac{1}{2} - z ) - X^{-\frac12 + s}\widetilde f_i(-\tfrac 12 - z + s  )\bigg ]    \> dz \> ds. }
We write
\est{& \prod_{i = 1}^n   \bigg [X^{\frac12 - s}\widetilde f_i(\tfrac 12 - s + z ) - X^{ - \frac12} \widetilde f_i(-\tfrac 12 + z )\bigg ]  \prod_{i = n+1}^{2n} \bigg [X^{\frac12}\widetilde f_i(\tfrac{1}{2} - z ) - X^{-\frac12 + s}\widetilde f_i(-\tfrac 12 - z + s  )\bigg ] \\
&= \sum_{A \subseteq [n]} \sum_{B \subseteq \{n+1,\dots, 2n\}} (-1)^{|A| + |B|} X^{(1 - s)(|A| + |B|-n)} F_{A, B}(s, z), }
where 
\est{F_{A, B}(s, z) &:= \prod_{i \in A} \widetilde f_i(\tfrac 12 - s + z ) \prod_{i \in [n] \setminus A} \widetilde f_i(-\tfrac 12 + z )\\
& \quad  \times \prod_{i \in B}\widetilde f_i(\tfrac{1}{2} - z ) \prod_{i \in \{n+1,\dots,2n\}\setminus B} \widetilde f_i(-\tfrac 12 - z + s  ).}
Then we have
\est{\sum_{\substack{ \vecd \in \{1, 2\}^{2n}  } } \mc {M }_{  \vecd} = \sum_{A \subseteq [n]} \sum_{B \subseteq \{n+1,\dots, 2n\}}  (-1)^{|A| + |B|} \mathscr I_{A, B},}
where
\est{\mathscr I_{A, B} &:= \frac{1}{(2\pi i)^2} \int_{(1 - \tfrac{1}{\log Q})}\int_{(\varepsilon/2)} \hW(s) Q^s X^{(1 - s)(|A| + |B| - n)} \Gamma_0(s, z)\zeta(1 - s) K(-s)\\
&\quad \times \sum_{\substack{c \leq C  \\ (c, P) = 1}} \frac{\mu(c) }{c^s\phi(c)} \sum_{ a | c } \frac{\mu(a)R_{-s}(a)}{a\phi(a)} \sum_{b|P} \frac{\mu(b)R_{-s}(b)}{\phi(b)}    F_{A, B}(s, z)  \> dz \> ds. }
We consider the following cases. \\

\noindent \textbf{Case 1:} When $|A| + |B| \leq n$, $(1 - s)(|A| + |B| - n) \leq 0$ for $\tRe(s) < 1$. Then we move contour integration over $s$  to $\tRe(s) = \varepsilon$ and obtain that  $$\mathscr I_{A, B} = O(Q^{\varepsilon}).$$
\vskip 0.1in
\noindent \textbf{Case 2:} When $|A| + |B| \geq n+1$ and $X^{|A| + |B| - n} \leq Q$, we move the $s$ integral to $\tRe(s) = \varepsilon$, and obtain that 
$$\mathscr I_{A, B} = O(Q).$$
\vskip 0.1in
\noindent \textbf{Case 3:} When $|A| + |B| \geq n+1$ and $X^{|A| + |B| - n} > Q$, we move the $s$ integral to $\tRe(s) = 1 + \varepsilon$ and pass the double pole at $s = 1$ arising from $\Gamma_0(s,z)$ and $K(-s)$. Thus we get
\est{\mathscr I_{A, B} &= - Q  \hW(1) \zeta(0)  \log \left( \frac{Q}{X^{|A| + |B| - n}}\right) \frac{2}{2\pi i} \int_{(\varepsilon)} \prod_{i = 1}^n\widetilde f_i(-\tfrac 12  + z) \prod_{i = n+1}^{2n}\widetilde f_i(\tfrac 12 - z ) \> dz \\ &\quad \times \sum_{\substack{c \leq C  \\ (c, P) = 1}} \frac{\mu(c) }{c\phi(c)} \sum_{ a | c } \frac{\mu(a)R_{-1}(a)}{a\phi(a)} \sum_{b|P} \frac{\mu(b)R_{-1}(b)}{\phi(b)}      + O(Q).}
We can extend the sum over $c$ to all positive integer $(c, P) = 1$ with the error term $O\left( C^{-1} Q^{1 + \varepsilon}\right).$ We have the relations
$$ \sum_{\substack{ (c, P) = 1}} \frac{\mu(c) }{c\phi(c)} \sum_{ a | c } \frac{\mu(a)R_{-1}(a)}{a\phi(a)} = \prod_{p \nmid P} \left(1 - \frac{1}{p^2} - \frac{1}{p^3} \right),$$
$$\textrm{and} \quad \sum_{b|P} \frac{\mu(b)R_{-1}(b)}{\phi(b)}  = \prod_{p | P} \left(1 - \frac{1}{p} \right) = B_0(P).$$
Recalling the definition of $A_0$ in \eqref{def:AconstinNQ} and $X = Q^{\alpha}$,  we obtain 
\est{\mathscr I_{A, B} &=  Q  A_0 B_0(P) \prod_{p|P} \left( 1 - \frac{1}{p^2} - \frac{1}{p^3}\right)  \log \left( \frac{Q}{X^{|A| + |B| - n}}\right) \\
&\quad \times \frac{1}{2\pi i} \int_{(1/2)}  \prod_{i = 1}^n\widetilde f_i(-\tfrac 12  + z) \prod_{i = n+1}^{2n}\widetilde f_i(\tfrac 12 - z ) \> dz   + O(Q) \\
&= Q  A_0 B_0(P) \prod_{p|P} \left( 1 - \frac{1}{p^2} - \frac{1}{p^3}\right) \bigg [1 - \alpha(|A| + |B| - n )\bigg ]\log Q \\
&\quad \times \frac{1}{2\pi }\int_{-\infty}^{\infty}  \prod_{i = 1}^n\widetilde f_i(it) \prod_{i = n+1}^{2n}\widetilde f_i(-it) \> dt   + O(Q).}
Thus we obtain
\est{ \sum_{\substack{ \vecd \in \{1, 2\}^{2n}  } } \mc {M }_{  \vecd} &=   A_0 Q \log Q   B_0(P) \prod_{p|P} \left( 1 - \frac{1}{p^2} - \frac{1}{p^3}\right) \frac{1}{2\pi } \int_{-\infty}^{\infty}  \prod_{i = 1}^n\widetilde f_i(it) \prod_{i = n+1}^{2n}\widetilde f_i(-it) \> dt \\
&\quad \times \sumtwo_{\substack{A \subseteq [n], \ B \subseteq \{n+1,\dots, 2n\} \\ \alpha(|A| + |B| - n) > 1 \\ |A| + |B| \geq n + 1 }}  (-1)^{|A| + |B|} \bigg [1 - \alpha(|A| + |B| - n )\bigg ] + O(Q).}
Combining this with \eqref{Eq: VL_0 Final} and collecting all relevant error terms, we arrive at the desired result.
\end{proof}

\subsection{Finishing up the proof of Proposition \ref{prop:Oetasharpsum}}
By \eqref{OetasplittoVUandVL}, \eqref{VUsplitintoU0andUE}, \eqref{VLsplittoL0andLE} and Lemma \ref{lem:VU0}--\ref{lem:VLint}, we obtain
\est{\mathscr O_{n}^{\#}(X) &=       A_0 Q \log Q  B_0(P) \prod_{p|P} \left( 1 - \frac{1}{p^2} - \frac{1}{p^3}\right)  \frac{1}{2\pi}\int_{-\infty}^{\infty}  \prod_{i = 1}^n\widetilde f_i(it) \prod_{i = n+1}^{2n}\widetilde f_i(-it) \> dt \\
&\times \sumtwo_{\substack{A \subseteq [n], \ B \subseteq \{n+1,\dots, 2n\} \\ \alpha(|A| + |B| - n) > 1 \\ |A| + |B| \geq n + 1 }}  (-1)^{|A| + |B|}\bigg [1 - \alpha(|A| + |B| - n)\bigg ]  + O\left(Q + \frac{Q^{1 + \varepsilon}}{C} + \frac{CX^nQ^{\varepsilon}}{Q}\right).}
Since $X^n \ll Q^{2 - \varepsilon_0}$, choose $C = Q^{\varepsilon_0/2}$. Thus 
$$ \frac{Q^{1 + \varepsilon}}{C} + \frac{CX^nQ^{\varepsilon}}{Q} \ll Q^{1 - \varepsilon_0/2 + \varepsilon } \ll Q^{1 -\varepsilon} \ll Q.$$
This gives the error term in the proposition and completes the proof. \qed 

\section{Proof of Theorem \ref{prop:Sav} -- Evaluation of $\mathcal{S}_{av}(X, Q)$} \label{sec: PCS Average}
In this section, we prove Theorem \ref{prop:Sav}. We apply Lemma \ref{lem:explicitformula} to $\mathcal{S}(X, \gamma'_{\chi})$ with the choice 
\[
\widetilde \psi(s) = \widetilde f(s - \tfrac 12 - i\gamma_{\chi'}) X^{s -  \frac 12 - i\gamma_{\chi'}}, \quad \textrm{and} \quad \psi(x) = f\left( \frac{x}{X}\right) x^{-\frac12 - i\gamma_{\chi'} }.
\]
Then we get
\es{\label{S(X,Q)afterexplicitformula}\mathcal{S}(X, \gamma'_{\chi}) = - \sum_{n} \frac{\Lambda(n) \chi(n)}{n^{\frac12 + i\gamma_{\chi'}}} f\left(\frac{n}{X} \right) + O\left( X^{-\frac 12 + \varepsilon}  \right).}
Now we consider the sum over $
\gamma_{\chi'}$ of $\mathcal{S}_{av}(X, Q)$ in \eqref{def:Sav}. We recall that $\widetilde g(ix)$ is real. We apply Lemma \ref{lem:explicitformula} again to the sum over $\gamma_{\chi}'$ when $\widetilde \psi(s) = \widetilde g(s - \frac12) n^{\frac12 - s}$ and $\psi(x) = g(nx)x^{-\frac12}$. This yields
\begin{align}
&\sum_{\gamma'_\chi} \widetilde g(i\gamma'_{\chi}) \tRe \left[ \sum_{n} \frac{\Lambda(n) \chi(n)}{n^{\frac12 + i\gamma'_{\chi}}} f\left(\frac{n}{X} \right) \right] =  \tRe \left[ \sum_{n} \sum_{\gamma'_\chi} \widetilde g(i\gamma'_{\chi}) \frac{\Lambda(n) \chi(n)}{n^{\frac12 + i\gamma'_{\chi}}} f\left(\frac{n}{X} \right) \right]  \notag \\
&=- \tRe\sum_{m, n} \frac{\Lambda(n) \Lambda(m) \chi(n) \overline{\chi(m)}}{\sqrt {mn}} f\left( \frac{n}{X}\right) g\left( \frac{n}{m}\right) \notag \\
&\quad +  \tRe \sum_{n} \frac{\Lambda(n) \chi(n)}{\sqrt n}f\left( \frac{n}{X}\right) \left[g(n)\log \frac{q}{\pi} + G_{\chi, \psi} \right]. \label{eqn1:sumovergamma'}
\end{align}
Note that $g(n) = 0$ as $X \rightarrow \infty$ since $g$ is compactly supported, and $n \sim X$. Moreover, we write
\est{G_{\chi, \psi} &= \frac{1}{4\pi i} \int_{(1)} \widetilde g\left (s - \frac12 \right) n^{\frac12 - s} \frac{\Gamma'}{\Gamma}\left(\frac{s + \fa_{\chi}}{2} \right) \> ds +  \frac{1}{4\pi i} \int_{(1)} \widetilde g\left ( \frac12 - s\right ) n^{s - \frac12} \frac{\Gamma'}{\Gamma}\left(\frac{s + \fa_{\chi}}{2} \right) \> ds \\
&:= G_{\chi, 1} + G_{\chi, 2}.}
We move the contour integration in $G_{\chi, 1}$ to $\tRe(s) = \frac32$, and thus $ G_{\chi, 1} \ll n^{-1},$ and
\begin{align}\label{Eq: Gchi1 Bound}
\sum_{n} \frac{\Lambda(n) \chi(n)}{\sqrt n} f\left( \frac{n}{X}\right) G_{\chi , 1}\ll 1.
\end{align}
For $G_{\chi, 2}$, we move the contour integration to $\tRe(s) = - \frac12$, and there is a pole at $s = 0$ when $\chi$ is even. We have $G_{\chi, 2} \ll n^{-\frac12},$ and so 
\begin{align}\label{Eq: Gchi2 Bound}
\sum_{n} \frac{\Lambda(n) \chi(n)}{\sqrt n} f\left( \frac{n}{X}\right) G_{\chi , 2}\ll 1.
\end{align}
Therefore, we arrive at
\est{\mathcal{S}_{av}(X, Q) = \tRe\frac{\mathcal S(X, Q)}{N(Q)}  + O\left( \frac{1}{\log Q}\right)}
where
\begin{align}\label{Eq: Sav Simplified}
\mathcal S(X, Q)& =  \sum_{q}  W\left( \frac qQ\right) \frac{1}{\phi(q)} \sumstar_{\chi \mod q} \sum_{m, n} \frac{\Lambda(n) \Lambda(m) \chi(n) \overline{\chi(m)}}{\sqrt {mn}} f\left( \frac{n}{X}\right) g\left( \frac{n}{m}\right).
\end{align}
Let $h(x)$ be a smooth compactly support function such that $h(x) = 1$ for all $x \in (a_1, b_1)$, where $a_1 < \min\{a, \frac ab\} < x < \max\{ b, \frac ba\} < b_1.$ Since $f, g$ are compactly supported in $(a, b)$, we have in \eqref{Eq: Sav Simplified},
$$\frac{aX}{b} < \frac{n}{b} < m < \frac{n}{a} < \frac{bX}{a}. $$
Therefore, we can introduce the factor $h(m/X)$ in $\mathcal S(X, Q)$ without changing the value of $\mathcal S(X, Q)$. By the Mellin transform of $g,$ we write $\mathcal S(X, Q)$ as
\est{\frac{1}{2\pi i} \int_{(c)}\widetilde g(s) \sum_{q}  W\left( \frac qQ\right) \frac{1}{\phi(q)} \sumstar_{\chi \mod q} \sum_{m, n} \frac{\Lambda(n) \Lambda(m) \chi(n) \overline{\chi(m)}}{\sqrt {mn}} f_{-s}\left( \frac{n}{X}\right) h_s\left( \frac mX\right) \> ds \\
}
where $h_s(x) = x^s h(x)$ and $f_{-s}(x) = x^{-s}f(x).$ By Theorem \ref{thm:momentsofprimes}, we have
$$ \mathcal S(X, Q) = C_{\alpha}A_0Q(\log Q)\frac{1}{2\pi i } \int_{(c)} \widetilde g(s)  \widetilde {f_{-s}h_{s}}(0) \> ds + O(Q).$$
Theorem \ref{prop:Sav} now follows from the asymptotic for $N(Q)$ in Lemma \ref{lem:NQ} and the relation
\est{\frac{1}{2\pi i } \int_{(c)} \widetilde g(s)  \widetilde {f_{-s}h_{s}}(0) \> ds = \frac{1}{2\pi i } \int_{(c)} \widetilde g(s)   \> ds \int_{0}^{\infty} \frac{f(x)h(x)}{x} \> dx= g(1) \widetilde{f}(0),}
where we remove $h(x)$ since $h(x) = 1$ when $f(x) \neq 0.$  \qed

\section{Proof of Theorem \ref{prop:moments} -- Pair Correlation Moments $\mathcal M_r(X, Q)$} \label{sec: PCS Moments}
When $r = 1$, Theorem \ref{prop:moments} follows from Theorem \ref{prop:Sav}. So from now on, we let $r \geq 2$. Recall that $X = Q^{\alpha}$ where $0<\alpha< \frac{2-\varepsilon_0}{r}$.  We write
 \es{\label{def:MrXQ} \mathcal M_r(X, Q) = \frac{1}{N(Q)}\sum_{q}  W\left( \frac qQ\right) \frac{1}{\phi(q)} \sumstar_{\chi \mod q} T(X), }
 where 
 \es{\label{def:TXgamma'}T(X) := \sum_{\gamma'_\chi} \widetilde g(i\gamma'_{\chi}) \left( \tRe \, \mathcal{S}(X, \gamma'_{\chi})  - C_{\alpha} \widetilde f(0) \right)^{r}.}
\subsection{Reduction to sums over prime powers} 

Define
\es{\label{def:Vr}\mathcal V_r(X, Q) &= \frac{1}{N(Q)}\sum_{q}  W\left( \frac qQ\right) \frac{1}{\phi(q)} \sumstar_{\chi \mod q} \sum_{\gamma'_\chi} \widetilde g(i\gamma'_{\chi}) \left( \mathcal P(X, \gamma'_{\chi})\right)^r, }    
where 
\es{\label{def:PX}\mathcal P(X, \gamma'_{\chi}) := - \tRe \,\sum_{n} \frac{\Lambda(n) \chi(n)}{n^{\frac12 + i\gamma'_{\chi}}} f\left( \frac{n}{X}\right). } 
We shall prove the following proposition.
\begin{prop} \label{prop:momentforprimeterms} Assume GRH. Let $r \in \mathbb N$, $X = Q^{\alpha}$, and $\alpha \in \mathbb R$ satisfying
$$0 < \alpha \leq \frac{2 - \varepsilon_0}{r},$$
for some $\varepsilon_0>0$. Then we have
$$ \mathcal V_r(X, Q) = \mu_r \left(\frac{\alpha \log Q}{2} \widetilde{f^2}(0)\right)^{\tfrac{r}{2}} +  O\left( (\log Q)^{\tfrac{r-1}{2}}\right),$$
where $\mu_r = 1 \cdot 3 \cdot 5 \cdots (r-1)$ if $r$ is even and zero otherwise. The implied constant in the error term depends only on $\alpha, \varepsilon_0, f,g$ and $W.$
\end{prop}

The following lemma demonstrates that Theorem \ref{prop:moments} follows immediately, assuming Proposition \ref{prop:momentforprimeterms} has been established.

\begin{lem} \label{lem:reducetosumoverprimepowerpaircorr} Assume GRH. Let the notations be as above. Then
\begin{equation*}
    \mathcal M_r(X, Q) = \mathcal V_r(X, Q) + O( (\log Q)^{\tfrac{r-1}{2}}),
\end{equation*}
where the implied constant depends only on $\alpha, \varepsilon_0, f,g$ and $W.$
\end{lem}

\begin{proof}
From \eqref{S(X,Q)afterexplicitformula}, we have
\est{&\tRe\, \mathcal{S}(X, \gamma'_{\chi})  - C_\alpha \widetilde f(0) = \mathcal P(X, \gamma'_\chi) + \mathcal J(X, \gamma'_\chi)}
where 
\est{ \mathcal J(X, \gamma'_\chi) &=  \mathcal  E_{\gamma'_{\chi}} - C_\alpha\widetilde f(0). }
Note that $\mathcal J(X, \gamma'_\chi) = O(1)$ since 
$\mathcal E_{\gamma'_\chi} \ll X^{-\frac 12 + \varepsilon}.$
By the Binomial Theorem, \eqref{def:TXgamma'} becomes 
\est{T(X)= \sum_{d = 0}^r {r \choose d} T_{r, d}(X) }
where
\est{ T_{r,d}(X) = \sum_{\gamma'_\chi}\widetilde g(i\gamma'_\chi) \mathcal P(X, \gamma'_\chi)^{d} \mathcal J(X, \gamma'_\chi)^{r - d}. }
When $d < r,$ and $d$ is even, we have $|P(X, \gamma_\chi')|^d = P(X, \gamma_\chi')^d $. Moreover, we recall that $\widetilde g(i\gamma'_\chi) \geq 0$. So we obtain that 
\est{&T_{r, d}(X) \ll \sum_{\gamma'_\chi}\widetilde g(i\gamma'_\chi)  |\mathcal P(X, \gamma'_\chi|^{d} = \sum_{\gamma'_\chi}\widetilde g(i\gamma'_\chi)  \mathcal P(X, \gamma'_\chi)^{d}.}
By Proposition \ref{prop:momentforprimeterms}, the contribution to $\mathcal M_r(X, Q)$ from these terms is 
\est{&\frac{1}{N(Q)} \sum_{q}  W\left( \frac qQ\right) \frac{1}{\phi(q)} \sumstar_{\chi \mod q}  T_{r, d}(X) \\
&\ll \frac{1}{N(Q)} \sum_{q}  W\left( \frac qQ\right) \frac{1}{\phi(q)} \sumstar_{\chi \mod q}  \sum_{\gamma'_\chi}\widetilde g(i\gamma'_\chi)  \mathcal P(X, \gamma'_\chi)^{d} \\
&
\ll (\log Q)^{\frac d2} \ll (\log Q)^{\frac{r - 1}{2}}. }
When $d$ is odd, using the Cauchy--Schwartz inequality, we have 
\est{&\frac{1}{N(Q)} \sum_{q}  W\left( \frac qQ\right) \frac{1}{\phi(q)} \sumstar_{\chi \mod q}  T_{r, d}(X) \\
&\ll \left( \frac{1}{N(Q)} \sum_{q}  W\left( \frac qQ\right) \frac{1}{\phi(q)} \sumstar_{\chi \mod q}  \sum_{\gamma'_\chi}\widetilde g(i\gamma'_\chi)  \mathcal P(X, \gamma'_\chi)^{2d}\right)^{\frac12} \\
&\ll (\log Q)^{\frac d2} \ll (\log Q)^{\frac{r - 1}{2}}. }
Therefore the only remaining term is $d=r$ which is precisely $\mathcal V_r(X, Q)$.
\end{proof}

From now on, we focus on computing $\mathcal V_r(X, Q).$ Define the notation 

\es{\label{Twithbeta}
\mathcal T(\beta; X, Q) := \frac{1}{N(Q)}\sum_{q}  W\left( \frac qQ\right) \frac{1}{\phi(q)} \sumstar_{\chi \mod q} \beta(X).}
By Lemma \ref{lem:powerofRez}, it suffices to understand
\es{\label{def:scrAkell}\mathcal T( \mathcal A_{k\ell}; X, Q) &= \frac{1}{N(Q)}\sum_{q}  W\left( \frac qQ\right) \frac{1}{\phi(q)} \sumstar_{\chi \mod q} \mathcal A_{k\ell}(X), }
where $k, \ell \geq 0,$ $k + \ell = r,$ and 
\es{\label{def:Akell} \mathcal A_{k\ell}( X)  := \sum_{\gamma'_\chi} \widetilde g(i\gamma'_{\chi}) \left( - \sum_{n} \frac{\Lambda(n) \chi(n)}{n^{\frac12 + i\gamma'_{\chi}}} f\left(\frac{n}{X} \right) \right)^{k} \left( - \sum_{n} \frac{\Lambda(n) \overline{\chi(n)}}{n^{\frac12 - i\gamma'_{\chi}}} f\left(\frac{n}{X} \right) \right)^{\ell}.}
Later, we will deduce Proposition \ref{prop:momentforprimeterms} from the following lemma.

\begin{lem} \label{lem:Vklwhenknotequaltol} Assume GRH. Let the notations be as above. For $k \neq \ell,$ we have
\es{ \label{eqnlem:Akellnotequal}\mathcal T( \mathcal A_{k\ell}; X, Q)  \ll  (\log Q)^{\frac{r - 1}{2}}, }
and for $k = \ell = \frac r2$, we have
\es{ \label{eqnlem:Akellequal}\mathcal T( \mathcal A_{k\ell}; X, Q)  = \left( \frac{r}{2}\right)! \left( \alpha \log Q \widetilde f^2(0) \right)^{\frac r2} + O((\log Q)^{\frac{r - 1}{2}}). }
The implied constants in both error terms depend only on $\alpha, \varepsilon_0, f,g$ and $W.$
\end{lem}

\begin{proof} Applying Lemma \ref{lem:explicitformula} with the choice 
\[
\widetilde \psi(s) = \widetilde g\left(s - \frac 12\right) \left( \frac{m_1 \cdots m_{\ell}}{n_1 \cdots n_{k}}\right)^{s - \frac12}, \quad \textrm{and} \quad  \psi(x) = g\left( \frac{n_1 \cdots n_k x}{m_1 \cdots m_{\ell}}\right)x^{-\frac12},
\]
we have
\es{\label{Akellafterexplicitformula}\mathcal A_{k\ell}(X) = (-1)^{r + 1}\mathcal B_{k\ell, 1}(X) +  (-1)^{r + 1}\mathcal B_{k\ell, 2}(X) +  (-1)^{r} \mathcal C_{k\ell}(X) + (-1)^{r} \mathcal D_{k\ell}(X)}
where
\es{ \label{def:Bkell,1} \mathcal B_{k\ell, 1}(X) :=  \sum_{\substack{n_1,\dots , n_k \\ m_1, \dots ,m_\ell}} \prod_{i = 1}^k \frac{\Lambda( n_i) \chi(n_i)}{\sqrt {n_i}} f\left( \frac{n_i}{X}\right)\prod_{j = 1}^{\ell} \frac{\Lambda (m_j) \overline{\chi(m_j)}}{\sqrt {m_j}} f\left( \frac{m_j}{X}\right) \sum_{m} \frac{\Lambda(m) \overline{\chi(m)}}{\sqrt m} g\left( \frac{n_1 \cdots n_k}{m_1 \cdots m_{\ell} m}\right); }
\es{ \label{def:Bkell,2} \mathcal B_{k\ell, 2}(X) :=  \sum_{\substack{n_1, \dots , n_k \\ m_1,\dots ,m_\ell}} \prod_{i = 1}^k \frac{\Lambda (n_i) \chi(n_i)}{\sqrt {n_i}} f\left( \frac{n_i}{X}\right)\prod_{j = 1}^{\ell} \frac{\Lambda (m_j) \overline{\chi(m_j)}}{\sqrt {m_j}} f\left( \frac{m_j}{X}\right) \sum_{m} \frac{\Lambda(m) {\chi(m)}}{\sqrt m} g\left( \frac{n_1 \cdots n_km}{m_1 \cdots m_{\ell} }\right); }

\es{ \label{def:Ckell} \mathcal C_{k\ell}(X) :=  \log \left(\frac{q}{\pi}\right)\sum_{\substack{n_1,\dots , n_k \\ m_1,\dots ,m_\ell}} \prod_{i = 1}^k \frac{\Lambda (n_i) \chi(n_i)}{\sqrt {n_i}} f\left( \frac{n_i}{X}\right)\prod_{j = 1}^{\ell} \frac{\Lambda( m_j) \overline{\chi(m_j)}}{\sqrt {m_j}} f\left( \frac{m_j}{X}\right)  g\left( \frac{n_1 \cdots n_k}{m_1 \cdots m_{\ell} }\right) ;}
and 
\es{ \label{def:Dkell}\mathcal D_{k\ell}(X) := &\sum_{\substack{n_1,\dots, n_k \\ m_1,\dots ,m_\ell}} \prod_{i = 1}^k \frac{\Lambda (n_i) \chi(n_i)}{\sqrt {n_i}} f\left( \frac{n_i}{X}\right)\prod_{j = 1}^{\ell} \frac{\Lambda (m_j) \overline{\chi(m_j)}}{\sqrt {m_j}} f\left( \frac{m_j}{X}\right) G_{\chi, \psi}.}

For $\mathcal B_{k\ell, 1}(X),$ if $k < \ell$, $\mathcal B_{k\ell, 1}(X) = 0$ since $g$ is compactly supported. If $k \geq \ell$, to bound $\mathcal T(\mathcal B_{k\ell, 1}; X, Q)$, 
we introduce the factor $h\left( \frac{m}{X^{k - \ell}}\right)$, where $h$ is a smooth function with compact support in $(c, d)$, where $0 < c < \frac{a^k}{b^{\ell + 1}}  < \frac{b^k}{a^{\ell + 1}} < d$. Moreover, $h(x) = 1$ when $ \frac{a^k}{b^{\ell + 1}}  \leq x \leq \frac{b^k}{a^{\ell + 1}},$ so that adding this factor  will not change the summation. We can then write $g$ in term of its Mellin transform and obtain that 

\es{ \label{Trkell}\mathcal T(\mathcal B_{k\ell, 1}; X, Q)&= \frac{1}{ N(Q)} \frac{1}{2\pi i} \int_{(0)} \widetilde g(s) \sum_{q}  W\left( \frac qQ\right) \frac{1}{\phi(q)} \sumstar_{\chi \mod q}   \\
&\quad \times  \sum_{n_1,\dots,n_k} \prod_{i = 1}^k \frac{\Lambda( n_i) \chi(n_i)}{n_i^{\frac12 + s}} f\left( \frac{n_i}{X}\right) \sum_{m_1,..,m_{\ell}} \prod_{j = 1}^{\ell} \frac{\Lambda (m_i) \overline{\chi(m_j)}}{m_j^{\frac12 - s}} f\left( \frac{m_j}{X}\right) \\
&\quad \times \sum_m \frac{\Lambda(m) \overline{\chi(m)}}{m^{\frac12 - s}} h\left( \frac{m}{X^{k-\ell}} \right) \> ds.}
Since $\alpha < \frac{2}{r}$, $X^k \leq X^r \ll Q^2,$ and therefore, by Lemma \ref{lem:boundsumnwithLS} we get
$$ \mathcal T(\mathcal B_{k\ell, 1}; X, Q) \ll \frac{1}{Q(\log Q)} \int_{(0)} |\widetilde g(s)| \> ds \ Q(\log Q)^{\frac{k + \ell + 1}{2}} \ll (\log Q)^{\frac{k+ \ell - 1}{2}} = (\log Q)^{\frac{r - 1}{2}}.$$
Similarly, $\mathcal B_{k\ell, 2}(X) = 0$ when $k > \ell$.  For $k \leq \ell, $ by the same argument as bounding $\mathcal T (\mathcal B_{k\ell, 1}; X, Q),$ we have
\begin{align}\label{Bkell2}
\mathcal T (\mathcal B_{k\ell, 2}; X, Q) \ll (\log Q)^{\frac{r - 1}{2}}.
\end{align}
For $\mathcal T(\mathcal D_{k\ell}; X, Q)$, as in Remark \ref{rem:intGammafactor} (choosing $c = \frac12$), we get
\est{\mathcal T&(\mathcal D_{k\ell}; X, Q) \\
&\ll \frac{1}{Q(\log Q)} \sum_{\pm} \int_{-\infty}^{\infty} \left[\left|\frac{\Gamma'}{\Gamma}\left( \frac{1/2 + it }{2}\right)\right| +  \left|\frac{\Gamma'}{\Gamma}\left( \frac{3/2 + it }{2}\right)\right|\right] \widetilde g(it) \\
&\quad  \times \sum_{q} W\left( \frac qQ\right) \frac{1}{\phi(q)} \sumstar_{\chi \mod q} \left|\sum_{\substack{n_1,\dots, n_k \\ m_1,\dots,m_\ell}} \prod_{i = 1}^k \frac{\Lambda (n_i) \chi(n_i)}{n_i^{\frac12 \pm it}} f\left( \frac{n_i}{X}\right)\prod_{j = 1}^{\ell} \frac{\Lambda (m_j) \overline{\chi(m_j)}}{m_j^{\frac12 \mp it}} f\left( \frac{m_j}{X}\right)\right| \> dt.}
By Lemma \ref{lem:boundsumnwithLS}, we have
\begin{align} \label{Dkell}
\mathcal T(\mathcal D_{k\ell}; X, Q) \ll (\log Q)^{\frac{k + \ell}{2} - 1} = (\log Q)^{\frac{r}{2}-1}.
\end{align}
For $k \neq \ell,$ $\mathcal C_{k\ell}(X) = 0$ since $g$ is compactly supported. Therefore, combining all the above bounds, we obtain \eqref{eqnlem:Akellnotequal}.
\par
Now we consider the case when $k = \ell = \frac r2 = \eta$ which happens only when $r$ is even. We let $f_{u}(x) = x^u f(x).$ By the Mellin transform of $g$, we have
\est{\mathcal T(\mathcal C_{\eta\eta}; X, Q) = \mathcal{T}_M(\mathcal C_{\eta \eta}; X, Q) + \mathcal{T}_E(\mathcal C_{\eta \eta}; X, Q)}
where 
\est{\mathcal{T}_M(\mathcal C_{\eta\eta}; X, Q) &:= \frac{\log Q}{N(Q)} \frac{1}{2\pi i} \int_{(c)}\widetilde g(s) \sum_{q} \frac{W(q/Q)}{\phi(q)} \sumstar_{\chi \mod q}
\\
&\quad \times \sum_{\substack{n_1,\dots, n_{\eta} \\ m_1,\dots,m_\eta}} \prod_{i = 1}^{\eta} \frac{\Lambda (n_i) \chi(n_i)}{\sqrt {n_i}} f_{-s}\left( \frac{n_i}{X}\right)\prod_{j = 1}^{\eta} \frac{\Lambda( m_j) \overline{\chi(m_j)}}{\sqrt {m_j}} f_{s}\left( \frac{m_j}{X}\right)  \> ds, }
and 
\est{\mathcal{T}_E(\mathcal C_{\eta \eta}; X, Q) &:= \frac{1}{N(Q)} \frac{1}{2\pi i} \int_{(c)}\widetilde g(s) \sum_{q} \frac{W(q/Q)\log (q/\pi Q)}{\phi(q)} \sumstar_{\chi \mod q}
\\
&\quad \times \sum_{\substack{n_1,\dots, n_{\eta} \\ m_1,\dots,m_\eta}} \prod_{i = 1}^{\eta} \frac{\Lambda (n_i) \chi(n_i)}{\sqrt {n_i}} f_{-s}\left( \frac{n_i}{X}\right)\prod_{j = 1}^{\eta} \frac{\Lambda( m_j) \overline{\chi(m_j)}}{\sqrt {m_j}} f_{s}\left( \frac{m_j}{X}\right)  \> ds. }
By Theorem \ref{thm:momentsofprimes}, we have 
\begin{align}\label{EC}
\mathcal{T}_E(C_{\eta \eta}; X, Q) \ll \frac{Q(\log Q)^{\eta}}{Q(\log Q)} \ll (\log Q)^{\eta - 1}, 
\end{align}
and 
\est{ \mathcal{T}_M(\mathcal C_{\eta \eta}; X, Q) &:= \frac{\log Q A_0Q (\log X)^{\eta}}{N(Q)} \frac{1}{2\pi i} \int_{(c)}\widetilde g(s)   \sum_{ \substack{\sigma: [\eta] \rightarrow [\eta] \\ \sigma \  \textrm{is a bijection}}} \left(\widetilde {f_{-s}f_{s}}(0)\right)^{\eta} \> ds \\
&\quad+ O\left( Q(\log Q)^{\eta - \frac12}\right).}
The number of bijections $\sigma$ is $\eta!$. Moreover, we have
$$ \widetilde {f_{-s}f_{s}}(0) = \int_0^{\infty} \frac{f(x)x^{-s}f(x)x^s}{x} \> dx = \int_0^{\infty} \frac{f^2(x)}{x} \>dx = \widetilde{f^2}(0)$$
Therefore, by Lemma \ref{lem:NQ}, it follows that
\begin{align} \label{MC}
\mathcal{T}_M(\mathcal C_{\eta \eta}; X, Q) &:= \eta!(\alpha \log Q \widetilde{f^2}(0))^{\eta}   + O\left( (\log Q)^{\eta - \frac12}\right).
\end{align}
Combining \eqref{Trkell}--\eqref{MC}, we obtain \eqref{eqnlem:Akellequal}. This completes the proof.
\end{proof}

\subsection{Proof of Proposition \ref{prop:momentforprimeterms}}
By Lemma \ref{lem:powerofRez} and Lemma \ref{lem:Vklwhenknotequaltol}, 
when $r$ is odd and $k + \ell = r$, we must have $k \neq \ell$, and therefore, we get 
$$ \mathcal V_{r}(X, Q) \ll (\log Q)^{\frac{r-1}{2}}.$$
When $r$ is even, the main contribution arises from the case $k = \ell = \frac r2$ which yields 
\est{\mathcal V_r(X, Q) = \frac{1}{2^{r}}{r \choose \frac r2} \left( \frac{r}{2}\right)! (\alpha \log Q \widetilde{f^2}(0))^{\frac r2} + O((\log Q)^{\frac{r - 1}{2}})   }
which equals the desired expression. \qed
\section{Proof of Theorem \ref{thm:tripleRMTmoments NT} - Triple Correlation Moments $\mathcal M^{(3)}_r(X_1,X_2, Q)$} \label{sec: TCS Moments}
 
As in the proof of Lemma \ref{lem:reducetosumoverprimepowerpaircorr}, to establish Theorem \ref{thm:tripleRMTmoments NT}, it suffices to study
\es{\label{def:Vr 3 Cor}\mathcal V^{(3)}_r(X_1,X_2, Q) &:= \frac{1}{N(Q)}\sum_{q}  W\left( \frac qQ\right) \frac{1}{\phi(q)} \sumstar_{\chi \mod q} \sum_{\gamma_\chi} \widetilde g(i\gamma_{\chi}) \left( \mathcal P(X_1,X_2, \gamma_{\chi})\right)^r, }    
where 
\es{\label{def:PX 3Cor}\mathcal P(X_1,X_2, \gamma'_{\chi}) := \tRe \,\sum_{m,n} \frac{\Lambda(n) \Lambda(m)\chi(m) \overline{\chi(n)}}{\sqrt{mn}} f\left( \frac{m}{X_1}\right) f\left( \frac{n}{X_2}\right) \left ( \frac{n}{m} \right)^{i \gamma_{\chi}}. } 
We have the following proposition.
\begin{prop} \label{prop:momentforprimeterms3Cor} Assume GRH. Let $r \in \mathbb N$, $X_1 = Q^{\alpha_1}, X_2 = Q^{\alpha_2}$, and $\alpha_1, \alpha_2 \in \mathbb R$ satisfying
$$\quad 0 < \alpha_1+\alpha_2 \leq \frac{2 - \varepsilon_0}{r}$$
for some $\varepsilon_0>0$. We recall that $\mathcal L_r$ and $\mathcal X_r$ are defined as in Theorem \ref{thm:tripleRMTmoments NT}. Then if $\alpha_1 \neq \alpha_2$, we have
$$ \mathcal V^{(3)}_r(X_1,X_2, Q) = \mathcal{L}_r \prod_{j=1}^{2}\left(\frac{\alpha_j \log Q}{2} \widetilde{f^2}(0)\right)^{\tfrac{r}{2}} +  O\left( (\log Q)^{r-\tfrac{1}{2}}\right),$$
and if $\alpha_1 = \alpha_2 = \alpha,$ then 
$$ \mathcal {V}_r^{(3)}(X_1,X_2, Q) = \mathcal{X}_r\left(\frac{\alpha \log Q}{2} \widetilde{f^2}(0)\right)^{r} +  O\left( (\log Q)^{r-\tfrac{1}{2}}\right).$$
 The implied constants in both equations depend only on $\alpha_1,\alpha_2, \varepsilon_0, f,g$ and $W$.
\end{prop}

To prove Proposition \ref{prop:momentforprimeterms3Cor}, let us define the notation 
\es{\label{Twithbeta3Cor}
\mathcal T(\beta; X_1,X_2, Q) := \frac{1}{N(Q)}\sum_{q}  W\left( \frac qQ\right) \frac{1}{\phi(q)} \sumstar_{\chi \mod q} \beta(X_1,X_2).}
By Lemma \ref{lem:powerofRez}, to evaluate $\mathcal {V}_r^{(3)}(X_1,X_2, Q)$, it suffices to understand
\es{\label{def:scrAkell}\mathcal T( \mathcal A_{k\ell}; X_1,X_2, Q) &:= \frac{1}{N(Q)}\sum_{q}  W\left( \frac qQ\right) \frac{1}{\phi(q)} \sumstar_{\chi \mod q} \mathcal A_{k\ell}(X_1,X_2), }
where $k, \ell \geq 0,$ $k + \ell = r,$ and 
\es{\label{def:Akell 3 Cor} \mathcal A_{k\ell}( X_1,X_2)  &:= \sum_{\gamma_\chi} \widetilde g(i\gamma_{\chi}) \left( \sum_{m,n} \frac{\Lambda(n) \Lambda(m)\chi(m) \overline{\chi(n)}}{\sqrt{mn}} f\left( \frac{m}{X_1}\right) f\left( \frac{n}{X_2}\right) \left ( \frac{n}{m} \right)^{i \gamma_{\chi}} \right)^{k} \\
& \quad \times \left( \sum_{m,n} \frac{\Lambda(n) \Lambda(m)\overline{\chi(m)} \chi(n)}{\sqrt{mn}} f\left( \frac{m}{X_1}\right) f\left( \frac{n}{X_2}\right) \left ( \frac{m}{n} \right)^{i \gamma_{\chi}} \right)^{\ell}.}
The following two lemmas immediately imply Proposition \ref{prop:momentforprimeterms3Cor}.
\begin{lem} \label{lem:Vklwhenknotequaltol 3Cor} Assume GRH. Let the notations be as above. Suppose $\alpha_1 \neq \alpha_2$. For $k \neq \ell,$
\es{ \label{eqnlem:Akellnotequal 3Cor}\mathcal T( \mathcal A_{k\ell}; X_1,X_2, Q)  \ll  (\log Q)^{r-\frac{1}{2}}, }
and for $k = \ell = \frac r2$, we have
\es{ \label{eqnlem:Akellequal 3Cor}\mathcal T( \mathcal A_{k\ell}; X_1,X_2, Q)  = \left( \frac{r}{2}\right)!^2 \prod_{j=1}^2\left( \alpha_j \log Q \widetilde f^2(0) \right)^{\frac r2} + O((\log Q)^{r-\frac{ 1}{2}}). }
The implied constants in both error terms depend at most on $\alpha_1,\alpha_2,\varepsilon_0, f,g$ and $W.$
\end{lem}

\begin{lem} \label{lem:Vklequal 3Cor} Assume GRH. Let the notations be as above. Suppose $\alpha_1 = \alpha_2=\alpha$. Then
\es{ \label{eqnlem:Akellequal 3 Cor}\mathcal T( \mathcal A_{k\ell}; X_1,X_2, Q)  = r! \left( \alpha \log Q \widetilde f^2(0) \right)^{r} + O((\log Q)^{r-\frac{ 1}{2}}). }
The implied constants in both error terms depend at most on $\alpha_1,\alpha_2, \varepsilon_0, f,g$ and $W.$
\end{lem}

We prove Lemmas \ref{lem:Vklwhenknotequaltol 3Cor} and \ref{lem:Vklequal 3Cor} in Sections \ref{sec:TAkellwhenalphainotequal} and \ref{sec:TAkellwhenalphaiequal}, respectively. 

\subsection{Proof of Lemma \ref{lem:Vklwhenknotequaltol 3Cor}} \label{sec:TAkellwhenalphainotequal} Expanding \eqref{def:Akell 3 Cor}, we get
\begin{align*}
\mathcal A_{k\ell}= \sum_{\substack{m_1 \dots, m_r \\ n_1, \dots, n_r}} \prod_{j=1}^{r} \frac{\Lambda(m_j) f( m_j/X_1)}{\sqrt{m_j}} \prod_{i=1}^{r} \frac{\Lambda(n_i) f(n_i/X_2)}{\sqrt{n_i}} \chi(M_1N_2) \overline{\chi(N_1M_2)} \sum_{\gamma_\chi} \widetilde g(i\gamma_{\chi}) \left ( \frac{N_1M_2}{M_1N_2} \right)^{i \gamma_{\chi}}
\end{align*}
where we set
\[
M_1 = \prod_{j=1}^{k}m_{j}, \quad M_2 = \prod_{j=k+1}^{r}m_{j}, \quad N_1 = \prod_{i=1}^{k}n_{i}, \quad \textrm{and} \quad N_2 = \prod_{i=k+1}^{r}n_{i}.
\]
Applying the explicit formula in Lemma  \ref{lem:explicitformula} with the choice 
\[
\widetilde \psi(s) = \widetilde g\left(s - \frac 12\right) \left( \frac{N_1M_2}{M_1N_2}\right)^{s - \frac12}, \quad \textrm{and} \quad  \psi(x) = g\left( \frac{M_1N_2 x}{N_1M_2}\right)x^{-\frac12},
\]
we have
\es{\label{Akellafterexplicitformula 3Cor}\mathcal A_{k\ell} = -\mathcal B_{k\ell, 1} -\mathcal B_{k\ell, 2} +  \mathcal C_{k\ell} + \mathcal D_{k\ell}}
where
\begin{align*}
\mathcal B_{k\ell, 1} &:=  \sum_{\substack{m_1 \dots, m_r \\ n_1, \dots, n_r}} \prod_{j=1}^{r} \frac{\Lambda(m_j) f( m_j/X_1)}{\sqrt{m_j}} \prod_{i=1}^{r} \frac{\Lambda(n_i) f(n_i/X_2)}{\sqrt{n_i}} \chi(M_1N_2) \overline{\chi(N_1M_2)}\sum_{m} \frac{\Lambda(m) \overline{\chi(m)}}{\sqrt m} g\left( \frac{M_1N_2}{N_1M_2m}\right); \\
\mathcal B_{k\ell, 2} &:=  \sum_{\substack{m_1 \dots, m_r \\ n_1, \dots, n_r}} \prod_{j=1}^{r} \frac{\Lambda(m_j) f( m_j/X_1)}{\sqrt{m_j}} \prod_{i=1}^{r} \frac{\Lambda(n_i) f(n_i/X_2)}{\sqrt{n_i}} \chi(M_1N_2) \overline{\chi(N_1M_2)}\sum_{m} \frac{\Lambda(m) \chi(m)}{\sqrt m} g\left( \frac{M_1N_2m}{N_1M_2}\right); \\
\mathcal C_{k\ell} &:=  \log \left(\frac{q}{\pi}\right)\sum_{\substack{m_1 \dots, m_r \\ n_1, \dots, n_r}} \prod_{j=1}^{r} \frac{\Lambda(m_j) f( m_j/X_1)}{\sqrt{m_j}} \prod_{i=1}^{r} \frac{\Lambda(n_i) f(n_i/X_2)}{\sqrt{n_i}} \chi(M_1N_2) \overline{\chi(N_1M_2)}g\left( \frac{M_1N_2}{N_1M_2}\right) ;
\end{align*}
and
\begin{align*}
    \mathcal D_{k\ell} :=\sum_{\substack{m_1 \dots, m_r \\ n_1, \dots, n_r}} \prod_{j=1}^{r} \frac{\Lambda(m_j) f( m_j/X_1)}{\sqrt{m_j}} \prod_{i=1}^{r} \frac{\Lambda(n_i) f(n_i/X_2)}{\sqrt{n_i}} \chi(M_1N_2) \overline{\chi(N_1M_2)} G_{\chi, \psi}.
\end{align*}
The expressions $\mathcal A_{k\ell}, \mathcal B_{k\ell, 1}, \mathcal B_{k\ell, 2}, \mathcal C_{k\ell}$ and $\mathcal D_{k\ell}$ also depend on $X_1,X_2$ but we ignore that in the notation for brevity.
\par
By the same arguments as the proof of Lemma \ref{lem:Vklwhenknotequaltol} and using the condition $\alpha_1+\alpha_2 \leq \frac{2-\varepsilon_0}{r}$, we can apply Lemma  \ref{lem:boundsumnwithLS} and obtain that 
\es{\label{boundBklDkltriple} \mathcal T(\mathcal B_{k\ell, 1}; X_1, X_2, Q), \ \ \mathcal T(\mathcal B_{k\ell, 2}; X_1, X_2, Q), \ \  \mathcal T(\mathcal D_{k\ell}; X_1, X_2, Q) \ll (\log Q)^{r - \frac12}.}

Finally, we consider the term $\mathcal C_{k\ell}$. If $\alpha_1 \neq \alpha_2$ and $k \neq \ell$, then $\mathcal C_{k\ell}=0$. Combining this with the bound \eqref{boundBklDkltriple}, we obtain \eqref{eqnlem:Akellnotequal 3Cor}.

We now turn to the case $k = \ell = \frac{r}{2} = \eta$, which can occur only when $r$ is even. We let $f_{u}(x) = x^u f(x).$ Using the Mellin transform of $g$ and arguing as in the proof of Lemma \ref{lem:Vklwhenknotequaltol}, we obtain
\est{\mathcal T(\mathcal C_{\eta\eta}; X_1,X_2, Q) = \mathcal{T}_M(\mathcal C_{\eta \eta}; X_1,X_2, Q) + O\left( (\log Q)^{r - 1}\right)}
where 
\est{\mathcal{T}_M &:= \frac{\log Q}{N(Q)} \frac{1}{2\pi i} \int_{(c)}\widetilde g(s) \sum_{q} \frac{W(q/Q)}{\phi(q)} \sumstar_{\chi \mod q}
\\
&\quad \times 
\sum_{\substack{m_1 \dots, m_{\eta} \\ n_{\eta+1}, \dots, n_{2\eta}}} \prod_{j=1}^{\eta} \frac{\Lambda(m_j) f_{-s}(m_j/X_1)}{\sqrt{m_j}} \prod_{i=\eta+1}^{2\eta} \frac{\Lambda(n_i) f_{-s}(n_i/X_2)}{\sqrt{n_i}} \\
&\quad \times \sum_{\substack{m_{\eta+1} \dots, m_{2\eta} \\ n_{1}, \dots, n_{\eta}}} \prod_{j=\eta+1}^{2\eta} \frac{\Lambda(m_j) f_{s}(m_j/X_2) }{\sqrt{m_j}}  \prod_{i=1}^{\eta} \frac{\Lambda(n_i) f_s(n_i/X_2)}{\sqrt{n_i}}  \chi(M_1N_2) \overline{\chi(N_1M_2)} \> ds. }

Firstly, choosing $c=0$ and using Lemma  \ref{lem:boundsumnwithLS}, the contribution to $\mathcal{T}_M$ from the cases where at least one of the variables $n_i,m_j$'s are strictly restricted to prime powers $p^k, k \geq 2$ can be absorbed into the error term. So we consider $\mathcal{T}_M$ of the form where all $n_i,m_j$'s are restricted to primes. The diagonal contribution arises from the case $M_1N_2=N_1M_2$, and since $\alpha_1 \neq \alpha_2$, this forces $M_1=M_2$ and $N_1=N_2$. 
Note that $M_1 = m_1 \cdots m_\eta = m_{\eta+1} \cdots m_{2\eta} =M_2$ if and only if there is a bijection $\sigma: [\eta] \rightarrow \eta+[\eta]$ such that $p_i = q_{\sigma(i)}$ for all $i = 1,\dots, \eta.$
Therefore, the diagonal contribution is
\begin{align*}
&\frac{\log Q}{N(Q)} \frac{1}{2\pi i} \int_{(c)}\widetilde g(s) \> ds \sum_q W\left( \frac{q}{Q}\right) \frac{1}{\phi(q)} \sumstar_{\chi \mod q} \sum_{\substack{\sigma_1,\sigma_2: [\eta] \rightarrow \eta+[\eta] \\ \sigma_1,\sigma_2 \ \textrm{are bijections}}} \\
&\quad \times  \prod_{i,j = 1}^{\eta} \bigg[\sum_{\substack{p_i \\ (p_i, q) = 1}} \frac{\log^2 p_i}{p_i} f^2\left(\frac{p_i}{X_1}\right)\bigg] \bigg[\sum_{\substack{q_j \\ (q_j, q) = 1}} \frac{\log^2 q_j}{q_j} f^2\left(\frac{q_j}{X_2}\right)\bigg]  +O((\log Q)^{r - 1 + \varepsilon}).
\end{align*}
Then by Lemma  \ref{lem:sumovernwithlambda^2n} and the asymptotic formual for $N(Q)$ in Lemma  \ref{lem:NQ}, we obtain that the diagonal contribution to $\mathcal{T}_M$ is
\begin{align}\label{Eq: T_M Diagonal}
\left( \frac{r}{2}\right)!^2 \prod_{j=1}^2\left( \alpha_j \log Q \widetilde f^2(0) \right)^{\frac r2}+ O((\log Q)^{r - 1 + \varepsilon}). 
\end{align}
\par
For the off-diagonal contribution, we have $M_1N_2 \neq N_1M_2$. Taking the sum over $q$ and $\chi$ inside and using orthogonality of characters, we obtain
\begin{align*}
\sum_q W\left( \frac{q}{Q}\right) \frac{1}{\phi(q)} \sumstar_{\chi \mod q} \chi(M_1N_2) \overline{\chi(N_1M_2)} = \sum_{\substack{(cd,M_iN_j)=1 \\ d \mid M_1N_2-N_1M_2}} W\left( \frac{cd}{Q}\right) \frac{\mu(c)\phi(d)}{\phi(cd)} \ll Q^{\varepsilon}.
\end{align*}
Therefore by Lemma  \ref{lem:sumovernwithlambda^2n} and \ref{lem:NQ}, the off-diagonal contribution to $\mathcal{T}_M$ is
\begin{align}\label{Eq: T_M OffDiagonal}
\ll \frac{1}{N(Q)}Q^{\eta(\alpha_1+\alpha_2)+\varepsilon} \ll Q^{-\varepsilon}. 
\end{align}
Combining \eqref{Eq: T_M Diagonal}, \eqref{Eq: T_M OffDiagonal}, and the earlier bounds \eqref{boundBklDkltriple}, we obtain \eqref{eqnlem:Akellequal 3Cor}. This completes the proof of Lemma \ref{lem:Vklwhenknotequaltol 3Cor}.  \qed

\subsection{Proof of Lemma \ref{lem:Vklequal 3Cor}} \label{sec:TAkellwhenalphaiequal} When $\alpha_1=\alpha_2$, the contributions from $\mathcal B_{k\ell, 1}, \mathcal B_{k\ell, 2}$ and $\mathcal D_{k\ell}$ are treated exactly as in the proof of Lemma \ref{lem:Vklwhenknotequaltol 3Cor}. For $\mathcal C_{k\ell}$, we see that $\mathcal T(\mathcal C_{k\ell}; X_1,X_2, Q)$ is exactly the same as $\mathcal T(\mathcal C_{rr}; X, Q)$ defined in Lemma \ref{lem:Vklwhenknotequaltol}. Therefore, we obtain that
\begin{align*}
\mathcal T(\mathcal C_{k\ell}; X_1,X_2, Q) = r! \left( \alpha \log Q \widetilde f^2(0) \right)^{r} + O((\log Q)^{r-\frac{ 1}{2}}).
\end{align*}
This completes the proof. \qed

\section{Random Matrix Model -- Initial Setup}\label{sec: RMT Conrey-Snaith}
To study the random matrix models, we will use Conrey and Snaith's works in \cite{CS2008, CS2014}. Following their notations, we let
\begin{eqnarray}\label{eq:z}
z(x)=\frac{1}{1-e^{-x}}.
\end{eqnarray}
Given finite subsets $A,B \subset \mathbb{C}$, if $S\subseteq A$ and $T\subseteq B$ with $|S| = |T|$, we define  $\overline{S}=A\setminus S$ and $\overline{T}=B \setminus T$. We
let $\hat \alpha \in S$, $\hat \beta \in T$, $\alpha \in A$ or in $\overline{S}$, and $\beta \in B$ or in 
$\overline{T}$, according to the context. Also $S^-=\{-\hat\alpha:
\hat\alpha\in S\}$, and similarly for $T^-$. We let
\begin{eqnarray}
Z(A,B):=\prod_{\alpha\in A\atop\beta\in B}z(\alpha+\beta).
\end{eqnarray}
The following is  a slight modification of Theorem 4 in \cite{CS2014}. \footnote{We do not have the factor $(-1)^{|L| + |M|}$ since our integral is opposite direction to their integral over $Z_L$ and $Z_M$. }
\begin{thm} \label{thmfromConreySnaith}
Let $\delta>0$ and  let $\int_{(c)}$ denote an integration along the vertical path from $c-i\infty$ to $c+i\infty$. 
 Suppose that $F(x_1,\dots,x_n)$ is a holomorphic function which decays rapidly in each variable in horizontal strips.  Then for any $\delta>0$,
\begin{eqnarray}\label{eq:offtheline}&&\int_{U(N)}\sum_{j_1,\dots ,j_n}
F(\theta_{j_1},\dots,\theta_{j_n})\, dX_N\nonumber
\\
&&\qquad =\frac{1}{(2\pi i)^n} \sum_{K \sqcup L \sqcup M=
\{1,\dots,n\}} N^{|M|} \\
&&\qquad\qquad\qquad \times\int_{(\delta)^{|K|}} \int_{(-\delta)^{|L|}}\int_{(0)^{|M|}}J^*(z_K;-z_L) F(iz_1,\dots,iz_n)~dz_1\cdots
~dz_n\nonumber
\end{eqnarray}
where
  $z_K=\{z_k:k\in K\}$,  $-z_L=\{-z_\ell:\ell\in L\}$ and $\int_{(\delta)^{|K|}} \int_{(-\delta)^{|L|}}\int_{(0)^{|M|}}$
  means that we are integrating all the variables in $z_K$ along the $(\delta)$
  path,   all of the variables in $z_{L}$  along the $(-\delta)$
  path and all of the variables in $z_{M}$  along the $(0)$ path; and 
\begin{eqnarray} \label{eqn:Jsum} &&J^*(A,B):= \nonumber \\
 &&\qquad\qquad\sum_{S\subset A,T\subset B\atop
|S|=|T|}e^{-N(\sum_{\hat \alpha\in S} \hat \alpha
+\sum_{\hat{\beta}\in T}\hat\beta)} \frac{Z(S,T)Z(S^-,T^-)} {
Z^{\dagger}(S,S^-)Z^{\dagger}(T,T^-)} \sum_{{(A\setminus S) \sqcup (B\setminus T)\atop =
U_1 \sqcup \cdots \sqcup U_Y}\atop |U_y|\le 2}\prod_{y=1}^Y H_{S,T}(U_y),
\end{eqnarray}
where
\begin{equation}\label{eqn:Hrmt}
H_{S,T}(W)=\left\{\begin{array}{ll} \sum_{\hat \alpha\in
S}\frac{z'}{z}(\alpha-\hat{\alpha})-\sum_{\hat\beta\in T}
\frac{z'}{z}(\alpha +\hat \beta) &\mbox{ if $W=\{\alpha\}\subset
A\setminus S$}
   \\
\sum_{\hat\beta\in T}\frac{z'}{z}(\beta-\hat
\beta)-\sum_{\hat\alpha\in S} \frac{z'}{z}
(\beta+\hat\alpha) &\mbox{ if  $W=\{\beta\}\subset B \setminus T$}\\
\left(\frac{z'}{z}\right)'(\alpha+\beta) & \mbox{ if
$W=\{\alpha,\beta\}$ with $
{\alpha \in A\setminus S, \atop \beta\in B \setminus T}$}\\
0&\mbox{ otherwise}.
\end{array}\right.
\end{equation}
The innermost sum of (\ref{eqn:Jsum}) is a sum over all partitions of $(A\setminus S) \sqcup (B \setminus T)$ into singletons and doubletons
$U_1, \dots ,U_Y$. By convention, we set $H_{S,T}(W)=1$ when $W = \emptyset$. 
Also, $Z(A,B)=\prod_{\alpha\in A\atop\beta\in B}z(\alpha+\beta)$,
with the dagger imposing the additional restriction that a factor
$z(x)$ is omitted if its argument is zero, that is,
\begin{eqnarray}
Z^\dagger(A,B)=\prod_{\alpha\in A\atop{\beta\in B\atop \alpha+\beta\ne 0}} z(\alpha+\beta).
\end{eqnarray}
  \end{thm}
We shall use Theorem \ref{thmfromConreySnaith} to establish the results in the context of random matrix theory, that is, Theorems \ref{prop:RMTav}, \ref{prop:RMTmoments} and \ref{thm:tripleRMTmoments} in the following sections.
\section{Proof of Theorem \ref{prop:RMTav} - Average for pair correlation surface} \label{sec:avgRMTpaircorr}
Recall the following notations. For $x \in \mathbb{R}$, we set $x_{+} = \max\{x,0\}$. For $\alpha >0,$ we write $C_{\alpha} = \min \{\alpha,1\},$ and $D_f(\alpha)$ is defined as in \eqref{def:DfalphaN}. To prove Theorem \ref{prop:RMTav}, it suffices to show that 
\begin{align}\label{goal:proofTrm} 
\frac{1}{N g(1)} &\int_{U(N)}\sum_{k }\widetilde{g}(i\theta_k) \mathcal{S}_{rm}(\alpha, N; \theta_k) \> dX_N = C_{\alpha} D_{f}(\alpha)  + O\left( N^{-1} \right).
\end{align}
We open up $\mathcal{S}_{rm}(\alpha, N; \theta_k)$ using \ref{def:Srm} and apply Theorem \ref{thmfromConreySnaith} to the integral over $U(N)$ with the choice
$$ F(\theta_j, \theta_k) =  \widetilde{g}(i\theta_k) \widetilde{f}(i(\theta_j - \theta_k)) e^{i\alpha N(\theta_j - \theta_k)}.$$
Since $f$ and $g$ are compactly supported in $(0, \infty)$, it is not hard to show that $F(z_1, z_2)$ is a holomorphic function which decays rapidly in each variable in horizontal strips. 
From Theorem \ref{thmfromConreySnaith}, we have $K \sqcup L \sqcup M = \{1, 2\}$. For fixed $K, L, M$, we consider
\est{
I(K, L, M) = \frac{1}{(2\pi i)^2}\int_{(\delta)^{|K|}} \int_{(-\delta)^{|L|}}\int_{(0)^{|M|}}J^*(z_K;-z_L) F(iz_1,iz_2) \> dz_1 \> dz_2}
where 
\[
F(iz_1,iz_2) =  \widetilde{g}(-z_2) \widetilde{f}(-(z_1 - z_2)) e^{- \alpha N(z_1 - z_2)}.
\]
When $M \neq \emptyset$ or $|K| = 2$ or $|L| = 2$, we have $J^*(z_K; - z_L)=0$. To see this, note that in each of these cases we must have $S=T =\emptyset$ in $J^*$ and $H_{\emptyset, \emptyset}=0$ in all possible partitions. This implies that $I(K, L, M) =0$. Therefore, we consider the situation when $M = \emptyset$ and $|K| = |L| = 1$. We have the following cases.

\subsection{Case 1: $z_K = {z_1}$ and $z_L = {z_2}$.} We have
$$ J^*(z_K; -z_L) = J^*_0(z_K; -z_L) + J^*_1(z_K; -z_L)$$
where
$$ J^*_0(z_K; -z_L) = \left( \frac{z'}{z} \right)'(z_1 - z_2) $$
and 
$$ J^*_1(z_K; -z_L) = e^{-N(z_1 - z_2) }z(z_1 - z_2)z(z_2 - z_1).$$
Here $J^*_0$ comes from $|S| = |T| = 0$ and $J^*_1$ comes from $|S| = |T| = 1.$ Then we obtain
\est{ \frac{1}{(2\pi i)^2}\int_{(\delta)} \int_{(-\delta)} J^*(z_1, -z_2) \widetilde{g}(-z_2) \widetilde{f}(-(z_1 - z_2)) e^{- \alpha N(z_1 - z_2)} \> dz_2 \> dz_1 ,}
where the $z_1$ integral is over the $(\delta)$ line and the $z_2$ integral is over the $(-\delta)$ line. Since $\alpha > 0$, we can move the line integral over $z_1$ to $\infty$, and the integral is zero since we encounter no poles.

\subsection{Case 2: $z_K = {z_2}$ and $z_L = {z_1}$.}
In this case, we have
$$ J^*(z_K; -z_L) = J^*_0(z_K; -z_L) + J^*_1(z_K; -z_L)$$
where
$$ J^*_0(z_K; -z_L) = \left( \frac{z'}{z}\right)'(z_2 - z_1) $$
and 
$$ J^*_1(z_K; -z_L) = e^{-N(z_2 - z_1) }z(z_1 - z_2)z(z_2 - z_1),$$
where the first term comes from $|S| = |T| = 0$ and the second term comes from $|S| = |T| = 1.$ First we consider the contribution from $J^*_0$. We have
\est{ \mathfrak J_0 &= \frac{1}{(2\pi i)^2}\int_{(\delta)} \int_{(-\delta)} J^*_0(z_2, -z_1) \widetilde{g}(-z_2) \widetilde{f}(-(z_1 - z_2)) e^{- \alpha N(z_1 - z_2)} \> dz_1 \> dz_2 \\
&=  \frac{1}{(2\pi i)^2}\int_{(\delta)} \int_{(-\delta)} \frac{e^{-z_1}}{(1 - e^{-z_1})^2} \widetilde{g}(-z_2) \widetilde{f}(-z_1) e^{- \alpha Nz_1} \> dz_1 \> dz_2. \\
&= \frac{g(1)}{2\pi i} \int_{(-\delta)} \frac{e^{-z_1}}{(1 - e^{-z_1})^2}  \widetilde{f}(-z_1) e^{- \alpha Nz_1}  \> dz_1.
}
where the second line comes from the change of variable $z_1 - z_2 $ to $z_1.$ We move the line of integral over $z_1$ to the far right and pick up the residues from the double poles at $z_1 = 2 \pi i k$ for $k \in \mathbb{Z}$. Then we have
\es{\label{mathfrakJ0result}\mathfrak J_0 
&= \alpha D_{f}(\alpha)  g(1) N + O(1),}
by rapid decay of $\widetilde{f}$ on vertical lines.
\par
Next we consider the contribution from $J^*_1(z_2, - z_1).$ After the change of variable $z_1 - z_2$ to $z_1$, we have
\est{\mathfrak J_1 &= \frac{1}{(2\pi i)^2}\int_{(\delta)} \int_{(-\delta)} \frac{e^{Nz_1}}{(1 - e^{-z_1})(1 - e^{z_1})}  \widetilde{g}(-z_2) \widetilde{f}(-z_1) e^{- \alpha Nz_1} \> dz_1 \> dz_2 \\
&= \frac{g(1)}{2\pi i} \int_{(-\delta)} \frac{1}{(1 - e^{-z_1})(1 - e^{z_1})}   \widetilde{f}(-z_1) e^{- (\alpha-1) Nz_1} \> dz_1.}
If $\alpha < 1$, we move the line of integral to the far left, and the integral is zero as it passes no pole. If $\alpha = 1,$ the integral is $O(1).$ For $\alpha > 1,$ we move the integral to the far right and pass the double poles at $z_1 = 2 \pi i k$ for $k \in \mathbb{Z}$. This yields
\es{\label{mathfrakJ1result} \mathfrak J_1 = -(\alpha-1)_{+} D_{f}(\alpha)  g(1) N + O(1). }

\eqref{goal:proofTrm} now follows from \eqref{mathfrakJ0result} and \eqref{mathfrakJ1result}, and we obtain the desired result.
\qed

\section{Proof of Theorem \ref{prop:RMTmoments} -- Pair Correlation Moments $\mathcal{RM}_r(\alpha, N)$} \label{sec:RMTmoments}
By Theorem \ref{prop:RMTav}, in order to calculate $\mathcal{RM}_r(\alpha, N)$ for $r \geq 2,$ it is sufficient to consider the raw moments
\es{\label{def:Srmmoments} \mathcal {S}_{rm, r}(\alpha, N) = \frac{1}{Ng(1)} \int_{U(N)} \sum_{k } \widetilde{g}(i\theta_k) \left( \tRe \,  \mathcal{S}_{rm}(\alpha, N; \theta_k)   \right)^{r}. }
By Lemma \ref{lem:powerofRez}, the problem reduces to evaluating the mixed moments
\begin{align}\label{def:Tab} 
\mathcal {T}_{a,b}(\alpha, N) &= \frac{1}{Ng(1)} \int_{U(N)} \sum_{k} \widetilde{g}(i\theta_k) \left(  \mathcal{S}_{rm}(\alpha, N; \theta_k)   \right)^{a}\left(  \overline{\mathcal{S}_{rm}(\alpha, N; \theta_k)}   \right)^{b} \> dX_N \notag \\
&= \frac{1}{Ng(1)} \int_{U(N)} \sum_{k }\sum_{ j_1,\dots,j_{r} } \widetilde{g}(i\theta_k) \prod_{\ell = 1}^{a} \widetilde{f}(i(\theta_{j_\ell} - \theta_{k})) \prod_{\ell = a+1}^{r} \widetilde{f}(-i(\theta_{j_\ell} - \theta_{k}))  \notag \\
& \hskip 1in\times e^{i\alpha N \left( \sum_{\ell = 1}^a \theta_{j_\ell} - \sum_{\ell = a + 1}^{r} \theta_{j_\ell} - (a - b)\theta_k\right)}  \> dX_N,
\end{align}
where $a + b = r.$ By Theorem \ref{thmfromConreySnaith}, we obtain that
\est{\mathcal  T_{a, b}(\alpha, N) &= \frac{1}{ Ng(1)} \sum_{K \sqcup L \sqcup M=
\{1,\dots,r + 1\}} N^{|M|} I_{a, b}(K, L, M),}
where
\es{ \label{def:Iab(K,L,M)}
I_{a, b}(K, L, M)= \frac{1}{(2\pi i)^{r + 1}}&\int_{(\delta)^{|K|}} \int_{(-\delta)^{|L|}}\int_{(0)^{|M|}}J^*(z_K;-z_L) \\
& \times F(iz_1, \dots, iz_{r+1}) \> dz_{1} \cdots \> dz_{r + 1}}
and we set
\begin{align*}
F(iz_1, \dots, iz_{r+1}) &= \widetilde{g}(-z_{r + 1}) \prod_{\ell = 1}^{a} \widetilde{f}(-(z_{\ell} - z_{r + 1})) \prod_{\ell = a+1}^{r} \widetilde{f}(z_{\ell} - z_{r + 1})  \\
& \quad \times e^{-\alpha N \left( \sum_{\ell = 1}^a z_{\ell} - \sum_{\ell = a + 1}^{r} z_\ell - (a - b)z_{r + 1}\right)}.
\end{align*}
We will evaluate $I_{a, b}(K, L, M)$ for various cases.

\subsection{Case 1: $i \in M$ for some $i \in \{1,\dots, r\}$} \label{subsec: M contains i}
We shall show that the contribution from this case is zero. For simplicity, let us suppose that $1 \in M$. Other cases are treated by the same argument. For this case, $J^*(z_K; -z_L)$ does not contain the variable $z_1.$ We make the change of variable $z_1 - z_{r+ 1}$ to $z_1$ to get
\est{I_{a, b}(K, L, M) &= \frac{1}{(2\pi i)^{r}}\int_{(\delta)^{|K|}} \int_{(-\delta)^{|L|}}\int_{(0)^{|M| - 1}}J^*(z_K;-z_L) \widetilde{g}(-z_{r+ 1})   \\
& \quad \times \prod_{\ell = 2}^{a } \widetilde{f}(-(z_{\ell} - z_{r + 1})) \prod_{\ell = a+1}^{r } \widetilde{f}(z_{\ell} - z_{r + 1})  \\
&\quad \times e^{-\alpha N \left( \sum_{\ell = 2}^a z_{\ell} - \sum_{\ell = a + 1}^{r} z_\ell - (a -1 - b)z_{r + 1}\right)} \> dz_{2} \cdots \> dz_{r + 1} \\
&\quad \times \frac{1}{2 \pi i} \int_{(0)} \widetilde{f}(-z_1 ) e^{-\alpha Nz_1} \> dz_1 .}
The integral over $z_1$ is $f(e^{-\alpha N}).$ As $N$ is sufficiently large, $f(e^{-\alpha N}) = 0$ since $f$ is compactly supported. Therefore, such $I_{a, b}(K, L, M) = 0$ when $N$ is large enough.

\subsection{Case 2: $i \notin M$ for all $i \in \{ 1,\dots, r\}$, but $r+ 1 \in M$}\label{subsec: M=a+b+1}

Let $z_{K} + z_{r + 1} = \{z_k + z_{r + 1} ; k \in K\}.$ From the definition of $J^*(z_K; - z_L)$, $J^*(z_K; -z_L)$ does not contain the variable $z_{r + 1},$ and we have the invariance relation
$$J^*(z_K + z_{r + 1}; -(z_L + z_{r + 1})) = J^*(z_K; - z_L).  $$
By the change of variables $z_\ell - z_{r+1}$ to $z_{\ell}$ in $I_{a, b}(K, L, M)$ for all $\ell \in \{1, \dots, r\}$, we get
\est{ I_{a, b}(K, L, M) &=  \frac{1}{(2\pi i)^{r+ 1 }}\int_{(\delta)^{|K|}} \int_{(-\delta)^{|L|}}\int_{(0)}J^*(z_K;-z_L) \widetilde{g}(-z_{r+ 1}) \prod_{\ell = 1}^{a} \widetilde{f}(-z_{\ell} )\prod_{\ell = a+1}^{r} \widetilde{f}(z_{\ell} )   \\
& \quad \times e^{-\alpha N \left( \sum_{\ell = 1}^a z_{\ell} - \sum_{\ell = a + 1}^{r} z_\ell \right)} \> dz_{r + 1}\> dz_{1} \cdots \> dz_{r } \\
&= g(1) \mathcal I_{a, b}(K, L),
}
where
\es{\label{def:IabKL}\mathcal I_{a, b}(K,L) &= \frac{1}{(2\pi i)^{r}}  \int_{(\delta)^{|K|}} \int_{(-\delta)^{|L|}} J^*(z_K;-z_L) \prod_{\ell = 1}^{a} \widetilde{f}(-z_{\ell} )\prod_{\ell = a+1}^{r} \widetilde{f}(z_{\ell} )  \\
& \hskip 1in\times e^{-\alpha N \left( \sum_{\ell = 1}^a z_{\ell} - \sum_{\ell = a + 1}^{r} z_\ell \right)} \> dz_{1} \cdots \> dz_{r }. }

\par
We first show that if $j \in K$ for some $j \in \{ 1, 2,\dots, a\}$ or $j \in L$ for some $j \in \{ a + 1,\dots , r\}$ then the contribution from $I_{a, b}(K, L)$ is small. For simplicity, let $1 \in K$. Other cases are treated by the same argument. We can set the contour for $z_1$ to be $\delta_1$, where $\delta_1 > \delta$. Now we consider $J^*(z_K; -z_L)$. The possible poles involving $z_1$ are at $z_1 = z_j+2 \pi i k$, for some $j \in \{1, \dots, r\}$ and some $k \in \mathbb{Z}$. Note that $J^*(z_K; -z_L)$ may also contain the factor $e^{-Nz_1}$. With the above information, we move the contour integral over $z_1$ to the far right. We will not pick up any poles since for all $i \neq 1$, $\tRe(z_i)$ is either $\delta < \delta_1$ or $-\delta$. Therefore the integral is zero, and does not contribute to the main term.
\par
So in what follows, we consider the case when $ L = \{1, 2,\dots, a\}$ and $K = \{a + 1,\dots, r\}$. We have the following lemma.

\begin{lem} \label{lem:IabKLwhenL1toaKa+1tob} Let the notations be as above. If $a = b = n$, then
\es{\label{goal:a=b}
\mathcal I_{a,b}(K, L) &=  n! \left( C_{\alpha} D_{f^2}(\alpha) N \right)^n + O(N^{n-1}).
}
If $a \neq b$, then
\es{\label{goal:aneqb} \mathcal I_{a, b}(K, L) \ll N^{\frac{r-1}{2}}}
where the implied constants in both equations depend only on $\alpha, a, b, f$ and $g$.
\end{lem}
The proof of Lemma \ref{lem:IabKLwhenL1toaKa+1tob} can be found in Section \ref{sec: Proof of lem:IabKLwhenL1toaKa+1tob}.

\subsection{Case 3: $M = \emptyset$}\label{subsec: M=emptyset} This case shall contribute to error terms. We have the following lemma.

\begin{lem}\label{lem: M=0}
 Let $I_{a,b}(K, L,\emptyset)$ be as defined in \eqref{def:Iab(K,L,M)}. Then
\es{\label{goal:M=0}
I_{a,b}(K, L, \emptyset) \ll N^{\frac{r+1}{2}}.
}
where the implied constant depends only on $\alpha, a, b, f$ and $g$.
\end{lem}
The proof of Lemma \ref{lem: M=0} can be found in Section \ref{sec: M=0}.
\subsection{Proof of Theorem \ref{prop:RMTmoments} \label{sec:ProofofmomentRMT} assuming Lemma \ref{lem:IabKLwhenL1toaKa+1tob} and \ref{lem: M=0}.} \label{subsec: Proof of Lemma T}
By Lemma \ref{lem: M=0}, the contribution to $\mathcal  T_{a, b}(\alpha, N)$ from the case $M=\emptyset$ for any choice of $K$ and $L$ is
\[
\frac{1}{Ng(1)} \cdot I_{a, b}(K, L, \emptyset) \ll \frac{1}{Ng(1)} \cdot  N^{\frac{r+1}{2}} \ll N^{\frac{r-1}{2}}.
\]
By Section \ref{subsec: M contains i}, the contribution to $\mathcal  T_{a, b}(\alpha, N)$ when $i \in M$ for some $i \in \{1, \dots, r\}$ is zero. Finally, the contribution to $\mathcal T_{a, b}(\alpha, N)$ when $M= \{r+1\}$ is zero unless $K=\{a+1,\dots, r\}$ and $L= \{1,\dots, a\}$ in which case, the contribution is
\begin{align*}
\frac{1}{Ng (1)} \cdot N  \cdot I_{a, b}(K, L, M) =  \mathcal I_{a, b}(K,L)
\end{align*}
where $ \mathcal I_{a, b}(K,L)$ is as defined in \eqref{def:IabKL}. By Lemma \ref{lem:IabKLwhenL1toaKa+1tob}, we arrive at the following:
\es{ \label{result:Tab(alpha,N)}
\mathcal T_{a,b}(\alpha,N)
=\begin{cases}
n!\left(C_{\alpha} D_{f^2}(\alpha) N\right)^n
+O(N^{\frac{r-1}{2}}),
& \text{if } a=b=n,\\[1ex]
O(N^{\frac{r-1}{2}}),
& \text{if } a\neq b.
\end{cases}
}
It follows that
\begin{align*}
    \mathcal {S}_{rm, r}(\alpha, N) = \mu_r \left(\frac{C_{\alpha}}{2} D_{f^2}(\alpha) N \right)^{\tfrac{r}{2}} +O(N^{\frac{r-1}{2}}),
\end{align*}
where $\mathcal {S}_{rm, r}(\alpha, N)$ is as defined in \eqref{def:Srmmoments} and $\mu_r$ is as in the statement of Theorem \ref{prop:RMTmoments}. Therefore, we get the desired claim and the proof of Theorem \ref{prop:RMTmoments} is complete. \qed

\section{Proof of Lemma \ref{lem:IabKLwhenL1toaKa+1tob} -- Evaluation of $\mathcal I_{a,b}(K, L)$} \label{sec: Proof of lem:IabKLwhenL1toaKa+1tob}
\subsection{Initial Setup} To prove Lemma \ref{lem:IabKLwhenL1toaKa+1tob}, it requires the following setup. The contour integral in \eqref{def:IabKL} can be set as 
\begin{equation} \label{intordersetup} \int_{(\delta_1)} \cdots \int_{(\delta_b)} \int_{(-\delta_1)} \cdots \int_{(-\delta_a)} \textrm{Expression}  \> dz_1 \cdots \> dz_a \> dz_{a+1} \cdots \> dz_{r}, 
\end{equation}
where $\delta_1 < \delta_2 < \cdots < \delta_{\max\{a, b\}}.$ 
We write
\es{\label{decomposeJ*intoJ*t}J^*(z_K; -z_L) = \sum_{t = 0}^{\min\{a,b\}} J^*_t(z_K; - z_L),}
where $J^*_t(z_K; - z_L)$ is the same expression as $J^*(z_K; - z_L)$ with the additional condition that $|S| = |T| = t,$ where $t \leq \min\{ a, b\}$. Explicitly, we have

\es{ \label{eqn:Jtsum} J^*_t(z_K,-z_L)&:=  \sum_{S\subset z_K,T\subset -z_L\atop
|S|=|T| = t} \mathfrak J_t(S, T),
}
where 
\est{\mathfrak J_t(S, T) := e^{-N(\sum_{\hat \alpha\in S} \hat \alpha
+\sum_{\hat{\beta}\in T}\hat\beta)} \frac{Z(S,T)Z(S^-,T^-)} {
Z^{\dagger}(S,S^-)Z^{\dagger}(T,T^-)}  \sum_{{(z_K \setminus S) \sqcup (-z_L \setminus T)\atop =
U_1 \sqcup \cdots \sqcup U_Y}\atop |U_y|\le 2}\prod_{y=1}^Y H_{S,T}(U_y).}
For $|U_y| = 2,$ note that $H_{S, T}(U_y) \neq 0$ if and only if $U_y = \{z_{a + \delta}, -z_{\gamma} \}$ for some $1 \leq \delta \leq b$ and $1 \leq \gamma \leq a $ such that $z_{a+\delta} \in z_K \setminus S$ and $-z_{\gamma} \in -z_{L}\setminus T$.  

For the convenience of notation, from now on $\ell \in S$  means $z_{\ell} \in S$ and $ \ell \in T$ means $-z_{\ell} \in T$. We use the analogous interpretation for $\ell \in S_i, T_i$ as well and write

\es{\label{def:JtST}\mathfrak J_t(S, T) &=  e^{-N(\sum_{\hat \alpha\in S} \hat \alpha
+\sum_{\hat{\beta}\in T}\hat\beta)} \frac{Z(S,T)Z(S^-,T^-)} {
Z^{\dagger}(S,S^-)Z^{\dagger}(T,T^-)} \\
&\quad \times \sum_{\substack{S_1 \sqcup S_2 = z_K \setminus S \\ T_1 \sqcup T_2 = -z_L \setminus T \\ |S_2| = |T_2| }}  \prod_{\beta \in S_1 \sqcup T_1} H_{S,T}(z_{\beta}) \sum_{\substack{\sigma : S_2 \rightarrow T_2 \\ \sigma \ \textrm{is a bijection}}} \prod_{\ell \in S_2}H_{S, T}(\{z_{\ell}, - z_{\sigma(\ell)}\}) \\
&:= \sum_{\substack{S_1 \sqcup S_2 = z_K \setminus S \\ T_1 \sqcup T_2 = -z_L \setminus T \\ |S_2| = |T_2| }} \,\sum_{\substack{\sigma : S_2 \rightarrow T_2 \\ \sigma \ \textrm{is a bijection}}} \mathfrak J_t(S, T; S_1, T_1, \sigma).}
Note that  $H_{S, T}(\{z_{\ell}, - z_{\sigma(\ell)}\})$ does not contain any variable from $S, T, S_1$ and  $T_1.$ Let $\mathscr I_t(S, T; S_1, T_1, \sigma)$ be the integral contribution to $\mathcal I_{a, b}(K, L)$ from $\mathfrak J_t(S, T; S_1, T_1, \sigma). $ Then we write
\es{\label{ItSTS1T1sigma}\mathscr I_t(S, T; S_1, T_1, \sigma) =  \mathscr I_{1, t}(S, T; S_1, T_1) \mathscr I_{2}(S_2, T_2; \sigma),}
where 
\begin{align}\label{ItG1ST}
\mathscr I_{ 1, t}(S, T; S_1, T_1) &:=\frac{1}{(2\pi i)^{|S| + |S_1| + |T|+  |T_1|}}  \int_{(\delta)^{|S| + |S_1|}} \int_{(-\delta)^{|T| + |T_1|}} \prod_{\ell \in  T \sqcup  T_1} \widetilde{f}(-z_{\ell} ) \prod_{\ell \in S \sqcup  S_1 } \widetilde{f}(z_{\ell} ) \notag \\
&\quad \times e^{-N(\sum_{\ell \in S} z_{\ell} 
- \sum_{\ell \in T}z_{\ell})} \frac{Z(S,T)Z(S^-,T^-)} {
Z^{\dagger}(S,S^-)Z^{\dagger}(T,T^-)} \prod_{\beta \in S_1 \sqcup T_1} H_{S,T}(z_{\beta}) \notag \\
& \quad \times e^{-\alpha N \left( \sum_{\ell \in T \sqcup T_1} z_{\ell} - \sum_{\ell \in S \sqcup S_1} z_\ell \right)} \> dz_{T \sqcup T_1} \> dz_{S \sqcup S_1},
\end{align}
and 
\begin{align}\label{ItG2ST}
\mathscr I_{ 2}( S_2, T_2; \sigma) &:=\frac{1}{(2\pi i)^{|S_2| + |T_2|}}  \int_{(\delta)^{|S_2|}} \int_{(-\delta)^{|T_2|}} \prod_{\ell \in  T_2} \widetilde{f}(-z_{\ell} ) \prod_{\ell \in S_2} \widetilde{f}(z_{\ell} )  \notag \\
& \quad \times \prod_{\beta \in S_2} \left[\left( \frac{z'}{z}\right)' (z_{\beta} - z_{\sigma(\beta)})e^{-\alpha N \left(  z_{\sigma(\beta)} -  z_{\beta} \right)}\right] \> dz_{T_2} \> dz_{ S_2}.
\end{align}
To simplify the notation, we do not specify the order of integration as in \eqref{intordersetup} since $S, T, S_i, T_i$ are unspecified. Moreover, if the location of $\delta$ and $-\delta$ does not matter, we will not specify the order of integration. 
\subsection{Evaluating $\mathscr I_{2}(S_2, T_2; \sigma)$}
Explicitly, we have
$$ \left( \frac{z'}{z}\right)'(w) = \frac{e^{-w}}{(1 - e^{-w})^2},$$
and it has poles at $w = 2 \pi i k$ for $k \in \mathbb{Z}$. Moving the contour integral over $z_{\beta }$ for $\beta \in S_2$ to the far left, we encounter double poles at $z_{\beta} = z_{\sigma(\beta)}+2 \pi i k$. We obtain
\begin{align}
\label{resultIG2}
\mathscr I_{2}(S_2, T_2; \sigma) &= \frac{(\alpha N)^{|S_2|}}{(2\pi i)^{|T_2|}} \int_{(-\delta)^{|T_2|}} \prod_{\ell \in T_2} \widetilde{f}(-z_{\ell} ) \cdot \bigg( \sum_{k \in \mathbb{Z}} \widetilde{f}(z_{\ell} +2 \pi i k) e^{2 \pi i k \alpha N} \bigg) dz_{T_2} + O(N^{|S_2| - 1})  \notag \\
&=  (\alpha D_{f^2}(\alpha) N)^{|S_2|} + O(N^{|S_2| - 1}),
\end{align}
after noting that $|S_2| = |T_2|$.
\subsection{Evaluating $\mathscr I_{1, t}(S, T; S_1, T_1)$.} \label{subsec: Evaluating I(G1, t)} We consider the following cases.

\subsubsection{\bf Case 1: $S_1 = T_1 = \emptyset$.} \label{sec:I1tS_1T1epmpty}
Recall that $|S| = |T|=t$. For this case, we have 
\est{ \mathscr I_{ 1, t}(S, T; \emptyset, \emptyset) &=\frac{1}{(2\pi i)^{2|S|}}  \int_{(\delta)^{|S| }} \int_{(-\delta)^{|T| }} \prod_{\ell \in  T } \widetilde{f}(-z_{\ell} )\prod_{\ell \in S  } \widetilde{f}(z_{\ell} )  \\
&\quad \times \frac{Z(S,T)Z(S^-,T^-)} {
Z^{\dagger}(S,S^-)Z^{\dagger}(T,T^-)}  e^{(\alpha - 1) N \left( \sum_{\ell \in S} z_{\ell} - \sum_{\ell \in T} z_\ell \right)} \> dz_{T } \> dz_{S} . }
If $\alpha < 1,$ we move the integral over $z_{\ell}$ to the far right, where  $\ell$ is the biggest index in $S$. That way we do not encounter any pole, and this integral is zero. If $\alpha = 1$, the integral does not depend on $N$, and thus the contribution is $O(1).$ 

For $\alpha > 1$, 
to simplify the notation, we will let $S =  \{z_{i_1},\dots, z_{i_{t}}\}$, where $i_1 < i_2 < \cdots < i_t$, and $T = \{ -z_{j_1},\dots, -z_{j_t}\}$, where $j_1 < j_2 < \cdots < j_t$ . The product of the $Z$ factors can be written as
\es{\label{eqn:explitcitprodZ}&\frac{Z(S,T)Z(S^-,T^-)} {
Z^{\dagger}(S,S^-)Z^{\dagger}(T,T^-)} = \frac{\prod_{\gamma = 1}^t \prod_{\delta = 1}^{ t} z(z_{i_\gamma} - z_{j_\delta})z(z_{j_\delta} - z_{i_\gamma)}}{\prod_{1 \leq \gamma_1, \gamma_2 \leq t \atop \gamma_1 \neq \gamma_2} z(z_{i_{\gamma_1}} - z_{i_{\gamma_{2}}} )\prod_{1 \leq \delta_1, \delta_2 \leq  t \atop \delta_1 \neq \delta_2} z(z_{ j_{\delta_1}} - z_{j_{\delta_{2}}} ) }. }
We would like to show that 
\es{\label{resultIG1S1T1emptyset} \mathscr I_{1, t}(S, T; \emptyset, \emptyset) = (-1)^{t} t! \left((\alpha - 1)_{+}D_{f^2}(\alpha) N \right)^t + O(N^{t-1})}
by induction. For the base case $t = 1,$
we have
\est{\mathscr I_{1, 1}(S, T; \emptyset, \emptyset) &= \frac{1}{(2\pi i)^{2}}  \int_{(\delta)} \int_{(-\delta)}    \widetilde{f}(z_{i_1}) \widetilde{f}(-z_{j_1} )   e^{N( \alpha - 1)(z_{i_1}
- z_{j_1}) } \\
&\quad \times 
z(z_{i_1} - z_{j_1})z(z_{j_1} - z_{i_1}) 
  \> dz_{j_1} \> dz_{i_1}.}
We move the integral over $z_{i_1}$ to the far left and encounter the double poles at $z_{i_1} = z_{j_1}+2 \pi i k$ for $k \in \mathbb{Z}$. Thus we get 
\est{\mathscr I_{1, 1}(S, T; \emptyset, \emptyset)& = - \frac{N(\alpha - 1)_{+}}{2 \pi i} \int_{(-\delta)} \widetilde{f}(-z_{j_1}) \bigg(\sum_{k \in \mathbb{Z}} \widetilde{f}(z_{j_1}+2 \pi i k) e^{2 \pi i k (\alpha-1) N} \bigg) \> dz_{j_1} + O(1) \\
& = -(\alpha - 1)_{+} D_{f^2}(\alpha) N  + O(1).}
\par
For the general case $\mathscr I_{1, t}(S, T; \emptyset, \emptyset)$, we first move the integral over $z_{i_1 }$  to the far left and encounter the double poles from the factor $z(z_{j_\gamma} - z_{i_1})z( -z_{j_\gamma} + z_{i_1})$ at $z_{i_1} = z_{j_{\gamma}}+2 \pi i k$ for all $k \in \mathbb{Z}$ and all $\gamma = 1, \dots, t$. For simplicity, we consider only the poles at $z_{i_1} = z_{j_1} + 2\pi i k$, since the remaining poles, obtained by replacing $j_1$ with $j_{\gamma}$, can be treated similarly and yield identical contributions, giving a total of $t$ such contributions. We derive that 
\begin{align}
\mathscr I_{1,t}(S, T; \emptyset, \emptyset) &=  -\frac{tN(\alpha - 1)_{+}}{(2\pi i)^{2t - 1}} \int_{(\delta)^{t - 1}} \int_{(-\delta)^{t}}   \widetilde{f}(-z_{j_1}) \bigg( \sum_{k \in \mathbb{Z}} \widetilde{f}(z_{j_1}+2 \pi i k) e^{2 \pi i k (\alpha-1) N} \bigg)   \notag \\
& \quad \times
\prod_{\ell = 2}^{t} \widetilde{f}(z_{i_\ell}) \widetilde{f}(-z_{j_\ell} ) \frac{\prod_{\gamma = 2}^t \prod_{\delta = 2}^{ t} z(z_{i_\gamma} - z_{j_\delta})z(z_{j_\delta} - z_{i_\gamma})}{\prod_{2 \leq \gamma_1, \gamma_2 \leq t \atop \gamma_1 \neq \gamma_2} z(z_{i_{\gamma_1}} - z_{i_{\gamma_{2}}} )\prod_{2 \leq \delta_1, \delta_2 \leq  t \atop \delta_1 \neq \delta_2} z(z_{j_{\delta_1}} - z_{j_{\delta_{2}}} ) } \notag \\
&\quad \times 
  e^{N( \alpha - 1)\sum_{\gamma = 2}^t (z_{i_\gamma}
- z_{j_\gamma}) }\> dz_{j_1} \cdots \> dz_{j_t} \> dz_{i_2} \cdots \> dz_{i_t} + O(N^{t - 1}). \label{S1,T1=0 Case}
\end{align}
For clarity, we mention that the poles arise from the factor $\delta= \gamma=1$ in the numerator in \eqref{eqn:explitcitprodZ}. The product in the numerator when $\gamma=1$ and $2 \leq \delta \leq t$ cancels with the $z_{j_1}$ part of $Z^{\dagger}(T,T^-)$ in the denominator, after substituting $z_{i_1} = z_{j_1}+2 \pi i k$ and noting that $z(x)$ is $2 \pi i$-periodic. Similarly, the product in the numerator when $\delta=1$ and $2 \leq \gamma \leq t$ cancels with the $z_{i_1}$ part of $Z^{\dagger}(S,S^-)$ in the denominator.
\par
Now evaluating the $z_{j_1}$ integral as before, we get a factor of $D_{f^2}(\alpha)$.   
By induction, we then obtain \eqref{resultIG1S1T1emptyset} as desired.

\subsubsection{\bf Case 2: $S_1 \neq \emptyset$ or $T_1 \neq \emptyset$.} \label{sec:S1T1nonempty} Explicitly, for $\delta_1 < \delta$, we write
\est{ &\mathscr I_{ 1, t}(S, T; S_1, T_1) \\ &=\frac{1}{(2\pi i)^{2|S| + |S_1| + |T_1|}}  \int_{(\delta)^{|S|}}\int_{(\delta_1)^{|S_1| }} \int_{(-\delta)^{|T| }} \int_{(-\delta_1)^{|T_1| }} \prod_{\ell \in S  \sqcup S_1  } \widetilde{f}(z_{\ell} )\prod_{\ell \in  T \sqcup T_1 } \widetilde{f}(-z_{\ell} )    \\
&\quad \times  \frac{Z(S,T)Z(S^-,T^-)} {
Z^{\dagger}(S,S^-)Z^{\dagger}(T,T^-)}  \prod_{\beta \in S_1 \sqcup T_1} H_{S,T}(z_{\beta}) \\
&\quad \times e^{(\alpha - 1) N \left( \sum_{\ell \in S} z_{\ell} - \sum_{\ell \in T} z_\ell \right)} e^{-\alpha N \left( \sum_{\ell \in  T_1} z_{\ell} - \sum_{\ell \in  S_1} z_\ell \right)}\> dz_{T \sqcup T_1} \> dz_{S \sqcup S_1} . }

If $S, T = \emptyset$, $H_{S, T}(z_{\beta}) = 0.$ We will now consider the case when $S, T \neq \emptyset$. If $\alpha < 1$, we move the integral over $z_{\ell}$, where $\ell$ is the maximum index in $S$ to the far right. It passes no pole since possible poles are $z_\ell = z_{j}+2 \pi i k$ for $k \in \mathbb{Z}$ where $- z_j \in T$ or $z_\ell = z_k+2 \pi i k$ for $k \in \mathbb{Z}$ where $z_k \in S_1 \cup (-T_1)$ and $\delta > \delta_1.$ Hence the integral is zero. For $\alpha = 1$, the integral depends on $N$ only for the variables in $S_1, T_1$. These have only simple poles. Thus the integral is $O(1).$

For $\alpha > 1,$ let $S =  \{z_{i_1},\dots, z_{i_{t}}\}$, where $i_1 < i_2 < \cdots< i_t$, $T = \{ -z_{j_1},\dots, -z_{j_t}\}$, where $j_1 < j_2 < \cdots < j_t,$  $S_1 = \{z_{k_1},\dots, z_{k_{r_1}} \},$ where $k_1 < k_2 < \dots < k_{r_1}$ and $T_1 = \{ -z_{\ell_1},\dots, -z_{\ell_{r_2}}\},$ where $\ell_1 < \ell_2 < \cdots < \ell_{r_2}$.
For $1 \leq i \leq r_1$, we have
\est{H_{S, T}(\{z_{k_i}\}) = \sum_{ \delta = 1 }^t \frac{z'}{z}(z_{k_i} - z_{i_ \delta}) - \sum_{ \gamma = 1 }^t \frac{z'}{z}(z_{k_i} - z_{j_\gamma}).}
Similarly, for $1 \leq  i \leq r_2,$
\est{H_{S, T}(\{-z_{\ell_i}\}) = \sum_{ \gamma = 1 }^t \frac{z'}{z}(-z_{\ell_i} + z_{j_\gamma}) - \sum_{ \delta = 1 }^t \frac{z'}{z}(-z_{\ell_i} + z_{i_{\delta}})  .}
We will show  that 
\begin{equation} \label{resultIG1tS1T1notempty} \mathscr I_{1, t}(S, T; S_1, T_1) = O(N^{t}).
\end{equation}
We first illustrate the idea for $t = 1$. In this situation, we have
\est{ \mathscr I_{1, 1}(S, T; S_1, T_1) &=\frac{1}{(2\pi i)^{2 + |S_1| + |T_1|}}  \int_{(\delta_{i_1})}\int_{(\delta_{k_1})}...\int_{(\delta_{k_{r_1}})} \int_{(-\delta_{j_1})} \int_{(-\delta_{\ell_1}) }...\int_{(-\delta_{\ell_{r_2}})}   \\
&\quad \times  \widetilde{f}(z_{i_1}) \widetilde{f}(-z_{j_1})\left[\prod_{i = 1 }^{r_1} \widetilde{f}(z_{k_{i}} )\prod_{i = 1 }^{r_2} \widetilde{f}(-z_{\ell_{i}} ) \right]  z(z_{i_1} - z_{j_1}) z(z_{j_1} - z_{i_1}) \\
&\quad \times e^{(\alpha - 1) N \left(  z_{i_1} -  z_{j_1} \right)} e^{-\alpha N \left( \sum_{i = 1}^  {r_2} z_{\ell_i} - \sum_{i = 1}^{r_1} z_{k_i} \right)}\\
&\quad \times \prod_{m = 1}^{r_1} \left[  \frac{z'}{z}(z_{k_{m}} - z_{i_{1}}) -  \frac{z'}{z}(z_{k_{m}} - z_{j_1})\right] \\
&\quad \times \prod_{m = 1}^{r_2} \left[  \frac{z'}{z}(-z_{\ell_m} + z_{j_1}) -  \frac{z'}{z}(-z_{\ell_m} + z_{i_1}) \right]\> dz_{T_1} \> dz_{j_1} \> dz_{S_1} \> dz_{i_1} . }
We move the integral over each $z_{k_m}$ to the far left, encountering simple poles at $z_{k_m} = z_{j_1}+2 \pi i k$ and  $z_{k_m} = z_{i_1}+2 \pi i k$ for $k \in \mathbb{Z}$ if $k_m > i_1.$ Then we move the integral over $z_{\ell_m}$ to the far right, encountering simple poles at $z_{\ell_m} = z_{i_i}+2 \pi ik$ and $z_{\ell_m} = z_{j_1}+2 \pi ik$ for $k \in \mathbb{Z}$ if $\ell_m > j_1.$ After this process, the integral is a linear combination of $O_{a,b}(1)$ integrals of the form
\est{ &\mathscr L_{1, 1}(g_1, g_2, A(\alpha), B(\alpha)) \\
&\quad =\frac{1}{(2\pi i)^{2}}  \int_{(\delta_{i_1})}\int_{(-\delta_{j_1})}    \widetilde{f}(z_{i_1}) \widetilde{f}(-z_{j_1})  z(z_{i_1} - z_{j_1}) z(z_{j_1} - z_{i_1}) \\
&\quad \quad  \times \bigg ( \sum_{k_1 \in \mathbb{Z}} \widetilde{f}(z_{i_1}+2 \pi i k_1) e^{2 \pi i \alpha N k_1}\bigg)^{g_1} \bigg( \sum_{k_2 \in \mathbb{Z} } \widetilde{f}(-z_{j_1}+2 \pi i k_2) e^{2 \pi i \alpha N k_2} \bigg) ^{g_2} \\
& \quad \quad \times e^{A(\alpha, N)   z_{i_1} + B(\alpha, N)  z_{j_1} } \> dz_{j_1} \>  dz_{i_1} ,}
where $A(\alpha, N)$ and $B(\alpha, N)$ are of the form $C(\alpha) N + D(\alpha)$.
If $A(\alpha, N) < 0$, we move the integral to the far right and encounter no poles, so the integral is zero. If $A(\alpha, N) > 0$, we move the contour over $z_{i_1}$ to the far left and encounter the double poles at $z_{i_1} = z_{j_1}+2 \pi i k$ for $k \in \mathbb{Z}$. Now in order to estimate the $z_{j_1}$ integral, we push it to $\tRe(z_{j_1})=0$ line where we can absolutely bound the exponential factor by $1$. The contribution from the residues arising from these double poles is $O(N)$ since
\begin{align*}
&\frac{A(\alpha,N)}{2 \pi i} \sum_{k \in \mathbb{Z}}  \int_{(0)}    \lvert \widetilde{f}(-z_{j_1}) \widetilde{f}(z_{j_1}+2 \pi i k) \rvert   \\
& \quad \times \left | \sum_{k_1 \in \mathbb{Z}} \widetilde{f}(z_{j_1}+2 \pi i k+2 \pi i k_1) e^{2 \pi i \alpha N k_1}\right |^{g_1} \left | \sum_{k_2 \in \mathbb{Z} } \widetilde{f}(-z_{j_1}+2 \pi i k_2) e^{2 \pi i \alpha N k_2} \right | ^{g_2}  \, dz_{j_1} \ll N.
\end{align*}
If $A(\alpha, N) = 0,$ we consider the integral over $z_{j_1}$ instead and by the same argument, the contribution is $O(N).$
\par
For general $t$, we have the expression
\est{ &\mathscr I_{ 1, t}(S, T; S_1, T_1)\\ &=\frac{1}{(2\pi i)^{2|S| + |S_1| + |T_1|}}  \int_{(\delta_{i_1})}\cdots \int_{(\delta_{i_t})}\int_{(\delta_{k_1})}\cdots \int_{(\delta_{k_{r_1}})} \int_{(-\delta_{j_1})} \cdots \int_{(-\delta_{j_t})}\int_{(-\delta_{\ell_1}) } \cdots \int_{(-\delta_{\ell_{r_2}})}      \\
&\quad \times \prod_{\ell \in S   \sqcup S_1  } \widetilde{f}(z_{\ell} ) \prod_{\ell \in T \sqcup  T_1 } \widetilde{f}(-z_{\ell} )\frac{\prod_{\gamma = 1}^t \prod_{\delta = 1}^{ t} z(z_{i_\gamma} - z_{j_\delta})z(z_{j_\delta} - z_{i_\gamma)}}{\prod_{1 \leq \gamma_1, \gamma_2 \leq t \atop \gamma_1 \neq \gamma_2} z(z_{i_{\gamma_1}} - z_{i_{\gamma_{2}}} )\prod_{1 \leq \delta_1, \delta_2 \leq  t \atop \delta_1 \neq \delta_2} z(z_{ j_{\delta_1}} - z_{j_{\delta_{2}}} ) } \\
&\quad \times \prod_{m = 1}^{r_1} \left[  \sum_{ \delta = 1 }^t \frac{z'}{z}(z_{k_m} - z_{i_ \delta}) - \sum_{ \gamma = 1 }^t \frac{z'}{z}(z_{k_m} - z_{j_\gamma}) \right] \\
&\quad \times \prod_{m = 1}^{r_2} \left[ \sum_{ \gamma = 1 }^t \frac{z'}{z}(-z_{\ell_m} + z_{j_\gamma}) - \sum_{ \delta = 1 }^t \frac{z'}{z}(-z_{\ell_m} + z_{i_{\delta}})\right] \\
&\quad \times e^{(\alpha - 1) N \left( \sum_{\ell \in S} z_{\ell} - \sum_{\ell \in T} z_\ell \right)}e^{-\alpha N \left( \sum_{\ell \in  T_1} z_{\ell} - \sum_{\ell \in  S_1} z_\ell \right)}\> dz_{ T_1} \> dz_{T} \> dz_{ S_1} \> dz_{S}. }
We move the integral over each $z_{k_m}$ to the far left, encountering simple poles at $z_{k_m} = z_{j_\gamma}+2 \pi i k$ for $k \in \mathbb{Z}$, where $\gamma = 1,\dots, t$ and $z_{k_m} = z_{i_\delta}+2 \pi i k$ for $k \in \mathbb{Z}$ if $k_m > i_{\delta}.$ Then we move the integral over each $z_{\ell_m}$ to the far right, again encountering simple poles at $z_{\ell_m} = z_{i_{\delta}}+2 \pi i k$ for $k \in \mathbb{Z}$ where $\delta = 1,\dots, t$, and $z_{\ell_m} = z_{j_{\gamma}}+2 \pi i k$ for $k \in \mathbb{Z}$ if $\ell_m > j_{\gamma}.$ After this process, we arrive at an integral which is a linear combination of $O_{a,b}(1)$ integrals of the form:
\est{ & \mathscr L_{1, t}(\{ g_{1,\ell}, g_{2,\ell}, A_\ell(\alpha), B_\ell(\alpha) \}_{\ell \in S\sqcup T} )\\ &=\frac{1}{(2\pi i)^{2|S| }}  \int_{(\delta_{i_1})} \cdots \int_{(\delta_{i_t})} \int_{(-\delta_{j_1})} \cdots \int_{(-\delta_{j_t})}   \frac{\prod_{\gamma = 1}^t \prod_{\delta = 1}^{ t} z(z_{i_\gamma} - z_{j_\delta})z(z_{j_\delta} - z_{i_\gamma)}}{\prod_{1 \leq \gamma_1, \gamma_2 \leq t \atop \gamma_1 \neq \gamma_2} z(z_{i_{\gamma_1}} - z_{i_{\gamma_{2}}} )\prod_{1 \leq \delta_1, \delta_2 \leq  t \atop \delta_1 \neq \delta_2} z(z_{ j_{\delta_1}} - z_{j_{\delta_{2}}} ) }  \\
&\quad \times \left[\prod_{\ell \in S   } \widetilde{f}(z_{\ell}  )\bigg ( \sum_{k \in \mathbb{Z}} \widetilde{f}(z_{\ell}+2 \pi i k) e^{2 \pi i \alpha N k}\bigg)^{g_{1,\ell}} \right] \left[\prod_{\ell \in  T  } \widetilde{f}(-z_{\ell}  )\bigg ( \sum_{k \in \mathbb{Z}} \widetilde{f}(-z_{\ell}+2 \pi i k) e^{2 \pi i \alpha N k}\bigg)^{g_{2,\ell}} \right]\\
&\quad \times e^{ \left( \sum_{\ell \in S} A_\ell (\alpha, N) z_{\ell} + \sum_{\ell \in T} B_{\ell}(\alpha, N)z_\ell \right)} \> dz_{T} \>  \> dz_{S}, }
where $A_{\ell}(\alpha, N)$ and $B_{\ell}(\alpha, N)$ are of the form $C_{\ell} (\alpha) N + D_{\ell}(\alpha)$. Let us focus on the integral over $z_{\ell}$ when $\ell = i_1$. The argument for the other choices is the same. If $A_{i_1}(\alpha, N) < 0$, we move the integral over $z_{i_1}$ to the far right and encounter no poles, so the integral is zero. If $A_{i_1}(\alpha, N) > 0$, we move the contour over $z_{i_1}$ to the far left and encounter the double pole at $z_{i_1} = z_{j_\gamma}+2 \pi ik$ for $k\in \mathbb{Z}$ and $\gamma = 1,\dots, t$. We consider the pole at $z_{i_1} = z_{j_1}+2 \pi i k$ as the argument for the other poles is the same. The contribution from this term is 
\est{  &\sum_{k \in \mathbb{Z}} \frac{A_{i_1}(\alpha, N)}{(2\pi i)^{2|S| -1 }}  \int_{(\delta_{i_2})}\cdots \int_{(\delta_{i_t})} \int_{(-\delta_{j_1})} ...\int_{(-\delta_{j_t})}  \widetilde{f}(-z_{j_1}) \widetilde{f}(z_{j_1}+2 \pi i k) \\
& \times \bigg ( \sum_{k_1 \in \mathbb{Z}} \widetilde{f}(z_{j_1}+2 \pi i k+2 \pi i k_1) e^{2 \pi i \alpha N k_1}\bigg)^{g_{i_1}} \bigg( \sum_{k_2 \in \mathbb{Z} } \widetilde{f}(-z_{j_1}+2 \pi i k_2) e^{2 \pi i \alpha N k_2} \bigg) ^{g_{j_1}} \\
& \times \prod_{\ell \in S \setminus \{i_1\}   } \widetilde{f}(z_{\ell}  )\bigg ( \sum_{k \in \mathbb{Z}} \widetilde{f}(z_{\ell}+2 \pi i k) e^{2 \pi i \alpha N k}\bigg)^{g_{1,\ell}} \prod_{\ell \in T\setminus \{j_1\}   } \widetilde{f}(-z_{\ell}  )\bigg ( \sum_{k \in \mathbb{Z}} \widetilde{f}(-z_{\ell}+2 \pi i k) e^{2 \pi i \alpha N k}\bigg)^{g_{2,\ell}}  \\
& \times \frac{\prod_{\gamma = 2}^t \prod_{\delta = 2}^{ t} z(z_{i_\gamma} - z_{j_\delta})z(z_{j_\delta} - z_{i_\gamma)}}{\prod_{2 \leq \gamma_1, \gamma_2 \leq t \atop \gamma_1 \neq \gamma_2} z(z_{i_{\gamma_1}} - z_{i_{\gamma_{2}}} )\prod_{2 \leq \delta_1, \delta_2 \leq  t \atop \delta_1 \neq \delta_2} z(z_{ j_{\delta_1}} - z_{j_{\delta_{2}}} ) } \\
& \times e^{\left( \sum_{\ell \in {S \setminus \{i_1\}}} A_\ell (\alpha, N) z_{\ell} + \sum_{\ell \in T} B_{\ell}(\alpha, N)z_\ell \right)} \> dz_{T} \>  \> dz_{S \setminus \{z_{i_1}\}} + O(N^{t-1}). }
Taking the $z_{j_1}$ integral outside, the inside integral is $\ll N^{t-1}$ by the induction argument since we have $\lvert S \rvert = \lvert T \rvert =t-1$ now. The $z_{j_1}$ integral is $\ll 1$ similar to how we estimated in the case $t=1$. Therefore, the entire integral above is $O(N^t).$ For clarity, we emphasize on two key points here. Firstly, the integral over $z_{j_1}$ is again taken on the $\tRe(z_{j_1})=0$ line so that we have the bound $|e^{B_{{j_1}}(\alpha,N)z_{j_1}} \rvert \leq 1$. Secondly, to be more precise, in the induction step, the Mellin transform factors associated to the remaining variables in $S\setminus\{z_{i_1}\}$ and $T\setminus\{z_{j_1}\}$ has changed slightly, with an additional factor of the form
\[
\bigg ( \sum_{k \in \mathbb{Z}} \widetilde{f}(\pm z_{\ell}+2 \pi i k) e^{2 \pi i \alpha N k}\bigg)^{g_{\ell}}.
\]
However, this does not cause any issues since these additional factors decay rapidly over vertical lines. Therefore the same argument goes through.
\par
If $A_{i_1}(\alpha, N) = 0,$ we consider the integral over $z_{j_i}$ instead and by the same argument, the contribution is $O(N^t).$

\subsection{Proof of Lemma \ref{lem:IabKLwhenL1toaKa+1tob}.}\label{subsec: Proof of lem:IabKLwhenL1toaKa+1tob}
We will consider the cases $a \neq b$ and $a = b.$
\subsubsection{\bf Case 1: $a \neq b$.}  Since $|S|, |T| \leq \min\{ a, b\}$, $|S| = |T| = t$ and $|S_2| = |T_2| = t_2$, we must have $S_1 \neq \emptyset$ or $T_1 \neq  \emptyset.$ Moreover, $t + t_2 \leq \min\{a, b\} \leq \frac{r -1}{2}.$ This is Case 2 from Section \ref{subsec: Evaluating I(G1, t)}. By \eqref{ItSTS1T1sigma}, \eqref{resultIG2} and \eqref{resultIG1tS1T1notempty}, we have
\est{\mathscr I_t(S, T; S_1, T_1, \sigma) \ll N^{t + t_2} \ll N^{\frac{r - 1}{2}},}
and we obtain \eqref{goal:aneqb} in Lemma \ref{lem:IabKLwhenL1toaKa+1tob}. 

\subsubsection{\bf Case 2: $a = b = n$.} Let $ |S| = |T| = t$ and $|S_2| = |T_2| = t_2$. If $S_1 \neq \emptyset$ or $T_1 \neq \emptyset$, we have $|S_1 + T_1| \geq 2n - 2t - 2t_2 \geq 2.$  Then by similar arguments to Case 1, we have 
$$ \mathscr I_t(S, T; S_1, T_1, \sigma) \ll N^{\frac{r - 2}{2}} = N^{n - 1}.$$
When $S_1 = T_1 = \emptyset,$ $t_2 = n - t.$  By \eqref{ItSTS1T1sigma}, \eqref{resultIG2} and \eqref{resultIG1S1T1emptyset}, we have for $\alpha > 1$,
\est{ \mathscr I_t(S, T; S_1, T_1, \sigma) =  (-1)^t t! (\alpha - 1)_{+}^t\alpha^{n - t}\left( D_{f^2}(\alpha) N \right)^{n} + O(N^{n-1}). }
Moreover, there are $(n-t)!$ bijections $\sigma: S_2 \rightarrow T_2,$ and there are ${n \choose t}^2$ ways to choose the subsets $S$ and $T$ of $z_{K}$ and $-z_L$. Thus by \eqref{decomposeJ*intoJ*t}--\eqref{ItSTS1T1sigma}, we have
\est{\mathcal{I}_{a, b}(K, L) &= \sum_{t = 0}^n {n \choose t}^2 (n-t)! (-1)^t t! (\alpha - 1)_{+}^t\alpha^{n - t}\left( D_{f^2}(\alpha) N \right)^{n} + O(N^{n -1})\\
&= n! \left(D_{f^2}(\alpha) N\right)^{n} \sum_{t = 0}^n {n \choose t}  (-1)^t  (\alpha - 1)_{+}^t\alpha^{n - t} + O(N^{n -1}) \\
&= n! \left(D_{f^2}(\alpha) N\right)^{n} + O(N^{n -1}), \quad \alpha>1.}
When $\alpha \leq 1,$ the contribution comes from $t = 0,$ that is, the case when $\lvert S_2 \rvert = \lvert T_2 \rvert =n$. There are $n!$ bijections $\sigma$ from $S_2$ to $T_2$ and thus
$$ \mathcal{I}_{a, b}(K, L) = n! \left( \alpha D_{f^2}(\alpha)  N )^2\right)^{n} + O(N^{n -1})$$
as desired. This completes the proof of Lemma \ref{lem:IabKLwhenL1toaKa+1tob}. \qed
\section{Proof of Lemma \ref{lem: M=0} -- Bound for $I_{a,b}(K, L,\emptyset)$ }\label{sec: M=0}
 Recall that
\begin{align*}
I_{a, b}(K, L, \emptyset)= \frac{1}{(2\pi i)^{r+ 1}}&\int_{(\delta)^{|K|}} \int_{(-\delta)^{|L|}}J^*(z_K;-z_L)F(iz_1, \dots, iz_{r+1}) \> dz_{1} \cdots \> dz_{r+ 1},
\end{align*}
where $r=a+b$, $K\sqcup L = \{1, \dots, r+1\}$ and
\begin{align*}
F(iz_1, \dots, iz_{r+1}) &= \widetilde{g}(-z_{r+ 1}) \prod_{\ell = 1}^{a} \widetilde{f}(-(z_{\ell} - z_{r + 1})) \prod_{\ell = a+ 1}^{r} \widetilde{f}(z_{\ell} - z_{r + 1})  \\
& \quad \times e^{-\alpha N \left( \sum_{\ell = 1}^a z_{\ell} - \sum_{\ell = a + 1}^{r} z_\ell - (a - b)z_{r + 1}\right)}.
\end{align*}
Our goal is to show that 
$$I_{a,b}(K, L, \emptyset) \ll N^{\frac{r+1}{2}}.$$ 
The key point here is that since $M = \emptyset$, the factor $N^{\lvert M\rvert}$ in Theorem \ref{thmfromConreySnaith} has no size contribution and thus, this whole case contributes to error terms. To proceed, by the same argument as in Section \ref{subsec: M=a+b+1}, terms with $j \in K$ for some $j \in \{1,\ldots,a\}$ or $j \in L$ for some $j \in \{a+1,\ldots,r\}$ do not contribute to our integral. Thus, we may restrict our attention to the case where $\{1,\ldots,a\} \subseteq L$ and $\{a+1,\ldots,r\} \subseteq K$. We distinguish two cases according to whether $r+1 \in K$ or $r+1 \in L$. We provide details only for the former, as the latter follows by a similar argument.

\subsection{Initial Steps} We have $K = \{a+1, \dots, r+1\}$ and $L=\{1, \dots, a\}$. By the change of variables $z_\ell - z_{r+1}$ to $z_{\ell}$ in $I_{a, b}(K, L, \emptyset)$ for all $\ell \in \{1, 2, \dots, r\}$, we obtain
\begin{align*}
I_{a, b}(K, L, \emptyset)&= \frac{1}{(2\pi i)^{r+ 1}}\int_{(\delta)^{|K|}} \int_{(-\delta)^{|L|}}J^*(\{z_{a+1}, \dots, z_{r}, 0\}+z_{r+1};-(z_L+z_{r+1})) \\
& \quad \times \widetilde{g}(-z_{r + 1}) \prod_{\ell = 1}^{a } \widetilde{f}(-z_{\ell}) \prod_{\ell = a+1}^{r} \widetilde{f}(z_{\ell})  e^{-\alpha N \left( \sum_{\ell = 1}^a z_{\ell} - \sum_{\ell = a + 1}^{r} z_\ell \right)} \> dz_{1} \cdots \> dz_{r + 1} \\
& = \frac{g(1)}{(2\pi i)^{r}}\int_{(\delta)^{|K|-1}} \int_{(-\delta)^{|L|}}J^*(z_{K'} \cup \{0\};-z_L) \prod_{\ell = 1}^{a } \widetilde{f}(-z_{\ell})\prod_{\ell = a+ 1}^{r} \widetilde{f}(z_{\ell})   \\
& \quad \times  e^{-\alpha N \left( \sum_{\ell = 1}^a z_{\ell} - \sum_{\ell = a + 1}^{r} z_\ell \right)} \> dz_{1} \cdots \> dz_{r}
\end{align*}
where $K' = K \setminus \{r+1\}$ and in the second equality, we have used the invariance relation
$$J^*((z_{K'} \cup \{0\}) + z_{r + 1}; -(z_L + z_{r + 1})) = J^*(z_{K'} \cup \{0\}; - z_L).$$
Following \eqref{eqn:Jtsum} and \eqref{def:JtST}, we write
\es{\label{decomposeJ*intoJ*t M=0}J^*(z_{K'} \cup \{0\};-z_L) = \sum_{t = 0}^{\min\{a, b+1 \}} J^*_t(z_{K'} \cup \{0\}; - z_L),}
and
\es{ \label{eqn:Jtsum M=0} J^*_t(z_{K'} \cup \{0\},-z_L)&:=  \sum_{S\subset z_{K'} \cup \{0\},T\subset -z_L\atop
|S|=|T| = t} \mathfrak J_t(S, T),
}
where 
\est{\mathfrak J_t(S, T) := e^{-N(\sum_{\hat \alpha\in S} \hat \alpha
+\sum_{\hat{\beta}\in T}\hat\beta)} \frac{Z(S,T)Z(S^-,T^-)} {
Z^{\dagger}(S,S^-)Z^{\dagger}(T,T^-)}  \sum_{{(z_{K'} \cup \{0\}\setminus S) \sqcup (-z_L\setminus T)\atop =
U_1 \sqcup \dots \sqcup U_Y}\atop |U_y|\le 2}\prod_{y=1}^Y H_{S,T}(U_y).} 
Similar to \eqref{def:JtST}, we then obtain
\es{\label{def:JtST M=0}\mathfrak J_t(S, T)  
&:= \sum_{\substack{S_1 \sqcup S_2 = z_{K'} \cup \{0\} \setminus S \\ T_1 \sqcup T_2 = -z_L \setminus T \\ |S_2| = |T_2| }} \sum_{\substack{\sigma : S_2 \rightarrow T_2 \\ \sigma \ \textrm{is a bijection}}} \mathfrak J_t(S, T; S_1, T_1, \sigma).}

Let $\mathscr I_t(S, T; S_1, T_1, \sigma)$ be the integral contribution to $\mathcal I_{a, b}(K, L, \emptyset)$ from $\mathfrak J_t(S, T; S_1, T_1, \sigma).$ We again write
\es{\label{ItSTS1T1sigma M=0}\mathscr I_t(S, T; S_1, T_1, \sigma) =  \mathscr I_{1, t}(S, T; S_1, T_1) \mathscr I_{2}(S_2, T_2; \sigma).}

\subsection{\bf Evaluating $\mathscr I_{2}(S_2, T_2; \sigma)$} If $0 \in S_2$, then we have
\begin{align}
\label{ItG2ST M=0}
&\mathscr I_{2}( S_2, T_2; \sigma)  \notag \\
&:=\frac{1}{(2\pi i)^{|S_2| + |T_2|-1}}  \int_{(\delta)^{|S_2|-1}} \int_{(-\delta)^{|T_2|}} \prod_{\ell \in   T_2 } \widetilde{f}(-z_{\ell} ) \prod_{\ell \in  S_2  \setminus \{0\}} \widetilde{f}(z_{\ell} )  \notag \\
& \quad \times \left( \frac{z'}{z}\right)' (- z_{\sigma(0)})e^{-\alpha N  z_{\sigma(0)}} \prod_{\beta \in S_2 \setminus \{0 \}} \left[\left( \frac{z'}{z}\right)' (z_{\beta} - z_{\sigma(\beta)})e^{-\alpha N \left(  z_{\sigma(\beta)} -  z_{\beta} \right)}\right] \> dz_{T_2} \> dz_{S_2 \setminus \{0\}}  \notag \\
& = \frac{(\alpha N)^{|S_2|-1}}{(2\pi i)^{|T_2|-1}} \int_{(-\delta)^{|T_2|-1}} \left[\prod_{\ell \in T_2 \setminus \{\sigma(0)\}} \widetilde{f}(-z_{\ell} ) \cdot \bigg( \sum_{k \in \mathbb{Z}} \widetilde{f}(z_{\ell} +2 \pi i k) e^{2 \pi i k \alpha N} \bigg) \right]  dz_{T_2 \setminus \{\sigma(0)\} }  \notag \\
& \quad \times \frac{1}{2 \pi i} \int_{(-\delta)} \widetilde{f}(-z_{\sigma(0)} ) \left( \frac{z'}{z}\right)' (- z_{\sigma(0)})e^{-\alpha N z_{\sigma(0)}} d z_{\sigma(0)} + O(N^{|S_2| - 1})  \notag \\
& =  (\alpha N)^{|S_2|} D_{f}(\alpha) (D_{f^2}(\alpha))^{|S_2|-1} + O(N^{|S_2| - 1}).
\end{align}
If $0 \notin S_2$, then the argument is exactly how we obtained \eqref{resultIG2} and we get
\begin{align}\label{resultIG2 M=0}
\mathscr I_{2}(S_2, T_2; \sigma)
&= \left( \alpha D_{f^2}(\alpha)  N\right)^{|S_2|} + O(N^{|S_2| -1}).
\end{align}

\subsection{\bf Evaluating $\mathscr I_{1,t}(S, T; S_1,T_1)$} If $0 \in S$, we have
\begin{align}\label{ItG1ST}
\mathscr I_{1, t}(S, T; S_1, T_1) &:=\frac{1}{(2\pi i)^{2|S| + |S_1| + |T_1|-1}}  \int_{(\delta)^{|S| + |S_1|-1}} \int_{(-\delta)^{|T| + |T_1|}} \notag \\
& \quad \times \prod_{\ell \in  T \sqcup T_1  }\widetilde{f}(-z_{\ell} ) \prod_{\ell \in S  \sqcup S_1  \setminus \{0\} } \widetilde{f}(z_{\ell} )  \notag \\
&\quad \times e^{-N(\sum_{\ell \in S} z_{\ell} 
- \sum_{\ell \in T}z_{\ell})} \frac{Z(S,T)Z(S^-,T^-)} {
Z^{\dagger}(S,S^-)Z^{\dagger}(T,T^-)} \prod_{\beta \in S_1 \sqcup T_1} H_{S,T}(z_{\beta}) \notag \\
& \quad \times e^{-\alpha N \left( \sum_{\ell \in T \sqcup T_1} z_{\ell} - \sum_{\ell \in S \sqcup S_1} z_\ell \right)} \> dz_{T \sqcup T_1} \> dz_{S \sqcup S_1}.
\end{align}
When $S_1 = T_1 = \emptyset$, this simplifies to
\est{ \mathscr I_{ 1, t}(S, T; \emptyset, \emptyset) &=\frac{1}{(2\pi i)^{2|S|-1}}\int_{(\delta)^{|S|-1 }} \int_{(-\delta)^{|T| }} \prod_{\ell \in  T } \widetilde{f}(-z_{\ell} ) \prod_{\ell \in S  \setminus \{0\}} \widetilde{f}(z_{\ell} ) \\
&\quad \times \frac{Z(S,T)Z(S^-,T^-)} {
Z^{\dagger}(S,S^-)Z^{\dagger}(T,T^-)}  e^{(\alpha - 1) N \left( \sum_{\ell \in S} z_{\ell} - \sum_{\ell \in T} z_\ell \right)} \> dz_{T } \> dz_{S \setminus \{0\}} . }
If $\alpha \leq 1,$ by the same argument as in Section \ref{sec:I1tS_1T1epmpty}, the contribution is $O(1).$ For $\alpha > 1$, 
to simplify the notation, we will let $S =  \{z_{i_1},\dots, z_{i_{t-1}}, 0\}$, where $i_1 < i_2 < \cdots < i_{t-1}$, and $T = \{ -z_{j_1},\dots, -z_{j_t}\}$, where $j_1 < j_2 < \cdots < j_t$ . The product of the $Z$ factors can be written as
\begin{align*}
\frac{Z(S,T)Z(S^-,T^-)} {
Z^{\dagger}(S,S^-)Z^{\dagger}(T,T^-)} &= \frac{\prod_{\gamma = 1}^{t-1} \prod_{\delta = 1}^{ t} z(z_{i_\gamma} - z_{j_\delta})z(z_{j_\delta} - z_{i_\gamma)}}{\prod_{1 \leq \gamma_1, \gamma_2 \leq t-1 \atop \gamma_1 \neq \gamma_2} z(z_{i_{\gamma_1}} - z_{i_{\gamma_{2}}} )\prod_{1 \leq \delta_1, \delta_2 \leq  t \atop \delta_1 \neq \delta_2} z(z_{ j_{\delta_1}} - z_{j_{\delta_{2}}} ) } \\
& \quad \times \frac{Z(\{0\},T)Z(\{0\},T^-)} {
Z^{\dagger}(\{0\},S^-) Z^{\dagger}(\{S\},\{0\})}.
\end{align*}
By the induction argument similar to Section \ref{sec:I1tS_1T1epmpty} and \eqref{ItG2ST M=0}, we can show that
\es{\label{resultIG1S1T1emptyset M=0}
\mathscr I_{ 1, t}(S, T; \emptyset, \emptyset) &=  (-1)^t t! (N(\alpha-1)_{+})^t D_f(\alpha) \left( D_{f^2}(\alpha)\right)^{t-1} + O(N^{t-1}).
}
When $0  \notin S$, following the same arguments in Section \ref{subsec: Evaluating I(G1, t)}, we have
\es{ \mathscr I_{1, t}(S, T; \emptyset, \emptyset) = (-1)^{t} t! \left( N(\alpha - 1)_{+} D_{f^2}(\alpha) \right)^t + O(N^{t-1}).}
\par
Finally, when $S_1 \neq \emptyset$ or $T_1 \neq \emptyset$, the calculations are the same as in Section \ref{subsec: Evaluating I(G1, t)} and we obtain the bound
\[
\mathscr I_{1, t}(S, T; S_1, T_1) \ll N^t.
\]
In particular, we emphasize here that the condition $S_1 \neq \emptyset$ or $T_1 \neq \emptyset$ gives rise only to simple poles involving the $S_1$ and $T_1$ variables and therefore does not contribute any factors of $N$.

\subsection{Proof of Lemma \ref{lem: M=0}}
The contribution to $I_{a, b}(K, L, \emptyset)$ from each $\mathscr I_t(S, T; S_1, T_1, \sigma)$ in \eqref{ItSTS1T1sigma M=0} is 
\[
\ll N^{\lvert S\rvert } \cdot N^{\lvert S_2 \rvert } \ll N^{\frac{r+1}{2}}.
\]
Since there are $O_{a,b}(1)$ choices of $S,T,S_1,T_1$ and $\sigma$, the desired conclusion follows. \qed

\section{Proof of Theorem \ref{thm:tripleRMTmoments} - Triple Correlation Moments $ \mathcal {RM}_r^{(3)}(\alpha_1,\alpha_2, N) $} \label{sec: TCS Moments Proof}
We consider the cases $\alpha_1 \neq \alpha_2$ and $\alpha_1 = \alpha_2$ separately. We shall borrow notations from Sections \ref{sec:avgRMTpaircorr}--\ref{sec: M=0}.
\subsection{The Case $\alpha_1 \neq \alpha_2$} By  Lemma \ref{lem:powerofRez}, in order to calculate $ \mathcal {RM}_r^{(3)}(\alpha_1,\alpha_2, N) $ for $r \geq 1,$ it suffices to consider the mixed moments
\begin{align}
\mathcal {T}_{a,b}^{(3)}(\alpha_1,\alpha_2, N) &= \frac{1}{Ng(1)} \int_{U(N)} \sum_{k} \widetilde{g}(i\theta_k) \left(  \mathcal{S}_{rm}^{(3)}( \alpha_1,\alpha_2, N ; \theta_k)   \right)^{a}\left(  \overline{\mathcal{S}_{rm}^{(3)}( \alpha_1,\alpha_2, N ; \theta_k)}   \right)^{b} \> dX_N  \notag \\
&= \frac{1}{Ng(1)} \int_{U(N)} \sum_{k }\sum_{ \substack{\vec{j_1}, \vec{j_2} }} \widetilde{g}(i\theta_k) \prod_{\ell = 1}^{a} \widetilde{f}(i(\theta_{j_{1,\ell}} - \theta_{k})) \prod_{\ell = a+1}^{r} \widetilde{f}(i(\theta_{k}-\theta_{j_{1,\ell}}))  \notag \\
& \quad \times \prod_{\ell = 1}^{a} \widetilde{f}(i(\theta_{k}-\theta_{j_{2,\ell}})) \prod_{\ell = a+1}^{r} \widetilde{f}(i(\theta_{j_{2,\ell}} - \theta_{k}))   \notag \\
& \quad \times e^{i\alpha_1 N \left( \sum_{\ell = 1}^a \theta_{j_{1,\ell}} - \sum_{\ell = a + 1}^{a+b} \theta_{j_{1,\ell}} - (a - b)\theta_k\right)} \notag \\
& \quad \times e^{i\alpha_2 N \left(- \sum_{\ell = 1}^a \theta_{j_{2,\ell}} + \sum_{\ell = a + 1}^{a+b} \theta_{j_{2,\ell}} + (a - b)\theta_k\right)}\> dX_N, \label{def:Tabtriple}   
\end{align}
where $a + b = r.$ By Theorem \ref{thmfromConreySnaith}, we obtain that
\est{\mathcal {T}_{a,b}^{(3)}(\alpha_1,\alpha_2, N) &= \frac{1}{ Ng(1)} \sum_{K \sqcup L \sqcup M=
\{1,\dots,2r + 1\}} N^{|M|} I_{a, b}(K, L, M),}
where
\es{ \label{def:Iab(K,L,M)triple}
I_{a, b}(K, L, M)= \frac{1}{(2\pi i)^{2r + 1}}&\int_{(\delta)^{|K|}} \int_{(-\delta)^{|L|}}\int_{(0)^{|M|}}J^*(z_K;-z_L) F(iz_1, \dots, iz_{2r+1}) \> \bf dz.}
To simplify notation, here we write $\textbf{dz}$ to represent the various multiple integrals that appear in our context. \par
By the same arguments as in Sections \ref{subsec: M contains i}--\ref{subsec: M=emptyset}, the main contribution comes from the case when $M = \{2r +1\}$. So from now on, we only consider this case. Let  
\[
K_1 = \{a+1,\dots,a+b\}, \quad K_2 = \{a+b+1, \dots, 2a+b\}
\]
and
\[
L_1 = \{1,\dots,a\}, \quad L_2 = \{2a+b+1, \dots, 2r\}.
\]
When $M = \{2r+1\}$, we have
\begin{align*}
F(iz_1, \dots, iz_{2r+1}) &= \widetilde{g}(-z_{2r + 1}) \prod_{\ell \in L_1 \cup L_2} \widetilde{f}(z_{2r+1}-z_{\ell}) \prod_{\ell \in K_1 \cup K_2} \widetilde{f}(z_{\ell}-z_{2r+1}) \\
& \quad \times e^{-\alpha_1 N \left( \sum_{\ell \in L_1} z_{\ell} - \sum_{\ell \in K_1} z_{\ell} - (a - b)z_{2r + 1}\right)}\\
& \quad \times e^{-\alpha_2 N \left( \sum_{\ell \in L_2} z_{\ell} -\sum_{\ell \in K_2} z_{\ell}  - (b - a)z_{2r+1}\right)}.
\end{align*}
Since $J^{*}$ is independent of $z_{2r+1}$, after a change of variables to \eqref{def:Iab(K,L,M)triple}, we see that the integral is nonzero only if $L=L_1 \cup L_2$ and $K=K_1 \cup K_2$. In this situation, we arrive at
\[
I_{a, b}(K, L, M) = g(1) \mathcal I_{a, b}(K, L),
\]
where 
\begin{align}
\label{def:IabKL 3Cor}
\mathcal I_{a, b}(K,L) &= \frac{1}{(2\pi i)^{2r}}  \int_{(\delta)^{|K|}} \int_{(-\delta)^{|L|}} J^*(z_K;-z_L) \prod_{\ell \in L} \widetilde{f}(-z_{\ell} )\prod_{\ell \in K} \widetilde{f}(z_{\ell} )  \notag \\
& \quad \times \prod_{j=1}^{2} e^{-\alpha_j N \left( \sum_{\ell \in L_j} z_{\ell} - \sum_{\ell \in K_j} z_{\ell}\right)} \> \bf dz.
\end{align}
We have the following lemma.

\begin{lem} \label{lem:IabKLwhenL1toaKa+1tob : 3Cor} Let the notations be as above. If $a = b = n$, then
\es{\label{goal:a=b}
\mathcal I_{a,b}(K, L) &=  n!^2 \left( C_{\alpha_1} D_{f^2}(\alpha_1) N\right)^{n} \left( C_{\alpha_2} D_{f^2}(\alpha_2) N\right)^{n} + O(N^{r-1}).
}
If $a \neq b$, then
\es{\label{goal:aneqb 3Cor} \mathcal I_{a, b}(K, L) \ll N^{r-\frac12}}
where the implied constants in both equations depend only on $\alpha_1,\alpha_2, a, b$ and $f$.
\end{lem}
The remainder of the subsection is devoted to the proof of Lemma \ref{lem:IabKLwhenL1toaKa+1tob : 3Cor}.
Following the notation from \eqref{decomposeJ*intoJ*t} and \eqref{def:JtST}, we write
\es{\label{decomposeJ*intoJ*ttriple}J^*(z_K; -z_L) =   \sum_{S\subset z_K,T\subset -z_L\atop
|S|=|T| = t} \mathfrak J_t(S, T),
}
where 
\es{\label{def:JtSTtriple}\mathfrak J_t(S, T) &= \sum_{\substack{S_1 \sqcup S_2 = z_K \setminus S \\ T_1 \sqcup T_2 = -z_L \setminus T \\ |S_2| = |T_2| }} \,\sum_{\substack{\sigma : S_2 \rightarrow T_2 \\ \sigma \ \textrm{is a bijection}}} \mathfrak J_t(S, T; S_1, T_1, \sigma).}
For each fixed $\sigma$, we can break $S_2$ into four disjoint sets
\[
S_2 = \bigsqcup_{1 \leq i,j \leq 2} \mathcal{E}_{i,j}
\]
where
\begin{align*}
\mathcal{E}_{i,j} &= \{ \beta \in S_2 \cap K_i \textrm{ and } \sigma(\beta) \in T_2 \cap L_j \},  \quad 1 \leq i,j \leq 2.
\end{align*}
The $\mathcal{E}_{i,j}$'s depend on $\sigma$ but we avoid it in the notation. Let $\mathscr I_t(S, T; S_1, T_1, \sigma)$ be the integral contribution to $\mathcal I_{a, b}(K, L)$ from $\mathfrak J_t(S, T; S_1, T_1, \sigma). $ We write
\es{\label{ItSTS1T1sigmatriple}\mathscr I_t(S, T; S_1, T_1, \sigma) =  \mathscr I_{1, t}(S, T; S_1, T_1) \mathscr I_{2}(S_2, T_2; \sigma),}
where 
\begin{align}\label{ItG1STtriple}
\mathscr I_{ 1, t}(S, T; S_1, T_1) &:=\frac{1}{(2\pi i)^{|S| + |S_1| + |T|+  |T_1|}}  \int_{(\delta)^{|S| + |S_1|}} \int_{(-\delta)^{|T| + |T_1|}} \prod_{\ell \in  T \sqcup  T_1} \widetilde{f}(-z_{\ell} ) \prod_{\ell \in S \sqcup  S_1 } \widetilde{f}(z_{\ell} ) \notag \\
&\quad \times e^{-N(\sum_{\ell \in S} z_{\ell} 
- \sum_{\ell \in T}z_{\ell})} \frac{Z(S,T)Z(S^-,T^-)} {
Z^{\dagger}(S,S^-)Z^{\dagger}(T,T^-)} \prod_{\beta \in S_1 \sqcup T_1} H_{S,T}(z_{\beta}) \notag \\
& \quad \times \prod_{j=1}^{2}  e^{-\alpha_j N \left( \sum_{\ell \in (T \sqcup T_1) \cap L_j} z_{\ell} - \sum_{\ell \in (S \sqcup S_1) \cap K_j} z_{\ell}\right)} \> \bf dz
\end{align}
and 
\begin{align} \label{ItG2STtriple}
\mathscr I_{2}( S_2, T_2; \sigma) &:=\frac{1}{(2\pi i)^{|S_2| + |T_2|}}  \int_{(\delta)^{|S_2|}} \int_{(-\delta)^{|T_2|}} \prod_{\ell \in T_2} \widetilde{f}(-z_{\ell} ) \prod_{\ell \in S_2} \widetilde{f}(z_{\ell} )  \notag \\
&\quad \times \prod_{\substack{\beta \in S_2}}\left( \frac{z'}{z}\right)' (z_{\beta} - z_{\sigma(\beta)})   \prod_{i,j=1}^{2} \prod_{\substack{\beta \in \mathcal{E}_{i,j}}} e^{\alpha_i N   z_{\beta} -\alpha_j N   z_{\sigma(\beta)}} \> \bf dz. 
\end{align}
\subsubsection{Evaluating $\mathscr I_{2}(S_2, T_2; \sigma)$} Moving the contour integral over $z_{\beta }$ for $\beta \in S_2$ to the far left, we encounter double poles at $z_{\beta} = z_{\sigma(\beta)}+2 \pi i k$ for $k \in \mathbb{Z}$. We obtain
\begin{align}\label{resultIG2triple}
\mathscr I_{G2}(S_2, T_2; \sigma) &= \frac{\alpha_1^{|\mathcal{E}_{1,1}|+|\mathcal{E}_{1,2}|} \alpha_2^{|\mathcal{E}_{2,1}|+|\mathcal{E}_{2,2}|} N^{|S_2|}}{(2\pi i)^{|T_2|}} \int_{(-\delta)^{|T_2|}} \prod_{\ell \in T_2} \widetilde{f}(-z_{\ell} ) \notag \\
&\quad \times \prod_{j=1}^{2}\prod_{\substack{\beta \in \mathcal{E}_{j,j}}} \bigg [ \sum_{k \in \mathbb{Z}} \widetilde{f}(z_{\sigma(\beta)}+2 \pi i k )e^{2 \pi i \alpha_j kN} \bigg] \notag \\
& \quad \times \prod_{\substack{i,j=1 \\ i \neq j }}^{2} \prod_{\substack{\beta \in \mathcal{E}_{i,j}}} \bigg [ \sum_{k \in \mathbb{Z}} \widetilde{f}(z_{\sigma(\beta)}+2 \pi i k )e^{2 \pi i \alpha_j kN} \bigg] e^{(\alpha_j-\alpha_i) N   z_{\sigma(\beta)}} \> \textbf{dz} + O(N^{|S_2| - 1}).
\end{align}
Since $f$ is compactly supported, the integrals over $z_{\sigma(\beta)}$ with $\beta \in \mathcal{E}_{1,2} \sqcup \mathcal{E}_{2,1}$ vanishes when $N$ is sufficiently large. Therefore, if $\mathcal{E}_{1,2} = \mathcal{E}_{2,1} = \emptyset$, the integrals over the remaining $z_{\sigma(\beta)}$ each evaluate to $D_{f^2}(\alpha_j)$. So we arrive at the following result.
\begin{lem}\label{lem: Contribution 1 3Cor}
Let the notations be as above. We have
\[
\mathscr I_{2}(S_2, T_2; \sigma) =
\begin{cases}
N ^{|S_2|} \prod_{j=1}^{2} (\alpha_j  D_{f^2}(\alpha_j) )^{|\mathcal{E}_{j,j}|}  +O(N^{|S_2| -1}), & \text{if } \mathcal{E}_{1,2} = \mathcal{E}_{2,1} = \emptyset,\\
O(N^{|S_2| -1}), & \text{otherwise}.
\end{cases}
\]
\end{lem}
\subsubsection{Evaluating $\mathscr I_{1, t}(S, T; S_1, T_1)$.} \label{subsec: Evaluating I(G1, t)triple} We first consider the case $S_1 = T_1 = \emptyset$ which shall contribute to the main terms. For this case, we have 
\est{ \mathscr I_{ 1, t}(S, T; \emptyset, \emptyset) &=\frac{1}{(2\pi i)^{2|S|}}  \int_{(\delta)^{|S| }} \int_{(-\delta)^{|T| }} \frac{Z(S,T)Z(S^-,T^-)} {
Z^{\dagger}(S,S^-)Z^{\dagger}(T,T^-)}  \prod_{\ell \in  T} \widetilde{f}(-z_{\ell} ) \prod_{\ell \in S } \widetilde{f}(z_{\ell} )  \\
& \quad \times \prod_{j=1}^{2} e^{(\alpha_j-1) N \left( \sum_{\ell \in S \cap K_j} z_{\ell}-\sum_{\ell \in T \cap L_j} z_{\ell}\right)} \> \bf dz.}
If $\alpha_2<1$, then $\alpha_1<1$ and we shift the integral over a corresponding $z_{\ell}$ with $\ell \in S\cap K_j$ to the far right or $\ell \in T\cap L_j$ to the far left, and the integral vanishes. If $\alpha_2=1$, then also $\alpha_1<1$. Now if $(S\cap K_1) \cup (T \cap L_1) \neq \emptyset$, the previous argument works. Otherwise, the integral is $O(1)$. So in what follows, we assume $\alpha_2>1$.
\par
We will let $S =  \{z_{i_1},\dots, z_{i_{t}}\}$, where $i_1 < i_2 < \cdots < i_t$, and $T = \{ -z_{j_1},\dots, -z_{j_t}\}$, where $j_1 < j_2 < \cdots < j_t$ . The product of the $Z$ factors can be written as
\es{\label{eqn:explitcitprodZtriple}&\frac{Z(S,T)Z(S^-,T^-)} {
Z^{\dagger}(S,S^-)Z^{\dagger}(T,T^-)} = \frac{\prod_{\gamma = 1}^t \prod_{\delta = 1}^{ t} z(z_{i_\gamma} - z_{j_\delta})z(z_{j_\delta} - z_{i_\gamma)}}{\prod_{1 \leq \gamma_1, \gamma_2 \leq t \atop \gamma_1 \neq \gamma_2} z(z_{i_{\gamma_1}} - z_{i_{\gamma_{2}}} )\prod_{1 \leq \delta_1, \delta_2 \leq  t \atop \delta_1 \neq \delta_2} z(z_{ j_{\delta_1}} - z_{j_{\delta_{2}}} ) }. }
For the basic case $t = 1,$ first assume that $S \subseteq K_1$ and $T \subseteq L_1$. Then
\est{\mathscr I_{1, 1}(S, T; \emptyset, \emptyset) &= \frac{1}{(2\pi i)^{2}}  \int_{(\delta)} \int_{(-\delta)}    \widetilde{f}(z_{i_1}) \widetilde{f}(-z_{j_1} )   e^{( \alpha_1 - 1)N(z_{i_1}
- z_{j_1}) } 
z(z_{i_1} - z_{j_1})z(z_{j_1} - z_{i_1}) \> \textbf{dz} \\
  & = -(\alpha_1 - 1)_{+} N D_{f^2}(\alpha_1) + O(1).}
The same conclusion holds with $\alpha_1$ replaced by $\alpha_2$ when $S \subseteq K_2$ and $T \subseteq L_2$. In the remaining two cases, we show that the integral is small. If $S \subseteq K_1$ and $T \subseteq L_2$, then
\est{\mathscr I_{1, 1}(S, T; \emptyset, \emptyset) &= \frac{1}{(2\pi i)^{2}}  \int_{(\delta)} \int_{(-\delta)}    \widetilde{f}(z_{i_1}) \widetilde{f}(-z_{j_1} )   e^{( \alpha_1 - 1)Nz_{i_1}} e^{-( \alpha_2 - 1)Nz_{j_1}} \\
&\quad \times 
z(z_{i_1} - z_{j_1})z(z_{j_1} - z_{i_1}) 
  \>  \textbf{dz} \\
  & = -\frac{N(\alpha_1-1)}{(2\pi i)} \int_{(-\delta)} \widetilde{f}(-z_{j_1} )\bigg [\sum_{k \in \mathbb{Z}} \widetilde{f}(z_{j_1} +2 \pi i k) e^{2 \pi i \alpha_1kN} \bigg ]   \\
  &\quad \times e^{N(\alpha_1-\alpha_2)z_{j_1}} \> d z_{j_1} + O(1).}
The integral over $z_{j_1}$ now vanishes since $f$ is compactly supported. The same argument holds for the other case, that is, when $S \subseteq K_2$ and $T \subseteq L_1$.
\par
For the general $\mathscr I_{1, t}(S, T; \emptyset, \emptyset)$, we first move the integral over $z_{i_1 }$  to the far left and encounter the double poles from the factor $z(z_{j_\gamma} - z_{i_1})z( -z_{j_\gamma} + z_{i_1})$ at $z_{i_1} = z_{j_{\gamma}}+2 \pi i k$ for all $k \in \mathbb{Z}$ and all $\gamma = 1, \dots, t$. For simplicity, we only consider the poles at $z_{i_1} = z_{j_1}+2 \pi i k$ as the other poles when $j_1$ is replaced by $j_{\gamma}$ are treated similarly. Furthermore, let us assume that $z_{i_1} \in K_1$. Then if $z_{j_1} \in L_1$, the contribution from this pole is precisely
\es{ \label{S1,T1=0 Case}
&-\frac{N(\alpha_1 - 1)_{+}}{(2\pi i)^{2t - 1}} \int_{(\delta)^{t - 1}} \int_{(-\delta)^{t}} \widetilde{f}(-z_{j_1} )  \bigg [\sum_{k \in \mathbb{Z}} \widetilde{f}(z_{j_1} +2 \pi i k) e^{2 \pi i \alpha_1kN} \bigg ]   \prod_{\ell \in T \setminus \{j_1\}} \widetilde{f}(-z_{\ell} ) \prod_{\ell \in K \setminus \{i_1\}} \widetilde{f}(z_{\ell} )     \\
& \quad \times 
 e^{(\alpha_1 - 1) N \left( \sum_{\ell \in S \cap K_1 \setminus \{ i_1\}} z_{\ell} - \sum_{\ell \in T \cap L_1 \setminus \{ j_1\}} z_\ell \right)} e^{(\alpha_2 - 1) N \left( \sum_{\ell \in S \cap K_2} z_{\ell} - \sum_{\ell \in T \cap L_2} z_\ell \right)}  \\
& \quad \times \frac{\prod_{\gamma = 2}^t \prod_{\delta = 2}^{ t} z(z_{i_\gamma} - z_{j_\delta})z(z_{j_\delta} - z_{i_\gamma})}{\prod_{2 \leq \gamma_1, \gamma_2 \leq t \atop \gamma_1 \neq \gamma_2} z(z_{i_{\gamma_1}} - z_{i_{\gamma_{2}}} )\prod_{2 \leq \delta_1, \delta_2 \leq  t \atop \delta_1 \neq \delta_2} z(z_{j_{\delta_1}} - z_{j_{\delta_{2}}} ) } \>  \textbf{dz} + O(N^{t - 1}). 
}
The same conclusion holds with $\alpha_1$ replaced by $\alpha_2$ when $z_{i_1} \in K_2$ and $z_{j_1} \in L_2$. On the other hand, for the remaining two situations, that is, $z_{i_1} \in K_1$ and $z_{j_1} \in L_2$ or $z_{i_1} \in K_2$ and $z_{j_1} \in L_1$, then the $z_{j_1}$ integral will have extra exponential factor such as $e^{N(\alpha_1-\alpha_2)z_{j_1}}$ and therefore the integral vanishes.  

The above argument shows that the contribution from the integral survives only if 
\[
\lvert S \cap K_1 \rvert = \lvert T \cap L_1 \rvert \quad \textrm{and} \quad \lvert S \cap K_2 \rvert = \lvert T \cap L_2 \rvert.
\]
Writing $\lvert T \cap L_j \rvert  = t_j$ for $j=1,2$, we note that there are $t_1$ copies of the integral \eqref{S1,T1=0 Case} (and similarly $t_2$ copies if $z_{i_2} \in K_2$). By induction, we obtain the following lemma.
\begin{lem}\label{lem: Contribution 2 3Cor}
Let the notations be as above. If
\[
|S\cap K_j|=|T\cap L_j|=t_j
\qquad j=1,2,
\]
then
\begin{align*}
\mathscr I_{1,t}(S,T;\emptyset,\emptyset)
&=(-1)^t N^t \prod_{j=1}^{2} t_j!
\bigg((\alpha_j-1)_+ D_{f^2}(\alpha_j)\bigg)^{t_j} +O(N^{t-1}).
\end{align*}
Otherwise, we have
\[
\mathscr I_{1,t}(S,T;\emptyset,\emptyset)
=O(N^{t-1}).
\]
\end{lem}
Finally, when $S_1 \neq \emptyset$ or $T_1 \neq \emptyset$, following Section \ref{subsec: Evaluating I(G1, t)}, we have the bound
\[
\mathscr I_{1, t}(S, T; S_1, T_1) \ll N^{t}.
\]
In particular, we again emphasize here that the condition $S_1 \neq \emptyset$ or $T_1 \neq \emptyset$ gives rise only to simple poles involving the $S_1$ and $T_1$ variables and therefore does not contribute any factors of $N$.
\subsubsection{Proof of Lemma \ref{lem:IabKLwhenL1toaKa+1tob : 3Cor}.} We will consider the cases $a \neq b$ and $a = b.$ \\

\noindent {\bf Case 1: $a \neq b$.} By Lemma \ref{lem: Contribution 1 3Cor} and \ref{lem: Contribution 2 3Cor}, the only nontrivial case is when
\begin{align}\label{Eq: Nontrivial Contributiontriple}
S_1 = T_1 = \emptyset, \quad \mathcal{E}_{1,2} = \mathcal{E}_{2,1} = \emptyset \quad \textrm{and} \quad \lvert S \cap K_j\rvert  = \lvert T \cap L_j \rvert.
\end{align}
Otherwise, we have $\mathscr I_t(S, T; S_1, T_1, \sigma) \ll N^{r-\frac12}$. Therefore, in this special case \eqref{Eq: Nontrivial Contributiontriple}, since $\mathcal{E}_{1,2} = \mathcal{E}_{2,1} = \emptyset$, it follows that
\[
\lvert S_2 \cap K_j\rvert  = \lvert T_2 \cap L_j \rvert, \quad j=1,2.
\]
Then we have
\begin{align*}
b = \lvert K_1\rvert = \lvert S \cap K_1\rvert+\lvert S_2 \cap K_1\rvert = \lvert T \cap L_1\rvert+\lvert T_2 \cap L_1\rvert = \lvert L_1 \rvert = a.
\end{align*}
Therefore, we arrive at a contradiction. \\

\noindent {\bf Case 2: $a = b = n$.} Again, the only nontrivial contribution arises from the case \eqref{Eq: Nontrivial Contributiontriple}. Otherwise, we have the bound 
$$\mathscr I_t(S, T; S_1, T_1, \sigma) \ll N^{r - 1}.$$
So let us assume now that $S_1 = T_1 = \emptyset.$ Writing $\lvert S \cap K_j \rvert =  \lvert T \cap L_j \rvert =t_j$, the number of ways of choosing the pair $S$ and $T$ is
\[
\binom{n}{t_1}^2 \binom{n}{t_2}^2.
\]
Once $S,T$ are chosen, the number of bijections $\sigma: S_2 \rightarrow T_2$ such that $\mathcal{E}_{1,2} = \mathcal{E}_{2,1} = \emptyset$ is $(n-t_1)! \cdot (n-t_2)! $. Therefore, by Lemma \ref{lem: Contribution 1 3Cor} and \ref{lem: Contribution 2 3Cor}, we have
\est{\mathcal{I}_{a, b}(K, L) &= \prod_{j=1}^{2} \bigg [ \sum_{t_j = 0}^n {n \choose t_j}^2 (n-t_j)! (-1)^{t_j} t_j! (\alpha_j - 1)_{+}^{t_j}\alpha_j^{n - t_j}\left( D_{f^2}(\alpha_j) N \right)^{n}  \bigg ]+ O(N^{r -1})\\
&= n!^2  \prod_{j=1}^{2} \bigg [\left(D_{f^2}(\alpha_j) N\right)^{n} \sum_{t_j = 0}^n {n \choose t_j}  (-1)^{t_j}  (\alpha_j - 1)_{+}^{t_j}\alpha_j^{n - t_j} \bigg] + O(N^{r -1}) \\
&=  n!^2 \left( C_{\alpha_1} D_{f^2}(\alpha_1) N\right)^{n} \left( C_{\alpha_2} D_{f^2}(\alpha_2) N\right)^{n} + O(N^{r-1}).}
This completes the proof of Lemma \ref{lem:IabKLwhenL1toaKa+1tob : 3Cor}. 
\qed
\subsection{The Case $\alpha_1 = \alpha_2 = \alpha$}
We first consider the mixed moments $\mathcal {T}_{a,b}^{(3)}(\alpha_1,\alpha_2, N) $ defined in \eqref{def:Tabtriple}. In this case, explicitly we write
\begin{align}
\mathcal {T}_{a,b}^{(3)}(\alpha_1,\alpha_2, N) 
&= \frac{1}{Ng(1)} \int_{U(N)} \sum_{k }\sum_{ \substack{{j_{1, \ell}} }} \sum_{ \substack{{j_{2, \ell}} }} \widetilde{g}(i\theta_k) \prod_{\ell = 1}^{r} \widetilde{f}(i(\theta_{j_{1,\ell}} - \theta_{k})) \prod_{\ell = 1}^{r} \widetilde{f}(i(\theta_{k}-\theta_{j_{2,\ell}}))  \notag \\
& \quad \times e^{i\alpha N \left( \sum_{\ell = 1}^r \theta_{j_{1,\ell}} - \sum_{\ell =  1}^{r} \theta_{j_{2,\ell}} \right)} \> dX_N, \label{def:Tabtripleequalcase}
\end{align}
where $a + b = r.$ This is the same as $\mathcal T_{r,r}(\alpha, N)$ defined in \eqref{def:Tab}. By \eqref{result:Tab(alpha,N)}, we have
\es{\label{eqn:resutTabequal}\mathcal T_{a, b}^{(3)}(\alpha_1, \alpha_2, N) = r! (C_{\alpha}D_{f^2}(\alpha) N)^r + O\left( N^{r - \frac12} \right). }

\subsection{Finishing up the proof of Theorem \ref{thm:tripleRMTmoments}} By Lemma \ref{lem:powerofRez}, Lemma \ref{lem:IabKLwhenL1toaKa+1tob : 3Cor} and the same argument as in \ref{sec:ProofofmomentRMT}, for $\alpha_2>\alpha_1$, we obtain for $r$ even,
\begin{align*}
\mathcal {RM}_r^{(3)}(\alpha_1,\alpha_2, N) =  r! \prod_{j=1}^{2} \left(\frac{C_{\alpha_j} D_{f^2}(\alpha_j) N}{2}\right)^{\tfrac{r}{2}} +  O( N^{r-\frac{1}{2}}).
\end{align*}
For $r$ odd, we have $\mathcal {RM}_r^{(3)}(\alpha_1,\alpha_2, N) \ll N^{r-\frac{1}{2}}$.
\par
When $\alpha_1 = \alpha_2$, the theorem follows immediately from \eqref{eqn:resutTabequal} and the relation
\est{\mathcal {RM}_r^{(3)}(\alpha_1,\alpha_2, N) = \frac{1}{2^r} \sum_{a = 0}^r {r \choose a}\mathcal T_{a, r-a}^{(3)}(\alpha_1, \alpha_2, N).}
This completes the proof. \qed

\section*{Acknowledgement}
D.B. acknowledges support from the Max Planck Institute for Mathematics,
Bonn. V.C. acknowledges support from NSF grant DMS-2502599 and Simons Fellow in Mathematics award number SFI-MPS-SFM-00020757. The authors gratefully acknowledge the hospitality of the Universit\'{e} de Montr\'{e}al and the Centre de recherches math\'{e}matiques (CRM) during the program ``Universal Statistics in Number Theory", where part of this research was conducted. The first author is grateful to Jon Keating for an insightful discussion on the random matrix aspects of correlation surfaces at the Max Planck Institute for Mathematics, Bonn, which motivated the corresponding results in this paper. The authors also thank Jesse Thorner for helpful suggestions on the manuscript.

\section*{AI usage disclosure}
We used ChatGPT for copyediting and to assist in generating ideas for Remarks \ref{rem:RMavmainterm} and \ref{rem:RMr}, and to write the Python code used to generate the plots in Figure \ref{fig:PCS_GL2}. All mathematical arguments, results, and conclusions are our own.
\printbibliography

@article {RS1996,
    AUTHOR = {Rudnick, Z. and Sarnak, P.},
     TITLE = {Zeros of principal {$L$}-functions and random matrix theory},
      NOTE = {},
   JOURNAL = {Duke Math. J.},
    VOLUME = {81},
      YEAR = {1996},
    NUMBER = {2},
     PAGES = {269--322},
      ISSN = {},
   MRCLASS = {11M41 (11F70)},
  MRNUMBER = {1395406},
MRREVIEWER = {Yiannis\ Petridis},
       DOI = {10.1215/S0012-7094-96-08115-6},
       URL = {https://doi-org.proxy2.library.illinois.edu/10.1215/S0012-7094-96-08115-6},
}

@misc{CIS2011,
      title={Asymptotic Large Sieve}, 
      author={J. B. Conrey and H. Iwaniec and K. Soundararajan},
      year={2011},
      eprint={1105.1176},
      archivePrefix={arXiv},
      primaryClass={math.NT},
      url={https://arxiv.org/abs/1105.1176}, 
}

@article {CS2008,
    AUTHOR = {Conrey, J. B. and Snaith, N. C.},
     TITLE = {Correlations of eigenvalues and {R}iemann zeros},
   JOURNAL = {Commun. Number Theory Phys.},
  FJOURNAL = {Communications in Number Theory and Physics},
    VOLUME = {2},
      YEAR = {2008},
    NUMBER = {3},
     PAGES = {477--536},
      ISSN = {},
   MRCLASS = {11M26},
  MRNUMBER = {2482941},
MRREVIEWER = {Steven\ Joel\ Miller},
       DOI = {10.4310/CNTP.2008.v2.n3.a1},
       URL = {https://doi-org.proxy2.library.illinois.edu/10.4310/CNTP.2008.v2.n3.a1},
}

@article {CS2014,
    AUTHOR = {Conrey, J. B. and Snaith, N. C.},
     TITLE = {In support of {$n$}-correlation},
   JOURNAL = {Comm. Math. Phys.},
  FJOURNAL = {Communications in Mathematical Physics},
    VOLUME = {330},
      YEAR = {2014},
    NUMBER = {2},
     PAGES = {639--653},
      ISSN = {},
   MRCLASS = {60B20 (11M06)},
  MRNUMBER = {3223483},
MRREVIEWER = {Vladislav\ Kargin},
       DOI = {10.1007/s00220-014-1969-1},
       URL = {https://doi-org.proxy2.library.illinois.edu/10.1007/s00220-014-1969-1},
}

@book {D2000,
    AUTHOR = {Davenport, H.},
     TITLE = {Multiplicative number theory},
    SERIES = {Graduate Texts in Mathematics},
    VOLUME = {74},
   EDITION = {Third},
      NOTE = {Revised and with a preface by Hugh L. Montgomery},
 PUBLISHER = {Springer-Verlag, New York},
      YEAR = {2000},
     PAGES = {xiv+177},
      ISBN = {},
   MRCLASS = {11-02 (11-01 11Mxx 11Nxx)},
  MRNUMBER = {1790423},
}

@incollection {M1973,
    AUTHOR = {Montgomery, H. L.},
     TITLE = {The pair correlation of zeros of the zeta function},
 BOOKTITLE = {Analytic number theory ({P}roc. {S}ympos. {P}ure {M}ath.,
              {V}ol. {XXIV}, {S}t. {L}ouis {U}niv., {S}t. {L}ouis, {M}o.,
              1972)},
    SERIES = {Proc. Sympos. Pure Math.},
    VOLUME = {Vol. XXIV},
     PAGES = {181--193},
 PUBLISHER = {Amer. Math. Soc., Providence, RI},
      YEAR = {1973},
   MRCLASS = {10H05 (10K99)},
  MRNUMBER = {337821},
MRREVIEWER = {J.\ Knopfmacher},
}

@book {IK2004,
    AUTHOR = {Iwaniec, H. and Kowalski, E.},
     TITLE = {Analytic number theory},
    SERIES = {American Mathematical Society Colloquium Publications},
    VOLUME = {53},
 PUBLISHER = {American Mathematical Society, Providence, RI},
      YEAR = {2004},
     PAGES = {xii+615},
      ISBN = {},
   MRCLASS = {11-02 (11Fxx 11Lxx 11Mxx 11Nxx)},
  MRNUMBER = {2061214},
MRREVIEWER = {K.\ Soundararajan},
       DOI = {10.1090/coll/053},
       URL = {https://doi-org.proxy2.library.illinois.edu/10.1090/coll/053},
}

@misc{A2026,
      title={Averages of traces and ratios of characteristic polynomials of random unitary matrices}, 
      author={A. Bendel and R. Cahill and J. B. Conrey and G. H. Barraclough and A. Irfan and N. C. Snaith and L. Tyulenev},
      year={2026},
      eprint={2610.32236},
      archivePrefix={arXiv},
      primaryClass={math-ph},
      url={https://arxiv.org/abs/2610.32236}, 
}

@misc{BCZ2026,
      title={Surfaces Associated to Zeros of Automorphic $L$-functions}, 
      author={D. Basak and C. Castillo and A. Zaharescu},
      year={2026},
      eprint={2610.26575},
      archivePrefix={arXiv},
      primaryClass={math.NT},
      url={https://arxiv.org/abs/2610.26575}, 
}

@misc{DS2024,
      title={Unitary $n$-correlations with restricted support in random matrix theory}, 
      author={P. Demjan and N. C. Snaith},
      year={2024},
      eprint={2412.11662},
      archivePrefix={arXiv},
      primaryClass={math-ph},
      url={https://arxiv.org/abs/2412.11662}, 
}

@misc{CLL2025,
      title={The $n^{th}$ centered moments of a large orthogonal family of automorphic $L$-functions}, 
      author={V. Chandee and Y. Lee and X. Li},
      year={2025},
      eprint={2510.07647},
      archivePrefix={arXiv},
      primaryClass={math.NT},
      url={https://arxiv.org/abs/2510.07647}, 
}

@article {CL2020,
    AUTHOR = {Chandee, V. and Lee, Y.},
     TITLE = {{$n$}-level density of the low-lying zeros of primitive
              {D}irichlet {$L$}-functions},
   JOURNAL = {Adv. Math.},
  FJOURNAL = {Advances in Mathematics},
    VOLUME = {369},
      YEAR = {2020},
     PAGES = {107185, 70},
      ISSN = {},
   MRCLASS = {11M50 (11M06 11N36)},
  MRNUMBER = {4093611},
MRREVIEWER = {Adam\ J.\ Harper},
       DOI = {10.1016/j.aim.2020.107185},
       URL = {https://doi-org.proxy2.library.illinois.edu/10.1016/j.aim.2020.107185},
}

@book {KS1999a,
    AUTHOR = {Katz, Nicholas M. and Sarnak, Peter},
     TITLE = {Random matrices, {F}robenius eigenvalues, and monodromy},
    SERIES = {American Mathematical Society Colloquium Publications},
    VOLUME = {45},
 PUBLISHER = {American Mathematical Society, Providence, RI},
      YEAR = {1999},
     PAGES = {xii+419},
      ISBN = {},
   MRCLASS = {11G25 (11M06 11Y35 14D05 14G10 60F99 82B44)},
  MRNUMBER = {1659828},
MRREVIEWER = {Philippe\ G.\ Michel},
       DOI = {10.1090/coll/045},
       URL = {https://doi-org.proxy2.library.illinois.edu/10.1090/coll/045},
}

@online{github,
  author = {D. Basak and C. Castillo and A. Zaharescu},
  title = {Surfaces Associated to Zeros of Automorphic $L$-functions Data Companion.},
  year = {2024},
  publisher = {GitHub},
  note = {Available at: \href{https://cruzcstll99.github.io/Correlation_Surfaces/index.html}{Surfaces Associated to Zeros of Automorphic $L$-functions}}
}

@article {Keating-Snaith,
    AUTHOR = {Keating, J. P. and Snaith, N. C.},
     TITLE = {Random matrix theory and {$L$}-functions at {$s=1/2$}},
   JOURNAL = {Comm. Math. Phys.},
  FJOURNAL = {Communications in Mathematical Physics},
    VOLUME = {214},
      YEAR = {2000},
    NUMBER = {1},
     PAGES = {91--110},
      ISSN = {},
   MRCLASS = {11M26 (15A52 82B41)},
  MRNUMBER = {1794267},
MRREVIEWER = {Ze\'ev\ Rudnick},
       DOI = {10.1007/s002200000262},
       URL = {https://doi.org/10.1007/s002200000262},
}

@incollection {Iwaniec--Sarnak,
    AUTHOR = {Iwaniec, H. and Sarnak, P.},
     TITLE = {Perspectives on the analytic theory of {$L$}-functions},
      NOTE = {GAFA 2000 (Tel Aviv, 1999)},
   JOURNAL = {Geom. Funct. Anal.},
  FJOURNAL = {Geometric and Functional Analysis},
      YEAR = {2000},
     PAGES = {705--741},
      ISSN = {},
   MRCLASS = {11M26 (11F67 11F70 11F72 11G40)},
  MRNUMBER = {1826269},
MRREVIEWER = {Henry\ H.\ Kim},
       DOI = {10.1007/978-3-0346-0425-3\_6},
       URL = {https://doi.org/10.1007/978-3-0346-0425-3_6},
}

@article {Iwaniec-Luo-Sarnak,
    AUTHOR = {Iwaniec, H. and Luo, W. and Sarnak, P.},
     TITLE = {Low lying zeros of families of {$L$}-functions},
   JOURNAL = {Inst. Hautes \'Etudes Sci. Publ. Math.},
  FJOURNAL = {Institut des Hautes \'Etudes Scientifiques. Publications
              Math\'ematiques},
    NUMBER = {91},
      YEAR = {2000},
     PAGES = {55--131},
      ISSN = {},
   MRCLASS = {11M41 (11F66 11M26)},
  MRNUMBER = {1828743},
MRREVIEWER = {Philippe\ G.\ Michel},
       URL = {http://www.numdam.org/item?id=PMIHES_2000__91__55_0},
}

@article {KS1999,
    AUTHOR = {Katz, Nicholas M. and Sarnak, Peter},
     TITLE = {Zeroes of zeta functions and symmetry},
   JOURNAL = {Bull. Amer. Math. Soc. (N.S.)},
  FJOURNAL = {American Mathematical Society. Bulletin. New Series},
    VOLUME = {36},
      YEAR = {1999},
    NUMBER = {1},
     PAGES = {1--26},
      ISSN = {},
   MRCLASS = {11M41 (11F66 11G40)},
  MRNUMBER = {1640151},
MRREVIEWER = {Daniel\ A.\ Goldston},
       DOI = {10.1090/S0273-0979-99-00766-1},
       URL = {https://doi-org.proxy2.library.illinois.edu/10.1090/S0273-0979-99-00766-1},
}

@article {CLLR2014,
    AUTHOR = {Chandee, V. and Lee, Y. and Liu, S. and
              Radziwi\l\l, M.},
     TITLE = {Simple zeros of primitive {D}irichlet {$L$}-functions and the
              asymptotic large sieve},
   JOURNAL = {Q. J. Math.},
  FJOURNAL = {The Quarterly Journal of Mathematics},
    VOLUME = {65},
      YEAR = {2014},
    NUMBER = {1},
     PAGES = {63--87},
      ISSN = {},
   MRCLASS = {11M26 (11N35)},
  MRNUMBER = {3179650},
MRREVIEWER = {Jan-Christoph\ Schlage-Puchta},
       DOI = {10.1093/qmath/hat008},
       URL = {https://doi-org.proxy2.library.illinois.edu/10.1093/qmath/hat008},
}
\end{document}